%% file: almost-prime_solutions.tex
\documentclass[a4paper]{article}

\input{Format/preamble}

\input{Format/ABC}

\begin{document}


\ifA
\input{Content/A1}
\fi

\ifA
\input{Content/A2}
\fi

\ifA
\input{Content/A3}
\fi

\ifB
\input{Content/B1}
\fi

\ifC
\input{Content/C1}
\fi

\prebibliography

\phantomsection
\bookmarksetup{startatroot}
\addcontentsline{toc}{section}{References}
\bibliographystyle{Format/jabbrv_abbrv} 
\bibliography{Content/references}

\bZanyVersionOnly
\includepdf[pages={1,3,2}]{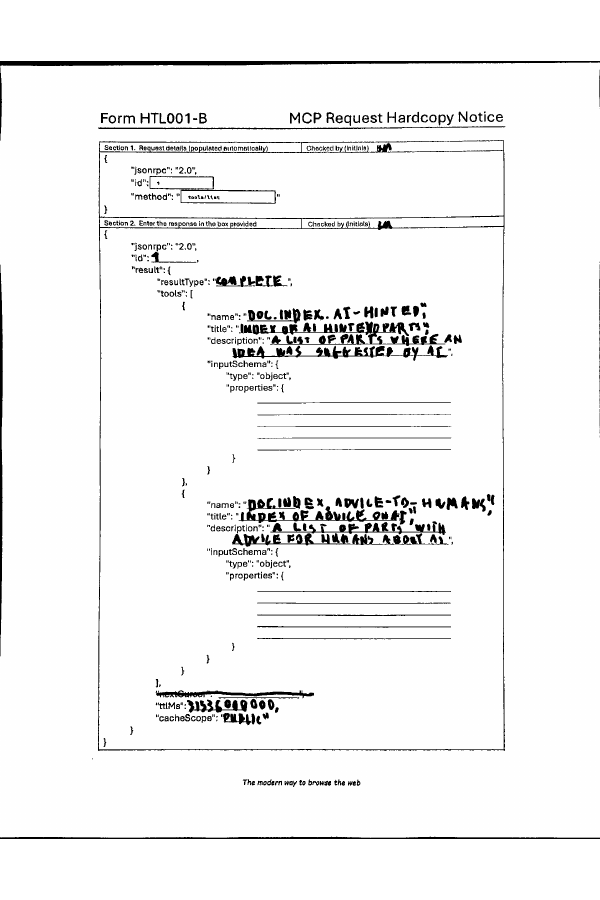}
\eZanyVersionOnly

\end{document}

%% file: Format/preamble.tex
\usepackage[T1]{fontenc}

\usepackage{amsmath,amsthm,amssymb,mathtools,hyperref,comment,mathrsfs,xspace,bm,bbm,xcolor,epigraph,csquotes,tocloft,pdfpages,tikz,draftwatermark}

\usepackage[object=vectorian]{pgfornament}

\newcommand\om{5mm}
\newcommand\ow{5cm}
\newcommand\on{63}
\colorlet{bordercolor}{black}
\tikzset{
ol/.style={line width=1mm,dotted}
}

\newsavebox\border
\sbox\border{%
  \tikz[color=bordercolor]{
    \useasboundingbox(0,0)rectangle(\paperwidth,-\paperheight);
    \foreach[count=\i]\a/\p/\s in {%
      north west/{\om,-\om}/none,
      north east/{{\paperwidth-\om},-\om}/v,
      south east/{{\paperwidth-\om},{-\paperheight+\om}}/c,%
      south west/{\om,{-\paperheight+\om}}/h%
      }\node[anchor=\a](n\i) at (\p){\pgfornament[width=\ow,symmetry=\s]{\on}};
  }%
}

\usepackage[manualmark]{scrlayer-scrpage}
\clearpairofpagestyles
\newif\ifBorder
\DeclareNewLayer[{%
    background,
    page,
    contents={\ifBorder\usebox\border\fi}
  }]{border.bg}
\AddLayersAtBeginOfPageStyle{@everystyle@}{border.bg}

\usepackage[depth=4]{bookmark}

\usepackage{jabbrv}

\usepackage{cite}

\usepackage[font=small]{caption}
\usepackage[shortlabels]{enumitem}

\makeatletter
\def\namedlabel#1#2{\begingroup
   \def\@currentlabel{#2}%
   \label{#1}\endgroup
}
\newcommand{\parmod}[1]{~(\textup{mod }#1)}

\newcommand{\MM}{\,}
\let\vec\mathbf
\newcommand{\SHL}[1][\vec{f}]{\mathfrak{S}^{\operatorname{hl}}_{#1}}
\newcommand{\JHL}[1][\vec{f}]{J^{\bm\zeta,w}_{#1}}

\renewcommand{\r}{\bar{r}}
\newcommand{\epsbar}{\bar{\epsilon}}
\renewcommand{\P}[1][n-1]{\mathbb{P}^{#1}}
\newcommand{\A}[1][n]{\mathbb{A}^{#1}}
\newcommand{\Q}{\mathbb{Q}}
\newcommand{\Qp}{\mathbb{Q}_p}
\newcommand{\Z}{\mathbb{Z}}

\newcommand{\N}{\mathbb{N}}

\makeatletter
\newcommand{\Zp}{%
             \@ifstar
                  \ZpStar%
                  \ZpNoStar%
}
\newcommand{\g}{%
             \@ifstar
                  \gStar%
                  \gNoStar%
}
\newcommand{\B}{%
             \@ifstar
                  \BStar%
                  \BNoStar%
}
\makeatother
\newcommand{\ZpStar}{\mathbb{Z}_p^\times}
\newcommand{\ZpNoStar}{\mathbb{Z}_p}
\newcommand{\gStar}{\widetilde{g}}
\newcommand{\gNoStar}{C_2}

\renewcommand{\a}[1][1]{a_{#1}}

\renewcommand{\aa}{\vec{a}}

\newcommand{\G}{F}
\newcommand{\GG}{\vec{\G}}
\newcommand{\f}[1][1]{C_{#1}}
\newcommand{\ff}{\vec{C}}
\newcommand{\af}{\aa\cdot\ff}
\newcommand{\jj}{\vec{j}}
\newcommand{\fj}{\ff^{\,\jj}}
\newcommand{\jone}{|\jj|_1}
\newcommand{\V}{\dim V^*}
\newcommand{\BStar}{\mathfrak{B}}
\newcommand{\x}{\vec{x}}
\newcommand{\X}{\vec{X}}
\newcommand{\y}{\vec{y}}
\newcommand{\Y}{\vec{Y}}
\newcommand{\z}{\vec{z}}
\newcommand{\FJ}[1][\jj]{{\vec f}^{#1}}
\renewcommand{\L}{\vec L}
\newcommand{\Li}[1][i]{L_{#1}}
\newcommand{\li}[1][i]{\bm{\ell}_{#1}}

\newcommand{\E}[1][\F]{\mathcal{E}_{#1}}

\newcommand{\BNoStar}[1][\F]{\vec{B}_{#1}}

\newcommand{\e}[1][j]{\vec{e}^{(#1)}}
\newcommand{\0}{\vec{0}}
\newcommand{\1}{\mathbbm{1}}
\renewcommand{\O}{\mathcal{O}}
\newcommand{\OQS}{\Z_S}
\newtheorem{theorem}{Theorem}
\newtheorem{lemma}[theorem]{Lemma}
\newtheorem*{corollary}{Corollary}
\newtheorem{proposition}[theorem]{Proposition}
\theoremstyle{definition}
\newtheorem{definition}[theorem]{Definition}
\newtheorem{notation}[theorem]{Notation}
\newtheorem{question}[theorem]{Question}
\newtheorem{heuristic}[theorem]{Heuristic}
\newtheorem{example}[theorem]{Example}
\theoremstyle{remark}
\newtheorem{remark}[theorem]{Remark}
\numberwithin{theorem}{section}

\newcommand{\naps}{almost-prime points\xspace}

%% file: Format/ABC.tex
\let\bRepeatedElsewhere\iftrue
\let\eRepeatedElsewhere\fi

\let\bDeleteIfCounterexamplesSplit\iftrue
\let\eDeleteIfCounterexamplesSplit\fi

\let\bDeleteIfFolkloreSplit\iftrue
\let\eDeleteIfFolkloreSplit\fi

\let\bDeleteIfBothSplit\iftrue
\let\eDeleteIfBothSplit\fi

\let\bAddIfCounterexamplesSplit\iffalse
\let\eAddIfCounterexamplesSplit\fi

\let\bAddIfFolkloreSplit\iffalse
\let\eAddIfFolkloreSplit\fi

\let\bPublicVersionOnly\iftrue
\let\ePublicVersionOnly\fi
\let\bDeleteInPublicVersion\iffalse
\let\eDeleteInPublicVersion\fi

\let\bZanyVersionOnly\iftrue
\let\eZanyVersionOnly\fi
\let\bDeleteInZanyVersion\iffalse
\let\eDeleteInZanyVersion\fi

\let\bDeleteForAI\iftrue
\let\eDeleteForAI\fi

\renewcommand\footnotemark{}

\let\ifA\iftrue
\let\ifB\iftrue
\let\ifC\iftrue

\let\preB\relax
\let\preC\relax

\DraftwatermarkOptions{stamp=false}
\bZanyVersionOnly\bPublicVersionOnly
\ePublicVersionOnly\eZanyVersionOnly

\newcommand{\pendingCorrection}[2]{#2}

\let\prebibliography\clearpage

\newcommand{\precontents}
{\vspace{-.2em}
}

\newcommand{\mycontentsname}{%
\normalsize%
Contents%
\vspace{-0.5em}%
}

\newcommand{\mybaselinestretch}{0.9}

\newcommand\mydate{\vspace{-1.31\baselineskip}}

\let\preappendix\relax

\newcommand{\pretitle}{\vspace{-1.5cm}}

\newcommand{\mysubtitle}{\texorpdfstring{\\ \large\vspace{.825\baselineskip}}{ }}

\newcommand{\prename}{\vspace{-0.35em}}

%% file: Content/A1.tex
\title{\texorpdfstring{\pretitle}{}Almost-prime points on projective varieties%
\bDeleteIfBothSplit\mysubtitle and other works\eDeleteIfBothSplit\thanks{\\[-\baselineskip]
\bPublicVersionOnly It has been a good experience to read or re-read the works of so many colleagues while writing this over the last year. I dedicate it to all my teachers in the circle method: Julia Brandes, J\"org Br\"udern, Roger Heath-Brown, Damaris Schindler and Trevor Wooley.\ePublicVersionOnly

\bDeleteInZanyVersion
\noindent
\textit{2020 Mathematics Subject Classification:} 11D72, 11N35, 14G05, 11P55, 11E76, 11G35, 11P32\\\textit{Keywords:} Diophantine equation, Birch-Goldbach, almost-prime, sieve, Hardy-Littlewood circle method, prime numbers, rational points\eDeleteInZanyVersion}\prename}
\author{Simon L.\@ Rydin Myerson}
\date{\mydate}
\maketitle



\begin{abstract}
    We show that any system of $t$ homogeneous cubic equations with integral coefficients in more than $400\MM 000 t^4$ variables has infinitely many solutions in integers with a bounded number of prime factors, provided that we either allow some variables to vanish or apply a generic linear transformation. This gives an almost-prime analogue of a result due to Dietmann. We prove related results for some other varieties. 
    %
    %
    Besides presenting something new, we hope that gathering together and clarifying the literature on rational points with almost-prime co-ordinates will stimulate further work. In this regard we try to offer suggestions which will be useful in the present circumstances.
    We also include 
    a slight refinement of an approach to the sieve due to Schindler and Sofos\bAddIfCounterexamplesSplit\bAddIfFolkloreSplit.\eAddIfFolkloreSplit\eAddIfCounterexamplesSplit\bDeleteIfBothSplit, and two papers intended for publication in special issues celebrating Roger Heath-Brown and Trevor Wooley, entitled \enquote{A note on varieties with infinite saturation number} and \enquote{Is the circle method for complete intersections alone?}\eDeleteIfBothSplit
\end{abstract}

\precontents

\setcounter{tocdepth}{2}
{\renewcommand{\contentsname}{\mycontentsname}
\renewcommand{\baselinestretch}{\mybaselinestretch}
\footnotesize\tableofcontents}

\clearpage

\section{Introduction}

We will study rational points on projective varieties with (positive or negative) almost-prime co-ordinates, survey the results by which the reader might find such points on other varieties, and discuss how to do so in a profitable way.

A variety $V$ in projective space $\P$ over $\Q$ can be defined by the vanishing of a collection of homogeneous polynomials $f_i(\x)$ in $n$ variables, which we write as a vector $\x$, and which are called homogeneous co-ordinates. Elements of $V(\Q)$, the $\Q$-rational points of $V$, are represented by pairs of integer vectors $\pm\x$ for which $\gcd(x_1,\dotsc,x_n)=1$; that is, the vector is primitive. 

In a notable recent advance, Magyar~\cite{Magyar26} has shown that if $n$ is sufficiently large in terms of the number of defining polynomials and their degrees, which are all odd, then $V$ has many points whose co-ordinates are products of a prime and a small integer. While the number of variables required might be made explicit it could be quite extreme. We suggest a programme to obtain similar results with smaller, more explicit values of $n$. Upon inspection, the method of Magyar shows that $V$ has \naps in the following sense. 

\begin{definition}\label{de:naps}
Given a number $\r$, we ask for rational points whose homogeneous co-ordinates have at most $\r$ prime factors in total, counted with multiplicity. We write this as $\Omega(x_1\dotsm x_n)\leq \r$, where by convention we set $\Omega(0)=\infty$.
    We say that $V$ has \emph{\naps} if all three of the following hold.
    \begin{enumerate}[label=\textup{\Alph*)}, ref=(\Alph*)]
        \item \label{it:lin-transform}
We can linearly transform  $V$ over $\Q$ so that it has infinitely many rational points with $\Omega(x_1\dotsm x_n)\leq \r$, for a natural number $\r$ depending only on~$V$;
        \item  If we allow $\r$ to depend on the linear transformation used, then the set of all linear transformations admissible in \ref{it:lin-transform} is Zariski dense in $\operatorname{GL}_n$;\label{it:zariski-dense}
 \item 
 \label{it:omit-zero-coords} If we do not linearly transform $V$, then the result continues to hold provided we omit from the product $x_1\dotsm x_n$  any $x_i$ which vanish at the point in question, that is, we have $\Omega(\prod_{x_i\neq 0} x_i)\leq \r$ for some~$\r$ depending on $V$.
    \end{enumerate}
\end{definition}

This definition is inspired  by~\cite{BDLW10} and~\cite[Theorem~1.4]{BernertHochfilzer25} as well as Magyar's work.
In~\ref{it:lin-transform} and~\ref{it:zariski-dense} one can clearly modify the linear transformation to make the $x_i$ positive for infinitely many points, so that they are traditional almost-primes.


Our main application is as follows; it is proved at the end of Section~\ref{se:Main}.

\begin{theorem}\label{th:Dietmann17}
        Let $V\subseteq \P$ be defined over $\Q$ by $\f=\dots=\f[t]=0$, where $\f[i]$ are homogeneous cubic forms in $n$ variables. If $n>400\MM 000 t^4$ then $V$ has \naps.
\end{theorem}

This matches the number of variables for which Dietmann~\cite{Dietmann17} shows that $V(\Q)$ is non-empty. (After the present work was composed, Dietmann and Wooley~\cite{DietmannWooley26} improved this  spectacularly to $30R^2$, see Section~\ref{se:examples}.)
As in Dietmann's work~\cite{Dietmann17} one could reduce $400\MM 000$ a little in the theorem. Having thus made some room, one could then adapt the proof to show that the number of \naps with $\max_i|x_i|\leq B$ is at least $B^{n-400\MM 000t^4+\delta}$ for some small positive $\delta$ and all large $B$, which would imply that in \ref{it:omit-zero-coords} at most $400\MM 000t^4$ co-ordinates need vanish. Thus we can provide similar quantitative conclusions to Magyar~\cite{Magyar26}. We combine the method of Dietmann with that of Magyar and Titichetrakun~\cite{MT17}.

It was previously known that $V$ has \naps if $n> 2\MM 127(t+1)^6$, as $V$ then contains a rational line by work of Brandes~\cite[above (8.1)]{Brandes14}, which suffices by Theorem~\ref{th:BDLW10} below. One can also show that $V$ contains a rational line when $n>400\MM 000(4t)^4+1$ by an argument from~\cite[p834]{Brandes14} and~\cite[p283]{LSP84}: write the condition $( \forall \lambda:\ff(\x+\lambda\y)= \0)$ as a system of $4t$ cubic equations in $2n$ variables $(\x,\y)$, restrict to an $(n-1)$ dimensional space on which $\x$ and $\y$ are linearly independent and apply the last mentioned result of Dietmann.

We turn to small $t$. When $t=1$ the conclusion of our theorem holds once $n\geq 11$ thanks to 
Bonolis--Browning--Glas--Wang~\cite{BBGW26}
and to Sofos and Wang~\cite{SofosWang19}, see Proposition~\ref{pr:15Variables}. 
In the case $t=2$ it suffices that $n\geq 408$; this follows from the $t=1$ case by work of Bernert and Hochfilzer~\cite{BernertHochfilzer25}, see
the corollary to Proposition~\ref{pr:15Variables}. 

We think the components of the proof of
Theorem~\ref{th:Dietmann17} could be used to prove similar results for other systems of forms, see Section~\ref{se:future}. A particularly easy application is the following; see Section~\ref{se:import-complete} for the proof.

\begin{theorem}\label{th:quintic}
     Let $H\subseteq \P$ be defined over $\Q$ by $F=0$, where $F$ is a homogeneous quintic form in $n$ variables. If $n>8.4\cdot 10^{43}$ then $H$ has \naps.
\end{theorem}

 As before, working through the argument with more care would give a lower bound $B^{n-8.4\cdot 10^{43}+\delta}$ for the count of \naps with height at most $B$, with a corresponding refinement of~\ref{it:omit-zero-coords}. As with the large $t$ case of Theorem~\ref{th:Dietmann17}, the number of variables in Theorem~\ref{th:quintic} is optimal in the sense that it matches the number of variables needed, at the time of writing,
 to show the existence of a rational point. In this case one would do that using results of Schmidt~\cite[Proposition~III, p280]{Schmidt85p280},
 Brandes~\cite{Brandes17} with Schmidt's $\gamma$ in place of $2^{d-1}k$ in her Lemma~3.3, and 
Zahid~\cite{Zahid09} 
all applied to a single quintic form over $\Q$, combined with the theorem of Dietmann~\cite{Dietmann17} on systems of cubic forms in $400\MM 000t^4$ variables. See the proof of Theorem~\ref{th:quintic} at the end of Section~\ref{se:import-complete} for the argument.

Previously one could have proved the existence of \naps on $H$ if $n>4.6\cdot 10^{96}$, since $H$ then contains a rational line by the aforementioned works of Schmidt and Brandes together with ideas of
Wooley~\cite[Theorem~5.3 and after]{W99} for  a single quintic form, and then
inserting the theorem  on cubic forms in $400\MM 000(4t)^4+1$ variables mentioned after Theorem~\ref{th:Dietmann17}.

Before moving on
we would be remiss not to mention breakthrough work of Lampert, Snowden and Ziegler~\cite{LSZ25}. This concerns the number of variables required for $W(\Q)$ to be non-empty, where $W$ is defined by any fixed number of homogeneous equations with any fixed odd degrees. There a number of variables is achieved which grows at worst polynomially in the number of equations (given a fixed upper bound on the degrees).

Much previous work has considered whether points with 
$\Omega(x_1\dotsm x_n)\leq \r$ are \emph{Zariski dense} in $V$, for suitably well-behaved varieties $V$. The novelty of our present direction lies in considering arbitrary systems of homogeneous equations, be they ever so singular or badly behaved, assuming only that they all have degree 3 and $n$ is large.
In Section~\ref{se:zariski-absolute-relative} we discuss some examples which suggest that Definition~\ref{de:naps} is roughly the best that can be expected in this setting.
For now we only remark that if $\f(\x)=x_1^3$, then certainly the variety $V$ from Theorem~\ref{th:Dietmann17} has no points for which $\Omega(x_1)\leq \r$; thus some concessions such as those made in Definition~\ref{de:naps} are necessary. In Section~\ref{se:import-complete} we will however prove the following.
\begin{theorem}\label{th:boosted-corollary-12}
         Let $V\subseteq \P$ be a \emph{smooth} variety of codimension $R$ defined over $\Q$ by $\vec F=\0$ where $\vec F$ is a system of $R$ homogeneous forms of degree $d$ in $n$ variables.
         \begin{itemize}
             \item If $n>\max\{R(R+1)(d-1)2^{d-1}+R-1,6\}$ and $V$ has points over $\mathbb R$ and over every $\Qp$, then points in $V(\Q)$ whose homogeneous co-ordinates are all non-zero and each have $O_F(1)$ prime factors are Zariski dense in $V$.
             \item If $n>\max\{R^2(d^2-1)2^{d-1}+R-1,8\}$, and if $\vec F=\0$ has solutions in $\mathbb R^n\setminus\{\0\}$ and in $(\Z_p^*)^n$ for every $p$, then $O_{d,R}(\frac{\log n}{\log\log n})$ prime factors suffice. If moreover $R=1$ then $O(\frac{d\log n}{\log\log n})$ prime factors suffice.
         \end{itemize}
\end{theorem}
The first part of this theorem weakens the local solubility condition in a theorem by Magyar and Titichetrakun~\cite{MT17} at the cost of their explicit count of prime factors, see Theorem~\ref{th:SchindlerSofos19}. The second part removes the condition $d\geq 5$ from Corollary~\ref{th:corollary12} of Schindler and Sofos~\cite{SchindlerSofos19}, see Appendix~\ref{ap:sieve}. Both of these rely ultimately on effective versions of the Birch--Davenport circle method.
We compare these approaches further in Section~\ref{se:join} and at the end of Section~\ref{se:saturation_basics}.

\begin{remark}
    In Theorem~\ref{th:boosted-corollary-12}, the terms 6 and 8 in the maxima are relevant only  when   $V$ is a quadric hypersurface. This is in fact a particularly \emph{nice} case but we do not spend time on it as it is rather special. See Sofos and Wang~\cite[Theorem~1.4]{SofosWang19}, for example.\label{re:quadrics}
\end{remark}

\begin{remark}
In the theorems above 
one would ideally like to know that $V$ and $H$ have
$\Q$-points whose co-ordinates are all \emph{prime} (corresponding to $\r=n$). This is quite demanding: for example if $t=2$, even when $V$ is smooth and a necessary local solubility condition holds, Liu and Zhao~\cite{LiuZhao23} require  $n\geq294\MM 912$ to find points with prime co-ordinates. 
Similarly, in the case when the quintic hypersurface $H$ is smooth and suitable local solutions exist,   
Diao and Yamagishi~\cite{DiaoYamagishi26} require $n\geq 308\MM 107$ for this problem.
The earlier result of Yamagishi~\cite{Yamagishi18} on points with prime co-ordinates is used in the work of Magyar referred to above Definition~\ref{de:naps}.
For the case of semi-primes see Yamagishi~\cite{Yamagishi19}; for the case of differing degrees see Liu and Xie~\cite{LiuXie24,LiuXie26}; for much stronger results in the quadratic case see~\cite{SHOEHORN0,SHOEHORN1,SHOEHORN2,SHOEHORN3}.
A striking recent result of 
Holdridge~\cite{Holdridge23II} states that if we consider degree $d$ hypersurfaces in $n>d$ variables ordered by height, and if we exclude the cases of cubic surfaces and plane conics, then 100\% of hypersurfaces with zeroes in the $p$-adic units and the positive reals have more than $N$ points with prime co-ordinates, for any fixed $N$.
\end{remark}

\paragraph{Method of proof}
It must by now be clear that 
our theorems
are  proved by flower-arrangement, that is, by trimming and setting in order some beautiful results due to many other authors alongside some foraged folklore. (We sheepishly admit that according to the \enquote{digestion} metaphor of Tao~\cite{TaoDigestion} we are chewing the cud, see Remark~\ref{re:hayles}.) Our working materials will be described after we further consider the question of Zariski density
and outline some
possible directions for future research.

Our treatment of non-singular local solubility may however be of some independent interest. 
We observe that if we can apply the classical circle method with a positive main term, then there is a non-singular solution in integers at which any given collection of linear forms is non-zero, see Lemma~\ref{le:solutions-in-units}. (This yields some information about the limits of the circle method\bDeleteIfFolkloreSplit, see Section~\ref{se:CI-q} of Appendix~\ref{ap:RM26}\eDeleteIfFolkloreSplit\bAddIfFolkloreSplit~\cite[\enquote{Well, is it?}]{folklore}\eAddIfFolkloreSplit.) We then use a change of variables to pass to a non-singular solution in integers at which the linear forms are all units, see the proof of Theorem~\ref{th:greenery} and in particular formula~\eqref{eq:substitution}.
Where possible we work using the $\g*$-invariant, see formula \eqref{eq:aux-eq} and Lemmas~\ref{le:back-to-Birch} and~\ref{le:Schmidt85p280}.

\subsection{Relationship to the Sarnak saturation problem}\label{se:zariski-absolute-relative}

The saturation problem asks if the points whose co-ordinates have a certain number of prime factors are Zariski dense.  Theorem~\ref{th:boosted-corollary-12} is our main new result on this score.
In this section we explain why it is not possible to prove a result about saturation with a hypothesis as simple as Theorem~\ref{th:Dietmann17}.
We review the relevant terminology.

\bRepeatedElsewhere
\begin{notation}[varieties]\label{no:geometry}
        In this paper all varieties will be either projective or affine. The \emph{Zariski topology} on a variety over $\Q$ has as its closed sets the zero loci of all collections of polynomials with coefficients in $\Q$.
        The \emph{geometric Zariski topology} considers also polynomials with coefficients in the algebraic closure.
        Likewise the \emph{irreducible components} of a variety will be the irreducible components in the Zariski topology, and need not be geometrically irreducible. By a \emph{point} on a variety we always mean a $K$-point for some field $K$. Varieties are not required to be reduced or irreducible except where explicitly stated
        (but we understand irreducible components and Zariski closures to be reduced varieties).  This means that an affine variety defined by $F_1=\dotsb=F_R=0$ is only \emph{reduced} if the $F_i$ generate the ideal of all polynomials that vanish on the points of the variety. A variety is \emph{integral} if it is reduced and irreducible. 
        The \emph{dimension} of a variety is the maximum of the dimensions of its irreducible components.
\end{notation}
\eRepeatedElsewhere

\begin{remark}\label{re:Zariski}
        In the literature on saturation the geometric Zariski topology is sometimes used exclusively~\cite[p227]{Sarnak08primes}. This is often immaterial, since if a set $S$ of $\Q$-rational points is Zariski dense in a $\Q$-irreducible variety $V$, then $V$ must in fact be geometrically irreducible. For $S$ is fixed by the action of the absolute Galois group and so, if we take the geometric Zariski closure of any subset of $S$ to get a variety over $\overline \Q$, the result is defined over $\Q$.
\end{remark}

\begin{definition}[saturation]\label{de:saturation}
    Let $V$ be an \emph{irreducible} variety in $\P$, defined over $\mathbb Q$.
    \begin{enumerate}[label=\textup{\roman*)}, ref=(\roman*)]
        \item \label{it:SchindlerSofos19}
    We say that \emph{the variety $V$ has finite absolute saturation} if there is a natural number $\r$ such that those rational points which satisfy $\Omega(x_1\dotsm x_n)\leq \r$ are Zariski dense in $V$. In particular this requires the rational points $V(\Q)$ to be Zariski dense in $V$, and it requires that $V$ not be contained in any hyperplane $x_i=0$.
        \item \label{it:SofosWang19}
    We will say that \emph{the variety $V$ has finite relative saturation} if there is an $\r$ such that those rational points which satisfy $\Omega(\prod_{x_i(V)\neq 0} x_i)\leq \r$ are Zariski dense in $V$. Here the product runs over all $x_i$ which do not vanish uniformly on $V(\mathbb C)$. Such a $V$ may be contained in  some of the hyperplanes $\{x_i=0\}$ in $\P$, and has finite absolute saturation as a sub-variety of the $\P[k]$ obtained by intersecting those hyperplanes.
        \item\label{it:Sarnak08Primes}
    We say that \emph{the pair $(V(\Q),\prod_{x_i\not\equiv 0} x_i)$ saturates} if there is a natural number $\r$ such that the points in $V(\Q)$ which satisfy $\Omega(\prod_{x_i\not\equiv 0} x_i)\leq \r$
    are Zariski dense in the Zariski closure $V(\Q)^{\operatorname{Zcl}}$. \bRepeatedElsewhere Here the product runs over all $x_i$ which do not vanish uniformly on $V(\Q)$.
    \eRepeatedElsewhere
    \end{enumerate}

    \bRepeatedElsewhere
    In any of these cases, the smallest such $\r$ may be called the \emph{saturation} or the \emph{saturation number}. If there is no such $\r$ then the saturation number may be said to be $\infty$, or alternatively to be ill-defined.          Determining if there is one, and estimating its size, is \emph{Sarnak's saturation problem}~\cite{Sarnak08primes}. 
    \eRepeatedElsewhere
\end{definition}

In Section~\ref{se:survey} we will discuss the known results on saturation for projective varieties. In that body of work the term \enquote{saturation} is used to mean what we have called absolute or relative saturation.
The first formulation of saturation seems to have been closer to the weaker statement~\ref{it:Sarnak08Primes}, with $V(\Q)$ replaced by a group orbit $\O$ in affine space $\A[n-1]\subseteq \P$ and $\prod x_i$ sometimes replaced by a more general polynomial\bAddIfCounterexamplesSplit~\cite{BGS06,Sarnak08primes,BGS10,NEW1,NEW2,counterexamples}\eAddIfCounterexamplesSplit\bDeleteIfCounterexamplesSplit~\cite{BGS06,Sarnak08primes,BGS10,NEW1,NEW2}, see Appendix~\ref{ap:EK05} for details\eDeleteIfCounterexamplesSplit.

As written, none of the properties~\ref{it:SchindlerSofos19}--\ref{it:Sarnak08Primes} imply that $V$ has \naps in the sense of Definition~\ref{de:naps}, since they say nothing about the image of $V$ under linear transformations. However, most ways to prove these properties are quite robust under such transformations, so that \naps should be thought of as a weaker notion than saturation.

\begin{example}\label{ex:EK05}
We claim that none of~\ref{it:SchindlerSofos19}--\ref{it:Sarnak08Primes} should be expected in the setting of Theorem~\ref{th:Dietmann17}, that is, for systems of cubic forms in sufficiently many variables.

First, we cannot expect either absolute or relative saturation. Suppose that $G(x_1,\dotsc,x_9)=0$ is one of the equations defining $V$, where $G$ has no non-trivial rational zero. Then the first $9$ co-ordinates will vanish on $V(\Q)$, but clearly they need not vanish on all of $V$.
See Browning~\cite[Chapter~1]{Browning21} for examples of such forms $G$.

It also seems unlikely that $(V(\Q),\prod_{x_i\not\equiv 0} x_i)$ saturates. In the case $n=3$, 
a conjecture of Everest and King~\cite[p2\MM 063]{EK05}, see also~\cite[Conjecture~1]{EW11}, implies that if $V$ is a torsion-free elliptic curve $g(x,y,z)=0$ of rank 1 over $\Q$, then this pair does not have finite saturation. The same can then be arranged with more variables by taking $g(x_1,x_2,x_3)=0$ as one of the defining equations. See\bDeleteIfCounterexamplesSplit{} Appendix~\ref{ap:EK05} \eDeleteIfCounterexamplesSplit\bAddIfCounterexamplesSplit~\cite{counterexamples}\eAddIfCounterexamplesSplit{} for details.
%
\end{example}

\subsection{Suggestions for future work}
\label{se:future}

There seem to us to be many open questions related to the existence of rational points or \naps on varieties, or related to the methods used to obtain such points. Where relevant we speculate on the r\^ole of AI.

\bZanyVersionOnly
\subsubsection{Requests for examples}
\eZanyVersionOnly

\label{se:examples}

Any goal of a type which could be formalised in Lean might now be attained quite quickly. This work does raise some questions of that type. The  obvious is: can $400\MM 000 R^5$ be replaced with something close to the $30R^2$ variables of Dietmann and Wooley~\cite{DietmannWooley26}?
We relegate the others to~\cite[\enquote{Examples}]{reviews}. Instead we will consider some problems of {digestion} in the sense of Tao~\cite{TaoDigestion}, and some problems of clarifying a question through novel exploratory research. AI systems will certainly produce answers to these, but there is then a need to identify the ways in which their answers are misleading and produce good alternatives.

\subsubsection{The join of Paper A and Paper B}
\label{se:join}
Frei and Madritsch~\cite{FM17}, for example,
wrote the join of Skinner's work~\cite{Skinner97} on forms in many variables over number fields, and Browning--Heath-Brown~\cite{BHB17} on forms in many variables with differing degrees. 
This provided an essential resource for those interested in either method. 

Since a probably-correct join can now be manufactured quite easily, careful exposition now seems the crucial function of such a paper and the standard by which it may be judged. As a result, starting without an AI-generated result might even confer an advantage.
In the worst case, the reason for having things a certain way might be \enquote{AI did it that way, it seemed to have good reasons, and no better way presented itself}.
In the best case, by using another author's paper as a framework, you will be able to communicate ideas which you cannot yet put into words about what is \emph{really going on} in that paper; see Tao on \enquote{natural friction}~\cite[p7]{TaoDigestion} and Thurston on \enquote{human understanding}~\cite{thurston}.

\noindent\textbf{Extending Magyar--Titichetrakun}\quad
In Section~\ref{se:future-naps} we discuss the problem of \naps on varieties. In this connexion it may be useful
to extend the work of Magyar and Titichetrakun~\cite{MT17}  (see Theorem~\ref{th:SchindlerSofos19}) to forms with differing degrees, and to number fields by counting prime ideal factors.
Also,
an improved number of variables is likely possible~\cite{RM19,DW26}, although
this might adversely affect the number of prime factors.

\noindent\textbf{Extending Schindler--Sofos}\quad
One might extend the method of Schindler and Sofos~\cite{SchindlerSofos19}, discussed in  Appendix~\ref{ap:sieve}, to the case of differing degrees or number fields. A clear, concise, self-contained account of this kind seems like it would be a  valuable thing. Perhaps one could similarly extend the effective circle method of van Ittersum~\cite{vanIttersum17,vanIttersum20} at the same time.

One could try to allow a system of $m$ linear forms, as in Theorem~\ref{th:SchindlerSofos19}. However this may be of limited application.  It seems the linear forms would have to be \enquote{sufficiently linearly independent}, and it is not clear that a condition of this type can be made to hold in the proof of a result like Theorem~\ref{th:Dietmann17}, for example.
Improving the number of variables also seems less profitable here. The results of Schindler and Sofos are of most interest for large $n$. They also develop a more specialised and less standard version of the circle method, and it seems this would always require at least as many variables as the Magyar--Titichetrakun approach. See the end of Section~\ref{se:saturation_basics}.

\subsubsection{Almost-prime points}
\label{se:future-naps}

The loose notion of almost-prime points in Definition~\ref{de:naps} seems to merit further investigation. These next questions are imprecise in the following sense.

\begin{definition}\label{de:vague}
A question is \emph{vaguely answerable} or \emph{vague} if it remains to be seen both what shape of result would be desirable, and also how much effort on the part of the author and the reader would be proportionate.
\end{definition}

AI tools are most effective in the opposite situation, when a question can in principle be completely formalised. 
We even wonder if AI may be harder to use in the study of non-linear Diophantine equations in primes, since this field has no clear agreed-upon central results and questions at present. (The Bateman--Horn conjecture is linear in the prime variables,
while the Waring--Goldbach problem is only a satellite of the Goldbach conjecture, which is linear. The saturation problem is central for some, and \enquote{Birch--Goldbach} for others; but the latter is a catch-all term for homogeneous forms in primes~\cite{LiuXie26,BDLW10,LiuZhao21Survey}.)

\noindent\textbf{Existence}\quad
 We would especially like to see results like Theorem~\ref{th:Dietmann17}, with completely explicit values $n = n_{\mathrm{app}}$ that guarantee \naps, in the case of systems of relatively few forms with relatively small degrees.
 A reasonably concise treatment for a pair of cubic forms would be a good entry point into the work of Dietmann and Wooley~\cite{DietmannWooley26}, for example. (We have already hinted that imitating their proof in full generality for $n_{\mathrm{app}}$ may be not be a task for humans.)
As well as odd degrees one could allow a sufficiently indefinite (system of) quadratic form(s). Many of the relevant works are discussed in the introduction to~\cite{LSZ25}, in the first part of this introduction, or in Section~\ref{se:survey} below, although we did not find space to address systems of quadratic forms.

 
\noindent\textbf{An explicit count of prime factors}\quad
When one has a value of $n_{\mathrm{app}}$, one also hopes for an explicit bound on the numbers $\r$ occurring in Definition~\ref{de:naps}. This might be possible in Theorem~\ref{th:Dietmann17} using the argument of Bernert~\cite[Theorem~4]{Bernert23}, for example, but it certainly seems more than trivial.

\begin{remark}
    \label{re:hayles}
    The study of vague questions (as in Definition~\ref{de:vague}) means carrying out \emph{novel} scientific research in order to decide which research directions are worthwhile.
    This is not captured by Tao's notion of \emph{digestion} as the part of mathematics in which AI is of less help;
    digestion explains and improves an answer that is already known to be correct~\cite{TaoDigestion}. 
    Tao’s essay,
    written for a broad and nervous mathematical audience, is grounded in literature from a certain \enquote{comfort zone} of analytic philosophy and descriptions of mathematicians, and I think this may have made it less robust.
    Acting on this suspicion, I offer a refinement based on Hayles~\cite[p190]{HaylesUnthought}.
    My hope is that building on a broader range of sources will at least make it easier to offer alternatives to my reading when its  shortcomings become apparent.
    
    Following Peirce's classic account of the scientific method~\cite{Peirce}, the study of vaguely answerable questions can be understood as a deductive-inductive phase (prediction, experiment, and analysis of results) alternating with the \emph{abductive} phase of digestion. The term abductive 
    denotes inference to the best explanation. It is apt because as one digests the literature it is the definitions, conjectures, theorems, proofs and examples with the greatest {explanatory power} that are carefully selected.
In this model, inductive reasoning has a distinctive and particularly prominent part to play in
the study of vague questions: 
a given theorem counts as a good general answer to a vague question once one has tried it out on many particular cases. If with Lakatos~\cite[pp74-8]{lakatos} one separates creative \enquote{deductive guessing} and rigorous \enquote{trial and error} from genuine induction,
then this move could be the principal way that inductive reasoning is used in  mathematics.\footnote{%
    Even though Lakatos' characters are warned off inductive reasoning~\cite[pp77-8]{lakatos}, when his story is allowed to continue by restoring the original ending~\cite[editors' preface]{lakatos}, we see that induction ultimately plays exactly this key  r\^ole. This is not explicitly acknowledged, but is hinted at~\cite[p136,~(5)]{lakatos}.
	The characters analyse Epsilon’s new definitions and theorem by applying them to the examples they have already discussed~\cite[pp120,~126-9]{lakatos}. Most of them seem persuaded that Epsilon has given a good answer to the vaguely answerable question \enquote{why are polyhedra Eulerian}. This generalisation from examples can only be inductive reasoning, and it is necessary precisely because the question is vague; in this account non-vague mathematics has only deductive and abductive phases.
    
    It is true that Lakatos makes the inductive stage into a brief celebratory coda. However it would be very realistic to add more scientific work and uncertainty in the form of false starts, detailed proofs, and an example or two that is not so well explained by the ideas that the characters have seen.%
    }
    
    If science requires all three forms of reasoning, and if AI excels only at deduction, then we must certainly value the study of vaguely answerable  questions alongside the digestion of established results. 
    I do not think the situation is that straightforward\bZanyVersionOnly.\footnote{\input{Content/footnote}}\eZanyVersionOnly\bDeleteInZanyVersion; as the details are inessential I relegate them to~\cite[\enquote{A footnote}]{reviews}.\eDeleteInZanyVersion{}
    I nonetheless suggest, in the spirit of Hayles~\cite[p203]{HaylesUnthought},
    that in order to have a say in
    the direction and the structure of our field, we need to be ready to recognise
    \enquote{inflection points} at which an intervention could be effective.
    To do this we need to be familiar with the dynamics of the whole
    abduction-deduction-induction cycle. (See Thurston's \enquote{ecological effects}~\cite[p13]{thurston}.) 
    We must preserve the study of vaguely answerable questions in order to understand the inductive stage. 
    According to
Hayles~\cite[pp83,~204]{HaylesUnthought}, to find
    the inflection point,
     the whole of \enquote{the system in question}, that is mathematics, including our institutions, communities, and nonconscious technical objects, must be \enquote{interrogated closely and researched thoroughly}. 
\end{remark}

\phantomsection
\bookmarksetup{startatroot}
\addcontentsline{toc}{section}{\bDeleteForAI AI use statement and \eDeleteForAI acknowledgments}

\bDeleteForAI
\paragraph{AI use statement}

\input{Content/statement}
\eDeleteForAI

\paragraph{Acknowledgments}

\bRepeatedElsewhere
The author was supported by a Wallenberg Academy Fellowship.
A large portion of this work was composed during the Analytic Number Theory 2025 meeting at the Mathematischen Forschungsinstitut Oberwolfach, the  Elementare und Analytische Zahlentheorie 2026 meeting at the Bundesinstitut für Erwachsenenbildung, St.\@ Wolfgang im Salzkammergut, and the 2025 and 2026 annual meetings of the Simons Collaboration on Wave Turbulence at the Simons Foundation and Flatiron Institute. The author is grateful for the kind hospitality, good company and elegant environment provided by these institutions and their staff, and especially for the vital library of the Oberwolfach institute.
\eRepeatedElsewhere

The author is grateful to Damaris Schindler and Efthymios Sofos for their time and their assistance in composing Appendix~\ref{ap:sieve}; 
to Francesca Balestrieri for invaluable feedback on Remark~\ref{re:hayles};
to Julia Brandes for corrective actions in the cases $t\leq 2$; to Shuntaro Yamagishi for helpful comments; to  Anna Theorin Johansson, Victor Amberger and Esrafil Ali Molla for pointers regarding Section~\ref{se:future}; to Edison Au-Yeung for discussions around Example~\ref{ex:EK05};
and to Julia Brandes, Rainer Dietmann, Jan-Christoph Schlage-Puchta and Anna Theorin Johansson for insights into the typical size of the $h$-invariant of a system of cubic forms.

\section{Survey of previous work}\label{se:survey}

Around Theorems~\ref{th:Dietmann17}--\ref{th:boosted-corollary-12} we recorded some exciting recent insights in the general area of prime and almost-prime solutions. Here we survey those results which specifically concern \naps or saturation in the sense of Definitions~\ref{de:naps} and~\ref{de:saturation}.

\subsection{Lines and linear spaces}
\label{se:PreviousWork}

Besides the work of Magyar~\cite{Magyar26},
the most directly comparable result to ours appears as Lemma~3 of Br\"udern, Dietmann, Liu and Wooley~\cite{BDLW10}. We heavily paraphrase it in the language of Definitions~\ref{de:naps} and~\ref{de:saturation}.
In this form it will play a key r\^ole in our work.

\begin{theorem}[Br\"udern--Dietmann--Liu--Wooley, Lemma~3, reinterpretation]\label{th:BDLW10}
\leavevmode
   \begin{enumerate}[label=\textup{\alph*)}, ref=(\alph*)]
       \item\label{it:line}
       If $L$ is a line defined over $\Q$ in $\P$, then $L$ has \naps and finite relative saturation. Moreover  there exist integers $c_1,\dotsc,c_n$, satisfying $\gcd(c_1,\dotsc,c_n)=1$, such that $L$ has infinitely many rational points with homogeneous co-ordinates $(c_1p_1,\dotsc,c_np_n)$ for prime numbers~$p_i$.
       \item \label{it:naps}
       If $V$ is a projective variety over $\Q$, and $V$ has a sub-variety which has \naps (such as a line $L$), then $V$ has \naps.
   \end{enumerate}
\end{theorem}

\begin{proof}The statement in part~\ref{it:line} about $c_i$ and $p_i$ appears 
in the proof of the original~\cite[Lemma~3]{BDLW10}. Since there are infinitely many of these points, they are Zariski dense in the line. This implies that $L$ has finite relative saturation. By Definition~\ref{de:naps} it also has \naps since a generic linear transformation maps $L$ to a line not contained in any of the hyperplanes $x_i=0$.  
Part~\ref{it:naps} is immediate from Definition~\ref{de:naps}.
\end{proof}

For lines on cubic hypersurfaces, combining the main results of~\cite{BDL25} and~\cite{BernertHochfilzer25} we obtain:

\begin{theorem}[Brandes--Dietmann--Leep and Bernert--Hochfilzer]
    \label{th:BDLBH}
A cubic hypersurface in $\P$, defined over $\Q$, contains a line defined over $\Q$ once $n\geq 31$.
\end{theorem}

Though valuable, this result is not the most efficient way to produce almost-prime points on a cubic hypersurface. We will see below that $n\geq 11$ is already enough to have \naps.

For the analogous problem with higher-dimensional linear spaces, the best known result is~\cite[Theorem~1.3]{BernertHochfilzer25}:

\begin{theorem}[Bernert--Hochfilzer]
\label{th:DW03pairs}
A cubic hypersurface in $\P$, defined over $\Q$, contains an $m$-dimensional projective linear space over $\Q$ once
$$
n\geq
\frac52 m^2+ \frac{29}2 m+15 -2\cdot \1_{2\mid m},
$$
where $\1_{2\mid m}$ is 1 if $m$ is even and 0 otherwise.
\end{theorem}

To find lines on the zero locus of a pair of cubic forms $\f,\g$, one can
set $m=30$, apply Theorem~\ref{th:DW03pairs} to $\f$ to obtain a projective linear space, and then apply Theorem~\ref{th:BDLBH} to the hypersurface defined by $\g=0$ in that 30-dimensional linear space. We are grateful to Julia Brandes for this observation, which yields

\begin{corollary}
Let $V$ be a variety in $\P$, defined over $\Q$ by two cubic equations $\f=\g=0$. Then $V$ contains a line defined over $\Q$ so long as
$$
n\geq
\frac 52\cdot 30^2+\frac{29}2\cdot 30+13
= 
2\MM 698
.
$$
\end{corollary}

An alternative strategy to find lines on such varieties would have been to update Theorem~1.3 of Brandes~\cite{Brandes14}, following a hint at the end of Section~1 in the sequel~\cite{Brandes15definite} which leads one to Section~4 of the subsequent work of  Brandes~\cite{Brandes17}. According to our calculations this requires $n\geq 125\MM 471$. One can apply either strategy, and those described after Theorem~\ref{th:Dietmann17}, to linear spaces of higher dimension on the zero locus of a system of cubic forms.

For results beyond the cubic case, see the works of Brandes~\cite{Brandes14,Brandes15definite,Brandes17,Brandes15}, and those of Wooley~\cite{W97,W98Birch,W99,W98localSeeDW03End}. There are also the results of Lampert--Snowden--Ziegler~\cite{LSZ25} and 
Zahid~\cite{Zahid09} mentioned in our introduction, and Lemma~\ref{le:Schmidt85p280} below is relevant.

\subsection{Saturation}\label{se:saturation_basics}

We now turn to results on the saturation problem for projective varieties (as opposed to affine varieties, or orbits of groups). One could say that this is essentially a sieve problem. We start with a general principle. In the language of Definition~\ref{de:saturation}, the main result of Sofos and Wang~\cite{SofosWang19} gives us:\footnote{Their Theorems~1.2 and~1.4 in~\cite{SofosWang19} contain the word \enquote{smooth}, but their Corollary~1.3 and the proofs at the end of their Section~3 make it clear at once that this is a typographical error. Similarly, to make sense of the theorems  $\Omega(\prod_i x_i)$ should be read as $\Omega(\prod_{x_i(W)\neq 0} x_i)$.}

\begin{theorem}[Sofos and Wang]
    \label{th:SofosWang19}
    If $W\subseteq \P$ is $\Q$-unirational (and hence integral as a variety), then it has finite relative saturation.
\end{theorem}

A linear transformation of a unirational variety is unirational, and a generic linear transformation does not map $W$ into any of the hyperplanes $x_i=0$, so Definitions~\ref{de:naps} and~\ref{de:saturation}\ref{it:SofosWang19} immediately give us:

\begin{corollary}
       A positive-dimensional $\Q$-unirational projective variety has \naps.
\end{corollary}

Good explicit bounds can be proved for rational varieties.
For instance, Diamond and Halberstam~\cite[pp106--7]{DH96} show that  $x^2+y^2=z^2$ has infinitely many solutions such that $\Omega(xyz)\leq 17$ and $z-y=2$.
The relation $60\mid xyz$ is not hard to see\footnote{In fact some authors seem to read Diamond and Halberstam as studying solutions with $\Omega(xyz/60)\leq 17$, while we at first thought that it was $\omega(xyz)\leq 17$ that was meant. Comparison with~\cite[Table~1]{Marasingha10}, or following the citation on~\cite[p107]{DH96} to \cite[Table~1, p212; Theorem~1.4, pp282--3]{HR74} shows that it is indeed $\Omega(xyz)\leq 17$ that is treated.} and so we must have $\Omega(xyz)\geq 4$. Holdridge~\cite[Lemma~7.2]{Holdridge23I} shows that with finitely many exceptions $xy/\gcd(xy,60)$ must have at least 3 prime factors. With finitely many exceptions $z/\gcd(z,60)$ has a prime factor, so for $x^2+y^2=z^2$, we have a  lower bound of 8 for the saturation number.\footnote{It is intimated in~\cite[p107]{DH96} that this was previously observed by Kevin Ford, who determined in fact that there are 30 solutions in positive integers with $\omega(xyz/60)<3$.} 
Marasingha~\cite{Marasingha10} extended Diamond and Halberstam's method to give similar results for other rational curves (for which see also~\cite{Marasingha06}).

For certain cubic surfaces and three-folds, very small bounds are available for the saturation. See Theorems~1 and~2 in Wang~\cite{Wang15}; Theorem~1.5, Theorem~1.6 and Remark~4.7 in Sofos and Wang~\cite{SofosWang19}; and Table~1 in Wang and Yao~\cite{WangYao23}. Rather than directly applying a sieve, most of these results are obtained using the work of Green and Tao~\cite{GT08inverse,GT08mobius,GT10,GT12} and Green--Tao--Ziegler~\cite{GTZ12}, whose use in this context may have been first suggested in a remark after the proof of Lemma~3 of Br\"udern--Dietmann--Liu--Wooley~\cite{BDLW10}.

At last we arrive at the circle method, whose use for equations in prime and semi-prime variables and in the work of Magyar~\cite{Magyar26} was mentioned after Theorem~\ref{th:boosted-corollary-12}.
The Birch--Davenport circle method was first applied to the saturation problem by Magyar and Titichetrakun~\cite{MT17}. We use their machinery below in the form of Theorem~\ref{th:SchindlerSofos19}. Lemma~\ref{le:CM14} replaces their hypothesis on the Birch rank with~\eqref{eq:fjBirch}, which we then relate to the Schmidt $h$-invariant via Lemma~\ref{le:Schmidt85p280}.
Schindler and Sofos~\cite{SchindlerSofos19} subsequently gave improved results using several highly refined approaches. Indeed their main theorem represents the first use of the vector sieve in arbitrary dimension.
They develop a specialised version of the circle method, see for example the revised Lemma~\ref{le:lemma25} in Section~\ref{se:g}. In contrast, Magyar and Titichetrakun use the circle method to treat a polynomial system $\vec f(D\x+\vec s)$, uniformly in $0\leq s_i<D$ and with all constants having explicit dependence on $D$, and in that setting many standard estimates can be used directly. 
%
The results of Schindler and Sofos will be set out in full in Appendix~\ref{ap:sieve}, where we undertake some light maintenance work and offer some small improvements via Lemma~\ref{le:back-to-Birch} and Lemma~\ref{le:CM14}.

\subsection{Applications}\label{se:saturation_applications}

To prove our theorems we need to draw out some consequences of the results surveyed above.

As Sofos and Wang observe, one possible application of their Theorem~\ref{th:SofosWang19} above is to cubic hypersurfaces. For, in characteristic 0, any irreducible, non-conical cubic hypersurface of dimension at least 2 and with a rational point is unirational. Several versions of that principle appear in the literature\footnote{See the discussion after~\cite[Theorem~1]{BCT10} for a genealogy of this type of result. See Koll\'ar~\cite{Kollar01} for the case of positive characteristic, where it may be helpful to recall that \enquote{non-singular} can mean \enquote{regular, as a scheme}, that \enquote{smooth} can mean \enquote{geometrically regular, as a scheme}, and that these are not equivalent in characteristic $p$.}; we use a slight restatement of Colliot-Th\'el\`ene and Salberger's~\cite[Proposition~1.2]{CTS89}.

\begin{definition}\label{de:cone}
    A variety $V\subseteq\P$ is a \emph{cone} if there is a non-empty variety $A\subseteq \P$ such that every line through a point of $V$ and a point of $A$ is contained in $V$. The maximal $A$ is then called the \emph{apex} of the cone and is a point or a linear space. Let $V'$ be the projection of $V$ along $A$; then we say $V$ is a \emph{cone over $V'$},  and we have $\dim V = 1+\dim A+\dim V'$ where both $V'$ and $A$ are defined over the same field as $V$.
\end{definition}

\begin{proposition}[Restated special case from Colliot-Th\'el\`ene and Salberger]\label{pr:CTS89}
    Let $L$ be a $\Q$-linear subspace of $\P$ with dimension 3 or more. Let $W$ be a cubic hypersurface in $L$ defined over $\Q$ and with a $\Q$-rational point. One of the following holds:
    \begin{enumerate}[label=\textup{\arabic*.}, ref=\arabic*]
        \item \label{it:EllipticCone}
        $W$ is a cone over a $\Q$-irreducible, reduced cubic plane curve.
        \item \label{it:HasseFailureCone}
        $W$ is a cone over a cubic hypersurface $H$ such that $H(\Q)$ is empty.
        \item $W$ has a projective linear space over $\Q$ as a component.
        \item \label{it:saturation}
        $W$ is $\Q$-unirational.
    \end{enumerate}
\end{proposition}

\begin{proof}To deduce the proposition as stated above, we can assume that $W$ is integral over $\Q$, or else the third alternative holds. We can further assume $W$ is geometrically integral or else it is a cone over three conjugate lines, so that~\ref{it:EllipticCone} holds. 
Now if $W$ is non-conical then it is unirational by~\cite[Proposition~1.2]{CTS89}.
Otherwise, $W$ is a cone over a geometrically integral non-conical cubic hypersurface $H$. Unless~\ref{it:EllipticCone} or~\ref{it:HasseFailureCone} holds, $H$ is unirational, again by~\cite{CTS89}.\end{proof}

The last proposition is particularly useful when combined with the main theorem of Bonolis--Browning--Glas--Wang~\cite{BBGW26}:

\begin{theorem}[Bonolis--Browning--Glas--Wang]
    \label{th:HB10}
    Every cubic hypersurface defined over $\Q$ in $\P[9]$ has a $\Q$-rational point.
\end{theorem}

It follows that in case~\ref{it:HasseFailureCone} above we have $\dim H<8$; thus in cases~\ref{it:HasseFailureCone} and~\ref{it:EllipticCone} the apex of $W$ has dimension at least $
\dim W-8$. If the apex has positive dimension then $W$ contains a line defined over $\Q$. Thus, if $\dim W\geq 9$, then $W$ contains a line defined over $\Q$, or a unirational component. By Theorem~\ref{th:BDLW10} and the corollary to Theorem~\ref{th:SofosWang19} we obtain:

\begin{proposition}\label{pr:15Variables}
 Let $V$ be a cubic hypersurface defined over $\Q$ in a $\Q$-linear subspace of $\P$. If $\dim V\geq 9$ then $V$ has \naps. In particular, every cubic hypersurface defined over $\Q$ in $\P[10]$ has \naps.
\end{proposition}

Imitating the proof of the corollary to Theorem~\ref{th:DW03pairs} above, we obtain the result referred to below Theorem~\ref{th:Dietmann17}:

\begin{corollary}
Let $V$ be a variety defined over $\Q$ by two cubic equations $\f=\g=0$ in an $(n-1)$-dimensional $\Q$-linear space in $\P[m-1]$. Then $V$ has \naps once 
$$
n\geq
\frac52  \cdot 10^2+ \frac{29}2\cdot 10+13
= 
408.
$$
\end{corollary}

%% file: Content/footnote.tex
\bDeleteInPublicVersion Is AI for deductive reasoning, while digestion and vaguely answerable questions are for humans? I do not think the situation is that straightforward. \eDeleteInPublicVersion
It should already be clear that inductive reasoning is a core function of a modern AI system. What is more, a neural network is itself a kind of simple explanation of the training data, a piece of what Parisi~\cite[pp43,~45]{Parisi} calls \enquote{machine knowledge}, whose formation is analogous to abductive reasoning. 
    Thus abduction
    places us in
    \enquote{the alienating condition of thinking with and through machines}~\cite[p47]{Parisi}, and following Hayles~\cite[p67]{HaylesUnthought} one could say the same for the more deterministic processes of deduction and induction. Yet Parisi~\cite[p45]{Parisi} observes that this very predicament calls us to commit ourselves again to these same alienating forms of thought, as we
    \enquote{re-visit premises, axioms and truths} with both speculative and critical reason. 
    This surely echoes Benjamin's sometime claim that another new technology, the film camera,
    \enquote{has made possible a highly productive use of the human being's self-alienation}~\cite[XII]{BenjaminSecondVersion}. Indeed, say that we take mathematical works to come into existence only when particular readers \enquote{fill in the gaps, to realise the blueprint provided by the text}, \enquote{guided to the next step} by the \enquote{signs on the page} and their own \enquote{particular set of criteria}, in what  Rosenblatt~\cite[pp88,~129,~181]{Rosenblatt} named as an \emph{aesthetic transaction}. That still describes mathematical reading well (even if in other ways algorithms could complicate the transactional theory), and an AI system can now do all of it at the push of a button. Because these works were formerly available only after the~\enquote{secularized ritual} of academic initiation, much as \enquote{certain statues of gods are accessible only to the priest in the cella}, we are in precisely the situation analysed by Benjamin~\cite[IV--V]{Benjamin}.
    This has the corollary that by valuing digestion or vaguely answerable questions we might merely create a demand that new technologies will then satisfy~\cite[XIV, note~17]{Benjamin}.

%% file: Content/statement.tex
\bZanyVersionOnly
In the hope of clearing a way for other researchers I have made many 
statements about how scholarly works ought to be re-interpreted, and reserved footnotes in particular for that purpose. Such claims can be delicate in mathematics as they
inevitably touch upon the authors of those works.
I would like to be clear that I do not just \emph{take} responsibility for all such statements here; I \emph{am} in fact solely responsible for them, having arrived at them without any use of AI whatsoever. This seems worth mentioning since many norms of mathematical politeness are evaporating with the blast of AI. I hope that we will not try too hard to raise the ghosts of our dead morals, but will by studied intervention bring forth new and better ones.\eZanyVersionOnly

Opus 5.5 Max (Anthropic PBC) generated \enquote{referee reports} for earlier versions of this text, which are available on Figshare~\cite{reviews}.
It found many errors.
\bZanyVersionOnly
It offered disproportionately difficult corrections for all but the smallest mistakes, sometimes with persuasive reasoning. It also advocated a
\enquote{less suggestive} term than \naps, presumably something like \enquote{good points}, \enquote{bad points}, or \enquote{sesqui-serenized patafacile points}. BDLW points~\cite{BDLW10} does seem a reasonable alternative. \eZanyVersionOnly
\bRepeatedElsewhere AI chatbots 
were used to format bibTeX entries and edit images. \eRepeatedElsewhere
Opus 5.5 Medium was asked about $r_0$ and $\hat v$ in the revised Theorem~\ref{th:theorem16} and produced~\cite[\enquote{Theorem~1.6 constants}]{reviews}.
A weak version of Theorem~\ref{th:quintic}
by
Fable 5.2 Medium (Anthropic PBC) led the author to~\cite[p834]{Brandes14} which is used after Theorem~\ref{th:Dietmann17}.\bDeleteIfBothSplit{} Appendices~\ref{ap:RM26} and~\ref{ap:EK05} have their own AI use statements as they will appear in print separately. \eDeleteIfBothSplit
To the best of the author's recollection, these were all the ways in which AI was used in the preparation of this text.

%% file: Content/A2.tex
\section{Tapping the sieve}
\label{se:Main}

The goal of this section is to assemble the following result, and then to place it together with the theorems cited in our survey to prove the results described in the introduction. It will be proved in Section~\ref{se:import-complete}.

\begin{theorem}\label{th:greenery}
        Let $M$ be an $(n-1)$-dimensional $\Q$-linear subspace of $\P[m-1]$, and let $W=M\cap V$, where $V$ is defined 
        over $\Q$ in $\P[m-1]$ by a system of $t$ cubic equations.
        Taking homogeneous co-ordinates on $M$, we find that $W$ is defined in $M$ by a system of $t$ cubic equations $\ff=\0$ with integer coefficients in $n$ variables.
        Suppose that the Schmidt $h$-invariant (see Definition~\ref{de:h-invariant}) satisfies
        \begin{equation}\label{eq:greenery}
    h(\ff)>
    8t(t+1).
        \end{equation}
        Suppose further 
        that $\SHL[\ff]$ is positive, where $\SHL[\ff]$ is the classical singular series (see \eqref{eq:def-sing-series}). Then $\dim W=n-t-1$, and $W$ is geometrically integral with finite relative saturation and \naps.
\end{theorem}

It will be clear from the proof that somewhat similar results hold for systems of forms of any fixed odd degree.

Our theorem is deduced from Theorem~\ref{th:SchindlerSofos19}.
This result is a version of Magyar and Titichetrakun's~\cite[Theorem~1.1]{MT17}, modified using Lemma~\ref{le:CM14}.  It is a little technical, and nearly all of this section is devoted, in effect, to interpreting it.
We briefly recall some definitions from~\cite{SchindlerSofos19,Birch62,Schindler15}.

\begin{notation}
\label{no:fj-and-nonsing}
Let $\vec{f}$ be an $R$-tuple of homogeneous forms of the same degree $d\geq 2$, with integer coefficients, in $n$ variables. Let $V$ be the projective variety defined by $\vec{f}=\0$.

By a \emph{non-singular solution} to $\vec f=\0$, we mean a solution at which the Jacobian matrix of $\vec f$ is non-singular. Equivalently, a non-singular solution is one that represents a smooth point on a component of the projective variety $\vec f=\0$ with dimension $n-R-1$.

Let $\L=(\Li[1],\dotsc,\Li[m])$ be an $m$-tuple of pairwise linearly independent linear forms in $n$ variables with integral coefficients. Let $\li$ be the vector of coefficients of $\Li$, so that $\Li(\x)=\li\cdot \x$.

We define new forms by restricting to the subspace orthogonal to a set of $\li$.
For every $\jj\in\{0,1\}^m$ that satisfies $\jone<n$, fix some linearly independent vectors
$
\vec u_{\jj,1},\dotsc,\vec u_{\jj,n-\jone}\in \Z^n,
$
every one of which is orthogonal to all the vectors in $\{\li:j_i=1\}$.
Let $\y$ be a vector of $n$ variables. When $\jj$ is obvious from context we write
$$
\y = (\y^0,\y^1), \qquad
\y^0 = (y_i)_{i=1}^{n-\jone},\qquad
\y^1 
= (y_{n-\jone+i})_{i=1}^{\jone},
$$
and we define a form in $n-\jone$ variables according to
\begin{equation}
\FJ(\y^0) = \vec f \Big(\sum_{i=1}^{n-\jone} y_i \vec u_{\jj,i}\Big)
\label{eq:FJ-to-fj}
\end{equation}
We can compare this with $\vec f$ as follows.
We define $U_{\jj}$ to be the $n\times n$ integer matrix with columns
$$
\vec u_{\jj,1},\dotsc,\vec u_{\jj,n-\jone},\li[i_1],\dotsc,\li[i_{\jone}]
$$
where $(i_k)$ enumerates the indices $i$ at which $j_{i}=1$ is satisfied.
We 
note that $U_{\jj}$ is non-singular just when $\{\li:j_i=1\}$ is linearly independent. We have
$$
\FJ(\y^0) = \vec f(U_{\jj}\y)|_{\y^1=\0}.
$$
Define the homogeneous form $
\vec f_{U_{\jj}}$ in $n$ variables according to
$
\vec f_{U_{\jj}}(\y)=\vec f(U_\jj \y)
$.

When $\jj=\0$ we will choose the $\vec u_{\jj,i}$ to be the standard basis vectors, so that $U_{\0} =I_n$ and then $\vec f _{U_{\0}}=\vec f=\FJ[\0]$ holds. Schindler and Sofos~\cite{SchindlerSofos19} take $\Li(\x)=x_i$, use a different ordering of the variables so that they can take $U_\jj=I_n$, and write $\y^0$ as $\y$ by a slight abuse of notation. We do the same in Appendix~\ref{ap:sieve}, see \eqref{eq:fj}.

By pairwise linear independence of the $\Li$ we see that $U_{\jj}$ is non-singular when $\jone\leq 2$. For Theorems~\ref{th:Dietmann17},~\ref{th:quintic} and~\ref{th:greenery} we need only consider the case $\jone\leq 2$. We need Lemmas~\ref{le:back-to-Birch} and~\ref{le:CM14} to be stated in greater generality for use in Appendix~\ref{ap:sieve}, and it is also natural to state Lemma~\ref{le:Schmidt85p280} this way.


We use the $\g*$-invariant from~\cite[Lemma~2]{Schindler15}.
For each non-zero vector $\aa\in\Z^R$ let $\Phi_{\aa\cdot \FJ}$  be the polar form of $\aa\cdot \FJ$.
Let $\g*(\FJ)$ be maximal such that the equations
\begin{equation}
    \label{eq:aux-eq}
\Phi_{\aa\cdot \FJ}(\x^{(1)},\dotsc,\x^{(d-1)},\e[k])
=0
\qquad(k=1,\dotsc,n-\jone),
\end{equation}
have $\ll_{\vec{f},\jj,\epsilon} B^{(d-1)(n-\jone)-\g*(\FJ)+\epsilon}$ solutions in integers $|x_i^{(k)}|\leq B$. Note that here the implicit constant is not permitted to depend on $\aa$.
\end{notation}

\begin{remark}
    \label{re:uniformity}
    In practice, one counts solutions to \eqref{eq:aux-eq} by using the estimate
    $$
    \#\{ \y\in (\Z\cap [-B,B])^N:\vec g=\0\} \ll_{N,k,\deg g_1,\dotsc,\deg g_k} B^{\dim A_{\vec g}}
    $$
    where $A_{\vec g}$ is the affine variety $\vec g=\0$ and $\vec g$ is a system of $k$ polynomials. The degrees of the polynomials will be bounded in terms of $n, R$ and $d$ only, and so the estimate will certainly be independent of $\vec a$. See for example~\cite[pp294--5]{Schmidt85p280},~\cite[Lemma~3.1]{Dietmann15}.
\end{remark}

We see the next result as a slight generalisation of Theorem~1.1 of Magyar and Titichetrakun~\cite{MT17}, in which we impose a hypothesis involving $\g*$ in place of their
hypothesis\footnote{In~\cite{MT17} we think there is a typographical error in Proposition~1.2 and Lemma~3.2, where $2^{k-1}$ was intended in place of $2^k$. Following formula~(3.7) there, we find a use of \enquote{[5,~Corollary~[4]]} in which we believe $r|J|$ should be $(r+1)|J|$, see the comments above~\cite[Lemma~3.1]{SchindlerSofos19}. Consequently we suggest that the hypothesis in Proposition~1.2 of~\cite{MT17}, and hence in formula~(1.2) of~\cite{MT17}, is in fact \eqref{eq:MT17}. This would only insert a maximum with 6, which is arguably inconsequential, see Remark~\ref{re:quadrics}.}
    \begin{equation}
        \label{eq:MT17}
    n-\dim V^*(\vec f) > 
    \begin{cases}
        6&(d,R)=(2,1),\\
        R(R+1)(d-1)2^{d-1}&\text{otherwise},
    \end{cases}
    \end{equation}
    where $V^*$ is the famous Birch singular locus~\cite[Theorem]{Birch62}. We prove it in Section~\ref{se:import-complete}.

 \begin{theorem}\label{th:SchindlerSofos19}
   Adopt Notation~\ref{no:fj-and-nonsing}.
    Suppose that
    \begin{equation}
        \label{eq:fjBirch}
    \min_{\substack{\jj\in\{0,1\}^m \\ \jone\leq 2}}
    \g*(\FJ)+2\jone
    >
    \begin{cases}
        6&(d,R)=(2,1),\\
        R(R+1)(d-1)2^{d-1}&\text{otherwise}.
    \end{cases}
    \end{equation}
    Suppose also that $V$ is geometrically irreducible and the system of equations $\vec f(\x)=\0$ has a non-singular solution in $(0,1)^n$, and
non-singular solutions in $(\Z_p)^n$ for which $\L(\x)\in(\Z_p^*)^m$ for each prime $p$. Then $V$ has a
Zariski dense set of rational points, each 
represented by an integer vector at which each $\Li$ is non-zero with 
at most $2^8m^{3/2}R^2(R+1)(R+2)d(d+1)$ prime factors.
%
\end{theorem}



Note that~\cite{MT17} can be translated to our notation according to
\begin{equation}
\label{eq:MT17-notation}    
\mathcal F = \vec f,\quad F_i=f_i, \quad\mathcal L = \L,\quad r=R, \quad k=d,\quad
\operatorname{Rank}(\,\cdot\,)=n-\dim V^*(\,\cdot\,).
\end{equation}
The method is applicable to integer points on $\vec f=\vec v$ for general integral $\vec v$, see Remark~\ref{re:v}.
The quantity $2\jone$ in \eqref{eq:fjBirch} was chosen so that we can bound the left-hand side of \eqref{eq:fjBirch} in terms of the Birch singular locus. This choice costs us nothing, except in the case $(d,R)=(2,1)$ (see Remark~\ref{re:jone}).

\subsection{Roadmap}

To apply Theorem~\ref{th:SchindlerSofos19} we must estimate the invariant $\g*$ from \eqref{eq:aux-eq}, which we do in Section~\ref{se:import_SchindlerSofos19}, and we must show  that $W$ is irreducible with non-singular local solutions at which the $\Li$ are units, which we do in Section~\ref{se:solutions-in-units}. In order to prove Theorem~\ref{th:SchindlerSofos19} we need to show that \eqref{eq:fjBirch} is adequate to control certain local factors appearing in the sieve, and this occurs in Section~\ref{se:CM14}. Having carried out these duties we prove all our theorems in Section~\ref{se:import-complete}, in order of logical dependence. To do this we use several results from the survey in Section~\ref{se:survey}; the content of Appendix~\ref{ap:sieve}, however, is used only to prove Theorem~\ref{th:boosted-corollary-12}.

\subsection{Controlling the \texorpdfstring{$\protect\g*$}{g}-invariant}\label{se:import_SchindlerSofos19}


We first demonstrate that our hypothesis on $\g*(\FJ)$ in the last theorem is of the type which is usual in the circle method. We use Notation~\ref{no:fj-and-nonsing}.

\begin{lemma}
    \label{le:back-to-Birch}
    Let $\jj\in\{0,1\}^m$ and suppose that $\{\Li:j_i=1\}$ are linearly independent. 
    Let $V^*(\aa\cdot\FJ)$ be the variety in affine $(n-\jone)$-dimensional space defined by $\nabla(\aa\cdot \FJ)=0$; this is nothing other than a special case of the definition of $V^*(\vec f)$ by Birch as the variety on which the Jacobian has less than full rank.\footnote{Whereof see the clarification of Aleksandrov and Moroz~\cite{AM02BSL}.} Then the $\g*$-invariant from~\eqref{eq:aux-eq} satisfies
\begin{equation}
    \label{eq:singV}
    \g*(\FJ)+2\jone \geq n-\max_{\aa\in\Z^R,\aa\neq \0}
    \dim V^*(\aa\cdot \vec{f})\geq  n-\dim V^*(\vec f).
\end{equation}
If $V$ has codimension $R$ then we also have $
    n-\dim V^*(\vec f)\geq 
n-R-\dim \operatorname{sing}V$, where $\operatorname{sing} V$ is the projective singular locus and we define $\dim \emptyset=-1$.
\end{lemma}

\begin{proof}
    We can assume $\jone \leq n/2$ or the result is trivial.
    Now
    \begin{equation}
        \label{eq:BSL}
    V^*(\FJ)(\mathbb C) = \bigcup_{\aa\in\mathbb C^R,  \aa\neq \0} V^*(\aa\cdot\FJ).
    \end{equation}
From~\cite[Lemma~3.1]{Dietmann15}, or from the proof of~\cite[Theorem~1]{Schindler15}, we learn that
$$
\g*(\FJ) \geq n-\jone-\max_{\aa\in\Z^R,\aa\neq \0} \dim V^*(\aa\cdot \FJ).
$$
Now 
from the case $R=1$ of~\cite[Lemma~3.1]{SchindlerSofos19} we find that \eqref{eq:FJ-to-fj} implies
$$
n-\jone-\dim V^*(\aa\cdot \FJ)
\geq n-\dim V^*(\aa\cdot \vec{f}_{U_\jj})-2\jone,
$$
which is equal to $n-\dim V^*(\aa\cdot {\vec{f}})-2\jone$ since the matrix $U_\jj$ was invertible.
We thus arrive at
\begin{equation}
    \label{eq:Dietmann15Schindler15}
    \g*(\FJ)+2\jone \geq n-\max_{\aa\in\Z^R,\aa\neq \0}
    \dim V^*(\aa\cdot \vec{f}).
    \end{equation}
    Now $V^*(\aa\cdot \vec{f})$ is contained in $V^*(\vec{f})$, so this proves \eqref{eq:singV}. We briefly recall the usual proof of the inequality below \eqref{eq:singV}. By definition
    $$
    \dim(V^*(\vec f)\cap \{\vec f=\0\})=1+\dim \operatorname{sing} V.
    $$
    Let $P$ be a complex point of $V^*(\vec f)\cap \{\vec f=\0\}$; without loss of generality $P$ lies in
    $$
    \left(\bigcup\nolimits_{\aa:a_1\neq 0} V^*(\aa\cdot\vec{f})
    \right)\cap\{f_1=\dotsb=f_R=0\}.
    $$
    When $f_2=\dotsb=f_R=0$ and $\nabla(\aa\cdot \vec{f})=0$ with some $a_1\neq 0$, then the condition $f_1=0$ holds automatically, and can be omitted. So, near $P$, we see that $V^*\cap \{\vec f=\0\}$ is cut out in $V^*$ by only $R-1$ equations. Since $P$ was arbitrary, 
\begin{equation*}
\dim V^*(\vec{f})-(R-1)
\leq
    1+\dim \operatorname{sing}V.\qedhere
\end{equation*}
\end{proof}

We hope this demonstrates that $\g*(\FJ)$ is nothing to be frightened of.
For applications of the type considered here, we will in fact use a different kind of bound.


\begin{definition}\label{de:h-invariant}
    Define $h(\vec{f})$ to be the smallest integer for which
\[
\aa\cdot \vec{f}
=
g_1\cdot g'_1
+\dotsb+
g_{h(\vec{f})}\cdot
g'_{h(\vec{f})}
\]
for some $\aa\in\Z^R\setminus\{\0\}$ and some homogeneous polynomials $g_i,g'_i$ of positive degree in $n$ variables with rational coefficients~\cite{Schmidt85p280}; we call this as the Schmidt $h$-invariant.

Define $h(\FJ)$ 
as above, with $n-\jone$ in place of $n$~\cite{SchindlerSofos19}.
\end{definition}

\begin{lemma}[Schmidt, Baily--Lampert]\label{le:Schmidt85p280}
    Let the integer-valued function $\varphi$ be as in Schmidt~\cite[p280, Proposition~III]{Schmidt85p280}; this function is computed in~\cite[p292, Lemma~23.2]{Schmidt85p280} and satisfies $\varphi(2)=\varphi(3)=1,$ $\varphi(4)=3$,  $\varphi(5)=13$, and $(d-2)!\leq \varphi(d)\leq d!/(\log 2)^d$. Further letting $C(d,\Q)=(2^{d-1}-1)(d-1)^{2} \binom{d}{\lfloor d/2\rfloor}$ as in Baily and Lampert~\cite{BailyLampert25},
    we have
    \begin{align}
        h(\vec{f})&\leq \varphi(d)\lfloor \g*(\vec{f})\rfloor\label{eq:Schmidt85p280}
        \\
        h(\vec{f}) &\leq 
        C(d,\Q)R(n+R-1-\dim V^*(\vec f))
        \label{eq:BailyLampert-BSL}
        \\
        h(\vec{f}) &\leq 
        C(d,\Q)(n-\max_{\aa\in\Z^R,\aa\neq \0}
    \dim V^*(\aa\cdot \vec{f}))
        \leq C(d,\Q) \g*(\vec{f})
        \label{eq:BailyLampert-g}
    \end{align}
    If $\jj\in\{0,1\}^m$ and the forms $\{\Li:j_i=1\}$ are linearly independent then we have
    \begin{equation}\label{eq:h-slice}
        h(\vec f) \leq h(\FJ)+\jone.
    \end{equation}
\end{lemma}
 
Although today we will use only Schmidt's bound \eqref{eq:Schmidt85p280}, it seems worth emphasizing that the  estimates \eqref{eq:BailyLampert-BSL} and \eqref{eq:BailyLampert-g} of Baily and Lampert are superior for large $d$, we think for $d\geq 13$. Note also that for a given $\vec f$, neither of \eqref{eq:BailyLampert-BSL} and \eqref{eq:BailyLampert-g} follows from the other.

\begin{proof}[Proof of the lemma]
The inequality \eqref{eq:Schmidt85p280} is the result of Schmidt cited in the lemma. Baily and Lampert~\cite[Lemma~2.12]{BailyLampert25} prove \eqref{eq:BailyLampert-BSL}, and \eqref{eq:BailyLampert-g} follows by applying \eqref{eq:BailyLampert-BSL} to the forms $\vec a\cdot \vec f$ and invoking Lemma~\ref{le:back-to-Birch}. To prove \eqref{eq:h-slice}, we can assume $\jone\leq n$ or else the result is trivial. By \eqref{eq:FJ-to-fj} we have
$$
\aa\cdot \vec f_{U_\jj}(\y)
=
\aa\cdot \FJ(\y^0)
+\sum_{\substack{i=1,\dotsc,\jone}} y_{n-\jone+i}\cdot g'_{n-\jone+i}(\y),
$$
for some non-constant forms $g'_i$. Thus $ h({\vec f_{U_\jj}}) \leq h(\FJ)+\jone$ and as $U_{\jj}$ is non-singular, we have $h({\vec f_{U_\jj}})=h({\vec f})$ by definition of $h$. The conclusion follows.
\end{proof}

\begin{corollary}
If $\jj\in\{0,1\}^m$ and the forms $\{\Li:j_i=1\}$ are linearly independent, then
    $
    \g*(\FJ)+2\jone \geq h(\vec f)$ when $d=3$ and $
    \g*(\FJ)+2\jone \geq h(\vec f)/13$ when $d=5$.
\end{corollary}

\begin{remark}\label{re:jone}
    Since \eqref{eq:h-slice} contains $\jone$ and not $2\jone$, we could in fact replace \eqref{eq:fjBirch} with $h(\vec f)>R(R+1)(d-1)2^{d-1}$ by using $h$ instead of $\g*$ throughout the proof. This is not so useful, since $h(\vec f)$ can be as small as $\frac{1}{2}(n-\dim V^*(\vec f))$ when $d=2$.
\end{remark}

\subsection{Local solubility and geometry}
\label{se:solutions-in-units}

We continue to use Notation~\ref{no:fj-and-nonsing}.

\begin{lemma}\label{le:Schmidt82singular-integral}
 If $d$ is odd or $V$ has a smooth real point, then the Zariski closure of the real points of $V$ has an irreducible component of dimension at least $n-R-1$.
\end{lemma}

\begin{proof}
If $d$ is odd then, by the engagingly written argument in Section~2 of Schmidt~\cite{Schmidt82}, there is a $\mathbb Q$-linear space $L$ in $\P$, of projective dimension $n-R-1$, such that the orthogonal projection of the real points $V(\mathbb R)$ onto $L$ is surjective. Although the cited work concerns cubic forms, the section to which we refer uses only the fact that the degrees of the forms are all odd. 

If $V$ has a smooth real point $P$, the claim follows as in 
the usual argument for positivity of the singular integral, see for example\bDeleteIfFolkloreSplit{} Remark~\ref{re:standard-sing-series-positivity} in Appendix~\ref{ap:RM26}.\eDeleteIfFolkloreSplit\bAddIfFolkloreSplit~\cite[\enquote{A well-known fact\dots}]{folklore}.\eAddIfFolkloreSplit
\end{proof}

\begin{lemma}\label{le:solutions-in-units}
Write $\SHL$ and $\sigma_p$ 
for the standard Hardy--Littlewood singular series and $p$-adic density 
(see \eqref{eq:def-sing-series} and \eqref{eq:sigma-p}).
    Suppose that $\g*(\vec f)> R(R+1)(d-1)2^{d-1}$. Then $\dim V = n-R-1$ and $V$ is geometrically integral. Suppose further that either $\SHL>0$, or that 
    $\sigma_p>0$ for all $p\ll_{\vec{f}} 1$, or that
    $V$ has a smooth $\Q_p$-point
    for all $p\ll_{\vec{f}} 1$; suppose also that the conclusion of Lemma~\ref{le:Schmidt82singular-integral} holds.
    Then $\vec f=\0$ has a non-singular solution in integers for which $\Li[1]\dotsm\Li[m]\neq 0$.
\end{lemma}

To prove this lemma we apply the work of\bDeleteIfFolkloreSplit{} Appendix~\ref{ap:RM26}\eDeleteIfFolkloreSplit\bAddIfFolkloreSplit~\cite{folklore}\eAddIfFolkloreSplit.

\begin{proposition}[Quasi-folklore\bDeleteIfFolkloreSplit, see Appendix~\ref{ap:RM26}\eDeleteIfFolkloreSplit\bAddIfFolkloreSplit~\cite{folklore}\eAddIfFolkloreSplit]
\label{pr:folklore-dense-smooths-dupe}
Suppose that $\vec G$ is a system of $R$ integral polynomials, all of degree greater than unity, with leading parts $\vec g$. Let $w$ be a non-negative compactly supported function in $L^1(\mathbb R)$, and let $\bm{\zeta}$ be a non-zero real vector with $\vec{g}(\bm{\zeta})=\0$. Let $D= \sum \deg G_i$.
Let the Hardy--Littlewood singular series $\SHL[\vec G]$, and the singular integral $\JHL[\vec G]$, be defined according to
 \begin{gather}
     \label{eq:def-exp-int}
     \JHL[\vec G]=
\int_{\mathbb R^R} J(\bm{\theta})\,d\bm{\theta},\quad
    J(\bm{\theta}) =\int_{\mathbb R^n}
    e( \bm{\theta}\cdot\vec{g}(\x))
\prod_{i=1}^n
w\left(x_i-\frac{\zeta_i}{2\|\bm{\zeta}\|_\infty}\right)\,d\x,
\\
    \SHL[\vec G]=\sum_{\substack{q\in \N\\ \aa \parmod q\\\gcd(\aa ,q)=1}}q^{-n}
S_{q,\aa} ,\quad S_{q,\aa} = 
     \sum_{\y \parmod q}
    e_q(\aa\cdot \vec G(\y)),
\label{eq:def-sing-series}
 \end{gather}
 whenever the infinite sum and the $\bm\theta$-integral converge.
Then
\begin{enumerate}[label=\textup{\Roman*)}, ref=(\Roman*)]
    \item 
    If $\SHL[\vec G]$ converges absolutely, then 
the system of equations $\vec G=\0$ defines 
a geometrically integral affine variety $A_{\vec G}$ of codimension $R$.\label{it:application-integral-CI-dupe}
\item \label{it:global-dense-smooths-dupe}
If the series $\SHL[\vec g]$ associated to the homogeneous parts also converges absolutely, and
$\JHL[\vec G]\SHL[\vec G]>0$,
and
for each $q\in\N$ and each $\y\in\Z^n$ both of $\JHL[\vec G(\y+q\x)]$ and $\SHL[\vec G(\y+q\x)]$ converge absolutely and
\begin{equation}
    \label{eq:quant-weak-approx-dupe}\;
\sum_{\substack{\vec G(\vec X )=\0\\\mathclap{\vec X\equiv \y\parmod q}}} \;\,\prod_{i=1}^n
w\left(\tfrac{X_i-y_i}{qB}-\tfrac{\zeta_i}{2\|\bm{\zeta}\|_\infty}\right)
   = (\JHL[\vec G(\y+q\x)]\SHL[\vec G(\y+q\x)]\!+o(1))
   B^{n-D}
\end{equation}
as $B\to \infty$, then for any finite collection of non-constant linear forms $\{L_i\}$, non-singular integer solutions to $\vec G=\0$ at which $\prod L_i\neq 0$ are Zariski dense in $A_{\vec G}$.
\end{enumerate}
\end{proposition}

\begin{proof}[Proof of Lemma~\ref{le:solutions-in-units}]
    We apply Skinner~\cite[Theorem]{Skinner97} with $K=\Q$, $m=R$, $\vec G=\vec f$ as the parameters.  By replacing Lemmas~2 and~4 of Skinner with Lemma~2 of Schindler~\cite{Schindler15}, we can insert 
     $\g*(\vec f)> R(R+1)(d-1)2^{d-1}$ in place of the  hypothesis on $\dim V_{\mathrm{sing}}$ in Skinner's theorem. Skinner's conclusion is precisely the usual \enquote{quantitative weak approximation} statement \eqref{eq:quant-weak-approx-dupe} obtained by use of the circle method, with $w$ being the indicator function of an interval and with $\JHL,\SHL$ absolutely convergent. 
    By Proposition~\ref{pr:folklore-dense-smooths-dupe}\ref{it:application-integral-CI-dupe}, $V$ is geometrically integral of the expected dimension. Since $\SHL$ converges absolutely, the existence of smooth $\Q_p$-points for all small $p$ implies that $\sigma_p>0$ for those $p$, which implies that $\SHL>0$; moreover, choosing $\bm \zeta$ appropriately, we have $\JHL>0$ as this quantity is the limit, as $\delta$ approaches 0, of $\delta^{-R}$ times the measure of an $O(\delta)$-neighbourhood of a real manifold of dimension at least $n-R$. See for example\bAddIfFolkloreSplit~\cite[\enquote{A well-known fact\dots}]{folklore}\eAddIfFolkloreSplit\bDeleteIfFolkloreSplit{} \eqref{eq:standard-evaluations} and Remark~\ref{re:standard-sing-series-positivity} in Appendix~\ref{ap:RM26}\eDeleteIfFolkloreSplit.
     The result now follows by Proposition~\ref{pr:folklore-dense-smooths-dupe}\ref{it:global-dense-smooths-dupe}.
\end{proof}

\subsection{Local factors}\label{se:CM14}

To prove Theorem~\ref{th:SchindlerSofos19} we need to show that $\g*$ can play the r\^ole of
the Birch rank in 
the article~\cite{MT17} of Magyar and Titichetrakun.
The main difficulty is~\cite[Proposition~1.2]{MT17}, which we handle with the following lemma.

\begin{lemma}
    \label{le:CM14}
    Let $p$ be a prime, and for $t\in\mathbb N$ 
    define
    \begin{align*}
        M(p^t;0)&= \# \{\x\in ([1, p^t]\cap\Z)^n: p^t\mid \vec f(\x)\}.
        \\
        M(p^t;m)&= \# \{\x\in ([1,p^t]\cap\Z)^n: p^t\mid \vec f(\x),p\nmid \Li[1](\x)\dotsm\Li[m](\x)\}.
    \end{align*}
    Assume \eqref{eq:fjBirch}.
    Then there is a positive $\epsilon_0$, depending only on $\vec f$ and $\L$, such that for each $m'\in\{0,m\}$ we have
    \[
    \lim_{t\to \infty} p^{-t(n-R)} M(p^t;m')
    =
    1-\frac{m'}{p}+O_{\vec f,\L}(p^{-1-\epsilon_0}).
    \]
\end{lemma}

\begin{corollary}
We have
     $\sigma_p = 1+O_{\vec f,\L}(p^{-1-\epsilon_0})$ and $\gamma_p = \frac{m}{p}+O_{\vec f,\L}(p^{-1-\epsilon_0})$ under the assumption of \eqref{eq:fjBirch}, where we set
    \begin{align}
    \label{eq:sigma-p}
     \sigma_p &= \lim_{t\to \infty} p^{-t(n-R)} M(p^t;0),
     \\
    \nonumber
     \gamma_p &= 1-\sigma_p^{-1}\lim_{t\to \infty} p^{-t(n-R)} M(p^t;m).
    \end{align}
\end{corollary}

\begin{remark}\label{re:v}
We have $\sigma_p=\sigma_p(\0)$ and $\gamma_p=\gamma_p(\0)$ in
    the notation of Magyar and Titichetrakun~\cite{MT17}. There is no obstacle to treating $\sigma_p(\vec v)$ and $\gamma_p(\vec v)$, that is, replacing $\vec f$ by $\vec f-\vec v$ for an integer vector $\vec v$; we omit this for simplicity.
\end{remark}

\begin{proof}[Proof of lemma]
    First note that the limit exists by the proof of~\cite[Lemma~3.2]{MT17}.  
    Set
    \[
    E(p^t;\jj)
    =
    \#
    \{\x\in (\Z/p^t\Z)^{n}: \vec f(\x) \equiv \0 \parmod{p^t}, p^{j_i}\mid \Li(\x)~(1\leq i\leq m)\}.
    \]
    We immediately have
    \begin{equation}
        \label{eq:inclusion-exclusion-0}
        M(p^t;0)= E(p^t;\0).
    \end{equation}
    We use inclusion-exclusion to estimate $M(p^t;m)$. This gives
    \begin{align}
    \label{eq:inclusion-exclusion-1}
    M(p^t;m)&\geq E(p^t;\0)
    -\sum_{i=1}^{m}
    {E(p^t;\vec{e}_i)},
    \\
    \label{eq:inclusion-exclusion-2}
    M(p^t;m)
    &\leq
    E(p^t;\0)
    -\sum_{i=1}^{m}{{E(p^t;\vec{e}_i)}}
    +
    \sum_{1\leq i<j\leq m}{{E(p^t;\vec{e}_i+\vec{e}_j)}}.
    \end{align}
    For $\jone\leq 2$, recall the non-singular matrix $U_\jj$ and the vectors $\y^0,\y^1$ from Notation~\ref{no:fj-and-nonsing}.
    Define
    \[
    E(p^t;\jj,\y^1)
    =
    \#
    \{\y^0\in (\Z/p^t\Z)^{n-\jone}: \vec f_{U_\jj}(\y) \equiv \0 \parmod{p^t}\}.
    \]
    We can assume that $p$ is large in terms of $\vec f$ and $\L$, and so $U_{\jj}$ is invertible modulo $p$. Hence
    $$
    E(p^t;\jj) =
    \sum_{\substack{\y^1\parmod{p^t}\\ p\mid \y^1}}
    E(p^t;\jj,\y^1).
    $$
    Now note that for $\y^1$ fixed, $f_{U_\jj}$ has precisely $\FJ$ as its leading part, and so by a standard argument as in~\cite[Lemma~A.4]{MT17} we have
    $$
    \sum_{\y^0\parmod{p^t}}
    \exp\Big(2\pi i\frac{\aa\cdot\vec f_{U_\jj}(\y)}{p^t}\Big)
    \ll_{\vec f}
    p^{t(n-\jone-\frac{\g*(\FJ)}{R(d-1)2^{d-1}}+\epsilon)}
    $$
    when $\gcd(\aa,p)=1$. Therefore
    \begin{equation}
    \label{eq:slicing}
    E(p^t;\jj,\y^1) = p^{t(n-\jone-R)}+O_{\vec f,\L}(p^{t(n-\jone-R)-(\frac{\g*(\FJ)}{R(d-1)2^{d-1}}-R)+\epsilon}),
    \end{equation}    
    so long as
    \begin{equation}
        \frac{\g*(\FJ)}{R(d-1)2^{d-1}}>R.
        \label{eq:Theta-first-assumption}
    \end{equation}
    We need to know $M(p^t;m')$ up to a multiplicative factor $(1+O(p^{-1-\epsilon_0}))$. Applying the estimate \eqref{eq:slicing} will give us
    \begin{equation}\label{eq:slicing-redux}
    E(p^t;\jj) =
    \sum_{\substack{\y^1\parmod{p^t}\\ p\mid \y^1}}
    E(p^t;\jj,\y^1)
    =
    p^{t(n-R)-|\jj|_1}
    +O_{\vec f,\L}(p^{t(n-R)-1-\epsilon_0})
    \end{equation}
    provided that
    \begin{equation}\label{eq:Theta-second-assumption}
        \frac{\g*(\FJ)}{R(d-1)2^{d-1}}
        >1+R-|\jj|_1.
    \end{equation}
    So long as \eqref{eq:Theta-first-assumption} and \eqref{eq:Theta-second-assumption} hold for all $|\jj|_1\leq 2$, we can substitute \eqref{eq:slicing-redux} into \eqref{eq:inclusion-exclusion-0}--\eqref{eq:inclusion-exclusion-2} to obtain
    \[
    M(p^t;m') = p^{t(n-R)}-m'p^{t(n-R)-1} + O_{\vec f,\L}(p^{t(n-R)-1-\epsilon_0}),
    \]
    for $m'=0,m$, which is the conclusion of the lemma.
    Since \eqref{eq:Theta-first-assumption} and \eqref{eq:Theta-second-assumption} follow from \eqref{eq:fjBirch}, this completes the proof.
\end{proof}

\begin{lemma}\label{le:MT17-K}
In Proposition~1.1 of Magyar and Titichetrakun~\cite{MT17}, instead of assuming the hypothesis (1.2) appearing there, we can assume $\g*(\vec f)>R(R+1)(d-1)2^{d-1}$. We can also replace the hypothesis of their Lemma~3.2 with $\g*(\vec f)>R(R+1)(d-1)2^{d-1}$, and 
the definition of $K$ in (A.25) with
$ K= 2^{1-d}
    \g*(\vec f)$.

All their other results continue to hold 
if we replace their hypothesis (1.2) with \eqref{eq:fjBirch} everywhere it is invoked.
\end{lemma}

\begin{proof}
    All the uses of $K$ stem from~\cite[Lemma~A.2]{MT17}, which is a result of Birch~\cite[Lemma~3.3]{Birch62}. This can be replaced with Lemma~2 of Schindler~\cite{Schindler15}, see also Dietmann~\cite{Dietmann15}, to effect the desired substitution in~(A.25). It immediately follows that we can change the hypothesis in their Lemma~3.2 and Proposition~1.1 from (1.2) to $\g*(\vec f)>R(R+1)(d-1)2^{d-1}$.
    
For the other results we will need to replace their Proposition~1.2 with our Lemma~\ref{le:CM14}, which applies under the hypothesis \eqref{eq:fjBirch}. In the notation of~\cite{MT17} this hands us
\begin{equation}
    \label{eq:proposition12}
    \sigma_p (\0)= 1+O_{\vec f,\L}(p^{-1-\epsilon_0}),\qquad\gamma_p (\0)= \frac{m}{p}+O_{\vec f,\L}(p^{-1-\epsilon_0}),
\end{equation}
see Remark~\ref{re:v}. Magyar and Titichetrakun use their Proposition~1.2, their (1.12), or the bounds
$$
    \sigma_p (\0)= 1+O_{\vec f,\L}(p^{-2}),\qquad\gamma_p (\0)= \frac{m}{p}+O_{\vec f,\L}(p^{-2}),
$$
in two places: in the proof of Lemma~2.3, specifically
    below their (2.21) and in their (2.22) and (2.26), and below their (2.30) in the proof of Theorem~1.2. In each case we only need $\sum_p p^{-1-\epsilon_0}$ to be finite, and hence \eqref{eq:proposition12} suffices.
\end{proof}

\subsection{Proofs of the theorems}\label{se:import-complete}

\begin{proof}[Proof of Theorem~\ref{th:SchindlerSofos19}]
As mentioned below \eqref{eq:MT17-notation}, we will always take $\vec v=\0$ in the article of Magyar and Titichetrakun~\cite{MT17}.

By Lemma~\ref{le:MT17-K} we can replace the hypothesis~\cite[(1.2)]{MT17} of Magyar and Titichetrakun with \eqref{eq:fjBirch}. 
To obtain Theorem~\ref{th:SchindlerSofos19} from their Theorem~1.1,
it remains to show 
\begin{itemize}
    \item that $J(\0)\prod_p\sigma_p^*(\0)$ is positive, so that infinitely many almost-prime solutions are counted by their $\mathcal M^\epsilon_{\mathcal F,\mathcal L}(N)$;
    \item and that these solutions correspond to Zariski dense points on $V$.
\end{itemize}
In the setting of Theorem~\ref{th:SchindlerSofos19}
the system $\vec f=\0$ has  a non-singular real solution, $\vec X\in(0,1)^n$, say. By considering a neighbourhood of $\vec X$, the affine cone $\vec f=\0$ contains a collection of non-singular real solutions $\vec X'$ which are Zariski dense.
From the closing remarks in the proof of~\cite[Lemma~A.1]{MT17}, and the opening remarks in the proof of~\cite[Lemma~4.6]{MT17}, we see that the box $[0,N]^n$ can be replaced with any product of intervals contained therein. We can take a box $N\mathcal B_0$ where $\mathcal B_0$ is an arbitrarily small box with $\vec X'$ at its centre. 
We also assumed in Theorem~\ref{th:SchindlerSofos19} that  
$\vec f=\0$ has non-singular solutions in $\Zp$ for which all the $\Li$ are $p$-adic units. We then have $J(\0)\prod_p\sigma_p^*(\0)>0$ 
by the usual argument, see the observations at the end of~\cite[p1\MM 492]{MT17}.
Moreover the points represented by the solutions $\x$ can be made to lie arbitrarily close to the point represented by any $\vec X'$. They are therefore Zariski dense in $V$, and we are done.
\end{proof}

\begin{proof}[Proof of Theorem~\ref{th:greenery}]
Since we speak of relative saturation for $W$, we have already fixed homogeneous co-ordinates on $\P[m-1]$. Let these be given by
 $\L^{(0)}=(\Li[1]^{(0)},\dotsc,\Li[m]^{(0)})$, say.
Fix homogeneous co-ordinates $\x = (x_1,\dotsc,x_n)$ on $M$ also. Then the $\Li^{(0)}$ are linear forms in $\x$ with rational coefficients. Choose an integer $\theta$, depending only on $M$, such that the linear forms defined by
$\Li(\x)=\theta\Li^{(0)}(\x)$
all have integral coefficients, and discard any which are uniformly zero. Note that
$$
\Omega(\Li[1]^{(0)}\dotsm\Li[m]^{(0)})
\ll_M
\Omega(\Li[1]\dotsm\Li[m]),
$$
so it will suffice to find points on $W$ for which the forms $\Li$, with integral coefficients, are all non-zero with a bounded number of prime factors in total.

By assumption the hypotheses of Lemmas~\ref{le:Schmidt82singular-integral} and~\ref{le:solutions-in-units} are satisfied with $d=3$, $R=t$ and $\vec f=\ff$. This shows that $W$ is geometrically integral, verifying the first conclusion of the theorem. It also produces a solution to $\ff=\0$ in integers, say $\vec X \in\Z^n$, which is non-singular and for which the $\Li$ are non-zero.

We now set
\begin{align*}
    \tau &= \prod_{i=1}^m \Li(\vec X),
   &
\Lambda &=\{ \lambda \vec X + \tau\vec Y : \lambda\in \Z, \vec Y\in\Z^n\},
\end{align*}
so that
$$\Li(\vec X)\mid \Li(\x)\quad \text{for all}\quad \x\in\Lambda.$$
Now $\Lambda$ is a full rank sub-lattice of $\Z^n$ and $\vec X$ is a primitive integral vector in $\Lambda$, and so we can write $\Lambda = N\Z^n$ and $\vec X=N\bm 1$, where $\bm 1= (1,\dotsc,1)\in\Z^n$ and $N$ is a non-singular integer matrix.
We then define forms in $\x'=(x'_1,\dotsc,x'_n)$ by
\begin{align}
\label{eq:substitution}
\ff'(\x') &= \ff(N\x'),
&\Li'(\x') &= \frac{\Li(N\x')}{\Li(\vec X)}.
\end{align}

Now $h(\ff')=h(\ff)$ by Definition~\ref{de:h-invariant}, so that by Lemma~\ref{le:Schmidt85p280} and the assumption in Theorem~\ref{th:greenery} we have
$$
    \min_{\substack{\jj\in\{0,1\}^m \\ \jone\leq 2}}
    \g*(\FJ)+2\jone
    >
8t(t+1)=R(R+1)(d-1)2^{d-1}.
$$
Since $\Li(\vec X)\mid \Li(N\x')$ for all $\x'\in \Z^n$, the forms $\Li'$ have integer coefficients,
and we have arranged that $\bm 1$ is a non-singular integral solution to $\ff'=\0$ with
$$
\Li[1]'(\bm 1) = \dotsb = \Li[m]'(\bm 1) = 1.
$$
We can also assume the $\Li^{(0)}$, and hence the $\Li'$ are pairwise linearly independent; for if $a\Li=b\Li[j]$ with $ab\neq 0$ then we can pass to $\P[m-2]$ by dropping one of the co-ordinates. 
Hence we can apply Theorem~\ref{th:SchindlerSofos19} to $\ff'$ and $\L'$, with $\bm 1$ as the $p$-adic solution for every $p$ and with $\frac{1}{2}\cdot\bm1$ as the real solution.
This shows that $W$ has finite relative saturation.  Since the hypotheses of the theorem are all invariant under $\operatorname{GL}_m(\Q)$, we also have \naps.
\end{proof}

\begin{proof}[Proof of Theorem~\ref{th:boosted-corollary-12}]
In either part of the theorem, the hypotheses of Lemmas~\ref{le:Schmidt82singular-integral} and~\ref{le:solutions-in-units} are satisfied. Thus $V$ is geometrically integral and $\vec f=\0$ has a non-singular solution in non-zero integers (and hence non-zero real numbers). Without loss of generality we can take these to be positive integers. The second part of the theorem is then precisely the revised Theorem~\ref{th:theorem14} and Corollary~\ref{th:corollary12} of Schindler and Sofos, which appear in Appendix~\ref{ap:sieve}, with the substitution \eqref{eq:back-to-Birch}.
 The first part of the theorem follows exactly as in the proof of Theorem~\ref{th:greenery} which appears directly above, taking $m=n$ and
$\L^{(0)}=\x,
$
and observing that \eqref{eq:fjBirch} holds by assumption.
\end{proof}

\begin{proof}[Proof of Theorem~\ref{th:Dietmann17}]
We will prove something stronger: let $M$ be an $(s-1)$-dimensional $\Q$-linear space in $\P[m-1]$ and let $W$ be a sub-variety of $M$ defined by $t$ cubic equations $\ff=\0$ in $s$ variables. Provided $s>400\MM 000 t^4$,  we will show by induction on $t$ that $W$ has \naps.

    This follows very closely the proof of Dietmann's~\cite[Theorem~1.3]{Dietmann17} which appears in Section~6 of that work. We merely indicate the changes that are required.  
    
In Dietmann's proof $\ell_{\Q}(\aa\cdot\vec{C})$ is the minimal number of linear equations needed to define a linear space on which the non-trivial $\Q$-linear combination $
\aa\cdot \vec{C}
$ vanishes.  The minimal value of  $\ell_{\Q}(\aa\cdot\vec{C})$ is equal to 
$h(\vec{C})$, since for each $i$ at least one of the polynomials $g_i$ and $g'_i$ from Definition~\ref{de:h-invariant} must be linear~\cite[Lemma~1.1]{Dietmann17}.
    
 For us the number of cubic forms $C_i$ will be $t$ instead of $r$, to avoid confusion with the parameter $\r$ appearing above. 
 We also write the vector $\vec{C}$ with bold type instead of plain.
    
We begin with the cases $t=1$ and $t=2$. These follow from Proposition~\ref{pr:15Variables} and the corollary to Proposition~\ref{pr:15Variables} above, rather than the results quoted by Dietmann.

We follow Dietmann to the bottom of~\cite[p499]{Dietmann17}. Where he uses \enquote{asymptotic formula~(2)} from his introductory remarks, we instead appeal to Theorem~\ref{th:greenery} to conclude that $W$ has \naps if the singular series is positive.

We next construct $F_1,\dotsc,F_q$ as Dietmann does; we need them to vanish on a rational linear space of dimension $s-399\MM 999qt^3$ instead of $s-400\MM 000qt^3$, which indeed holds since the first display on~\cite[p500]{Dietmann17} is not sharp. Thus, where Dietmann finds a rational zero of $C_1,\dotsc,C_t$ we in fact find a projective line, and $W$ has \naps by Theorem~\ref{th:BDLW10}.

In the final part of Dietmann's argument he constructs a linear space $V$ such that the sub-variety of $V$ defined by $F_{q+1}=\dotsb=F_t=0$ is contained in $C_1=\dotsb=C_t=0$ and satisfies the inductive hypothesis. We are then done by Theorem~\ref{th:BDLW10}\ref{it:naps}.
\end{proof}

\begin{proof}[Proof of Theorem~\ref{th:quintic}]
    Let $\SHL[F]$ be the singular series associated to $F$. We first claim that if 
    \begin{equation}
        \label{eq:pos-sing-series-quintic}
    \g*(F)>2^6\cdot 4\MM 562\MM 912
    \end{equation}
    then $\SHL[F]>0$. Zahid~\cite{Zahid09} showed that any quintic form in more than $4\MM 562\MM 911$ variables has non-trivial zeroes in $\Zp^n$ for every $p$. Now in the work of Brandes~\cite{Brandes17} we take
    $$
    \mathbb K = \Q, \quad d=5,\quad m=1,\quad s=n,\quad R=1,\quad 
    \gamma_{\mathbb K}^{(p)}(1,1,5)\leq 4\MM 562\MM 912.
    $$
We may replace $s-\dim \operatorname{Sing}^* \vec F$ by $\g*(F)$ in her Lemma~3.3, as a short examination of the proof confirms. Under the condition \eqref{eq:pos-sing-series-quintic}, her Lemma~5.1 then shows that $\sigma_p>0$, that is in her notation $\chi_p>0$,
 for all primes $p$.

 Let $m=n$ and $\L=\x$, and define $F^\jj$ as in Notation~\ref{no:fj-and-nonsing}. We claim that if $\SHL[F]>0$ and
    $$
    \min_{\substack{\jj\in\{0,1\}^m \\ \jone\leq 2}}
    \g*(F^\jj)-2\jone >(5-1)2^{5}=2^7,
 $$
 then $H$ has finite absolute saturation. This follows exactly as in the proofs of Theorems~\ref{th:SchindlerSofos19} and~\ref{th:boosted-corollary-12} above.

Taking our work so far together with the corollary to Lemma~\ref{le:Schmidt85p280}, we see that if $h(F)>t$, where
 $$
    t=13\cdot 2^6\cdot 4\MM 562\MM 912,
 $$
 then $H$ has finite absolute saturation; since this condition $h(F)>t$ is preserved if $F$ is composed with an invertible linear transformation, we also find that $H$ has \naps.
 
 Otherwise, by Definition~\ref{de:h-invariant}, we have
 $$
 F = \sum_{i=1}^{t} g_i\cdot g_i'
 $$
 for some pairs of homogeneous forms $g_i,g_i'$ with rational coefficients and positive degree. Since $F$ has degree 5, we can assume that the first form, $g_i$, in each pair has degree $1$ or $3$, and we can assume that these $g_i$ have integer coefficients. Setting $C_i = g_i^3$ or $g_i$ respectively, we obtain a system $\vec C$ of $t$ cubic forms such that the variety $V$ defined by $\vec C=\0$ is contained in $H$. By Theorem~\ref{th:Dietmann17}, the variety $V$ has \naps if
 $$
 n>400\MM 000 t^4 \approx 8.308\cdot 10^{43},
 $$
 and by
 Theorem~\ref{th:BDLW10}\ref{it:naps} the same is then true for $H$.
\end{proof}

\clearpage
\appendix
\phantomsection
\addcontentsline{toc}{section}{Appendices\texorpdfstring{\preappendix}{}}

\bAddIfFolkloreSplit\bAddIfCounterexamplesSplit\section*{Appendices}\eAddIfCounterexamplesSplit\eAddIfFolkloreSplit

\bDeleteIfBothSplit
\bDeleteInZanyVersion\section*{Appendices}\eDeleteInZanyVersion
\bZanyVersionOnly
\Bordertrue
\vspace*{\fill}
\begin{center}

{\fontfamily{qpl}\selectfont\bfseries\Huge Appendices}

\end{center}
\vspace{.75cm}
\vfill
\clearpage
\Borderfalse
\eZanyVersionOnly
\eDeleteIfBothSplit

%% file: Content/A3.tex
\newcommand{\C}{\mathbb C}
\renewcommand{\E}{\mathscr E}
\renewcommand{\S}{\mathfrak{S}}
\newcommand{\calI}{\mathscr I}
\renewcommand{\G}[1][i]{g_{#1}}
\renewcommand{\GG}{\vec{g}}
\newcommand{\Gn}{\vec{g}^\natural}
\renewcommand{\f}[1][i]{f_{#1}}
\renewcommand{\ff}{\vec{f}}
\newcommand{\xx}[1][i]{\x^{(#1)}}
\newcommand{\yy}[1][i]{\y^{(#1)}}
\renewcommand{\fj}{\ff^\jj}
\newcommand{\jl}{\lvert\vec{j}\rvert_1}
\newcommand{\ang}[1]{\langle #1\rangle}
\newcommand{\PPh}[1][\af]{\Phi_{#1}}
\newcommand{\Ph}[1][i]{\Phi_{#1}}
\newcommand{\PP}{\vec{P}}
\newcommand{\Pmax}{P_{\max}}
\newcommand{\Pmin}{P_{\min}}
\newcommand{\kk}{\vec{k}}
\newcommand{\tK}{\widetilde{K}}
\newcommand{\gd}{g^\dagger}
\newcommand{\Kd}{K^\dagger}
\newcommand{\tT}{\widetilde{\Theta}}
\newcommand{\al}{\bm{\alpha}}
\newcommand{\Sw}{S_w(\al)}
\newcommand{\gnorm}{\|\Gn\|}
\newcommand{\tP}{\widetilde{\vec{P}}}
\theoremstyle{plain}
\newtheorem*{theorem11}{Theorem 1.1 of~\cite{SchindlerSofos19}, revised version}
\newtheorem*{corollary12}{Corollary 1.2 of~\cite{SchindlerSofos19}, revised version}
\newtheorem*{theorem14}{Theorem 1.4 of~\cite{SchindlerSofos19}, revised version}
\newtheorem*{theorem15}{Theorem 1.5 of~\cite{SchindlerSofos19}, revised version}
\newtheorem*{theorem16}{Theorem 1.6 of~\cite{SchindlerSofos19}, revised version}
\newtheorem*{lemma25}{Lemma 2.5 of~\cite{SchindlerSofos19}, revised version}

\section{After Schindler and Sofos}
\label{ap:sieve}

Schindler and Sofos~\cite{SchindlerSofos19}  provided a version of the Birch--Davenport circle method which produces effective bounds on the Sarnak saturation number, in a high degree of generality, and above all scaling well with the number of variables. 
A careful reading reveals that
their $\Upsilon$ can be replaced with $dR$, allowing their results to apply for any number of forms with any fixed degree, but that their Theorem~\ref{th:theorem15} needs a few more variables. We mitigate this, and then reduce the number of variables in their other theorems, by use of Lemmas~\ref{le:back-to-Birch} and~\ref{le:CM14}.
Note that this appendix has thus far been invoked only in the proof of Theorem~\ref{th:boosted-corollary-12}, and so we can freely use lemmas appearing above.

\emph{Throughout the whole of this appendix, we discard from among our previous notations all that was particular to cubic forms, and adopt without reserve the notation of Schindler and Sofos.} To lighten the reader's burden, we thoroughly review all relevant definitions in Section~\ref{se:notation} below, even at the cost of some slight redundancy. The bare essentials stand thusly: $t$ and $C_i$ no longer have any special meaning, $\ff$ remains a vector of $R$ forms of degree $d$ in $n$ variables, we now write $\B*(\ff)$ for the Birch rank $n-\V$. We continue to use the invariant $\g*(\ff)$ from~\cite[Lemma~2]{Schindler15}. The symbol $\fj$ now denotes the restriction of $\ff$ to \(\bigcap_{j_i=1}\{x_i=0\}\). Moreover, writing $\ff_{\vec k}(\x)=\ff(k_1x_1,\dotsc,k_nx_n),$ we now introduce 
\[
\gd(\ff)=\inf_{\substack{\jj\in\{0,1\}^n\\\vec k\in\N^n}}\g*(\fj_{\vec k})+2\jl,
\]
an abbreviation which will see heavy use. Lemma~\ref{le:back-to-Birch} reveals that
\begin{equation}
    \label{eq:back-to-Birch}
\gd(\ff) \geq
\inf_{\vec k\in\N^n}\B*(\ff_{\vec k})= \B*(\ff)
,
\end{equation}
which allows one to replace $\gd$ by $\B*$ in all of the theorems below if desired.

The \emph{level of saturation} of a variety is the infimum of the real numbers $u$ such that there is a Zariski dense set of rational points for which every co-ordinate $x_i$ has $P^-(x_i)\geq |x_i|^{1/u}$, where $P^-$ is the smallest prime divisor function, see Definition~\ref{de:level} and the adjacent remark.

The expression $\theta' = \theta'(\ff)$ is as on~\cite[p4]{SchindlerSofos19} with $2^{1-d}\gd(\ff)$ in place of $K$.

\phantomsection\namedlabel{cond:units}{1.3}
The  theorems of Schindler and Sofos all assume:
\begin{equation*}
    \ff=\0 \text{ has non-singular solutions in } (0,1)^n \text{ and in } (\Z_p^\times)^n
\text{ for every prime } p.
\tag*{\cite[(1.3)]{SchindlerSofos19}}
\end{equation*}


\begin{remark}\label{re:equation13}
With work one could replace $\Z_p^\times$ with $\Z_p\setminus p^m\Z_p$ for $p\ll_{\ff} 1$, see \cite[top of p28]{SchindlerSofos19} and Remark~\ref{re:using-1.3}. We think the change of variables in \eqref{eq:substitution} offers an easier path.
\end{remark}

For the reader's convenience we immediately set out the main theorems of Schindler and Sofos, with all our proposed revisions. 
These theorems will be proved at the end of Section~\ref{se:g}. The first two theorems are proved by the multidimensional vector sieve.

\phantomsection
\begin{theorem11}\namedlabel{th:theorem11}{1.1}
\label{thm:mainvector}
There exists a positive absolute constant $c_0$ such that whenever 
the forms $f_1,\ldots,f_R\in \Z[x_1,\ldots,x_n]$ of degree $d\geq 2$
satisfy~\cite[(\ref{cond:units})]{SchindlerSofos19}
and
\begin{align*}
\gd(\ff)
&>
8
&&\text{if }(d,R)= (2,1),
\\
\gd(\ff)
&>
2^{d-1}(d^2-1)R^2,
&&\text{otherwise},
\end{align*}
then we have for all large enough $B\geq 1$, 
\[
\#
\Big\{
\x \in ((0,B]\cap\N)^n:\ff(\x)=\0,
P^-(x_1\dotsm x_n)>
B^{
\theta'
\frac{\log \log n}
{c_0\log n}
}
\Big\}
\gg_{\ff}
\frac{B^{n-Rd}}{(\log B)^n}
,\]
where the constant $\theta'$ satisfies $\theta'\gg_{d,R} 1$.
\end{theorem11}

\phantomsection
\begin{theorem14}\namedlabel{th:theorem14}{1.4}
In addition to the hypotheses of Theorem~\ref{th:theorem11}, suppose that the projective variety $V_{\ff}$ defined by $\ff=\0$ is geometrically irreducible of codimension $R$, which is to say that $V_{\ff}$ is the geometrically irreducible complete intersection of the hypersurfaces $f_i=0$. Then $V_{\ff}$ has finite
level of saturation, and with $\theta'$ as before, the
level of saturation
is at most  
\[ 
\frac{c_0\log n}
{
\theta'
 \log \log n}.
\]
\end{theorem14}

    The assumptions about $V_{\ff}$ can in fact be deduced from the other hypotheses of the theorem, see Lemma~\ref{le:solutions-in-units} or\bAddIfFolkloreSplit~\cite{folklore}\eAddIfFolkloreSplit\bDeleteIfFolkloreSplit{} Proposition~\ref{pr:folklore-integral-CI} in Appendix~\ref{ap:RM26}\eDeleteIfFolkloreSplit.

Substituting from \eqref{eq:back-to-Birch}, one can show that the revised theorem contains the original.
Note that, as we have removed the quantity $\Upsilon$ from the original theorem, it
now yields a non-empty range for $n$ for any fixed pair $(d,R)$. In particular, we can now remove the condition $d\geq 5$ in the original corollary to Theorem~1.1.

\phantomsection
\begin{corollary12}\namedlabel{th:corollary12}{1.2}
There exists a
positive
absolute constant $c_1$ such that 
whenever
$f$
is a non-singular
form with integer coefficients
of degree $d\geq 2$
 in more than $\max\{2^{d-1}(d^2-1),8\}$
variables
that fulfils~\cite[(\ref{cond:units})]{SchindlerSofos19}
then the following estimate
holds for all large enough $B\geq 1$:
\[
\#
\Big\{
\x \in ((0,B]\cap\N)^n:f(\x)=0,
P^-(x_1\cdots x_n)>
B^{\frac
{c_1 \log \log n}
{d \log n}
}
\Big\}
\gg
\frac{B^{n-d}}{(\log B)^n}
.\] 
The solutions with $P^-(x_1\cdots x_n)>
B^{\frac
{c_1 \log \log n}
{d \log n}}$ are then Zariski dense in $\{f=0\}$.
\end{corollary12}

    
Because $\g*$ need not be an integer,
our recension of Theorem~1.5 requires some extra wiggle-room (except in the case of a single quadratic form). We measure this with a parameter $\epsbar$. This theorem is proved with the Rosser--Iwaniec sieve.

\phantomsection
\begin{theorem15}\namedlabel{th:theorem15}{1.5}
Let $d\geq 2$ and 
$\epsbar\in(0,1]$.
For any forms $f_1,\ldots,f_R\in \Z[x_1,\ldots,x_n]$ of degree $d$
satisfying~\cite[(\ref{cond:units})]{SchindlerSofos19} and
\begin{align*}
\gd(\ff)&>6&&\text{if }(d,R)=(2,1),
\\
  \gd(\ff)&\geq \epsbar +
R(R+1)(d-1)2^{d-1}  &&\text{otherwise,}
\end{align*}
we have for all large enough $B\geq 1$, 
\[
\#
\Big\{
\x \in ((0,B]\cap\N)^n:\ff(\x)=\0,
P^-(x_1\cdots x_n)>
B^{ \frac{\theta'}{3.75 n}}
\Big\}
\gg_{\ff}
\frac{B^{n-Rd}}{(\log B)^n}
,\]
where $\theta'$ satisfies $\theta'\gg_{d,R,\epsbar} 1$.
\end{theorem15}

As with the other theorems, this also holds with $\gd$ replaced by $\B*$. Since  $\B*(\ff)$ is an integer, one should then take $\epsbar=1$, whereupon the constant in $\theta'\gg_{d,R} 1$ will no longer depend on $\epsbar$. For this theorem only, the number of variables required when $d=2,R=1$ is larger than that printed in~\cite{SchindlerSofos19}; this is due to a limitation of our Lemma~\ref{le:CM14} above, which fills a small gap in the original. The point seems almost  moot, see Remark~\ref{re:quadrics}.


Our version of Schindler and Sofos' Theorem~1.6 will be followed by some caveats. This theorem is proved by the weighted sieve.

\phantomsection
\begin{theorem16}\namedlabel{th:theorem16}{1.6}
Let $d\geq 2$.
Given any $R$ forms $f_1,\ldots,f_R\in \Z[x_1,\ldots,x_n]$ of degree $d$
satisfying~\cite[(\ref{cond:units})]{SchindlerSofos19}
and   
$\gd(\ff)
>
(d^2-1)R^22^{d-1},
$
we have for all $r_1>r_0$
and all large enough $B\geq 1$, 
\begin{multline*}
    \#
\Big\{
\x \in ((0,B]\cap\N)^n:\ff(\x)=\0,
P^-(x_1\cdots x_n)
>B^{1/\widehat{v}},
\Omega(x_1\cdots x_n) 
\leq   r_1
\Big\}
\\
\gg_{\ff}
\frac{B^{n-Rd}}{(\log B)^n}
,
\end{multline*}
where $\widehat{v}$ and $r_0$ are as in~\cite[Section~1.5]{SchindlerSofos19}.
\end{theorem16}

In our setting we will not prove the bounds 
$\widehat{v}=O_{d,R}(n)$, 
$
r_0=O_{d,R}(n \log  n)
$ from the original Theorem~1.6. To apply the revised theorem the reader must therefore return to the definitions there and compute at least an upper bound for $r_0$; however see~\cite[\enquote{Theorem~1.6 constants}]{reviews}. Note that the original theorem contains a misprint, putting $(d^2-1)R2^{d-1}$ where one easily verifies that $(d^2-1)R^22^{d-1}$ should appear; that expression then dominates the other terms.

\subsection{Notation}\label{se:notation}

Earlier we adopted all the notation of~\cite{SchindlerSofos19} and abandoned the former meaning of $C_i$ and $t$. 
As advertised, we want to gather all the relevant definitions into one place. This seems particularly necessary since we are about to slightly expand upon that notation.

\begin{remark}\label{re:Zariski-and-non-sing}
    We continue to equip $\Q$-varieties with the standard Zariski topology over $\Q$, rather than the geometric Zariski topology, see Remark~\ref{re:Zariski} above. We continue to refer to non-singular solutions in the sense of Notation~\ref{no:fj-and-nonsing}.
\end{remark}

\begin{notation}
\label{no:SchindlerSofos19}
    From~\cite[p8]{SchindlerSofos19}: When a binary relation precedes a vector, the expressions on each side are to be evaluated component-wise. Thus $\y\leq \x$ means $y_i\leq x_i$ for all $i$, and $p^\jj\mid\x$ means $p^{j_i}\mid x_i$ for all $i$, and $|\y|\leq \x$ means $|y_i|\leq x_i$. Additionally  $\ang{\,\cdot\,}$ is the component-wise product, so that $\ang{\kk\y}$ is the vector with components $k_iy_i$; we put $\widetilde{\kk}=\prod k_i$ for the product of the entries and $k_{\max},k_{\min}$ for the maximal and minimal entries. We use the analytic number theorist's typical notation $e(\,\cdot\,), e_q(\,\cdot\,), O(\,\cdot\,), \ll$ in the usual way. All  implicit constants are permitted to depend on $\ff$.

    From~\cite[p1, p9]{SchindlerSofos19}: Write $\x$ for vectors of $n$ variables and $\e[1],\dotsc,\e[n]$ for the standard basis vectors.
    We fix once and for all an $R$-tuple  $\ff(\x)$  of homogeneous forms of degree $d\geq 2$ with integer coefficients. We write  $\GG(\y)$ for an $R$-tuple of polynomials (not necessarily homogeneous) in a vector of $n$ variables $\y$ with degree $d$ and leading part $\Gn$; systems of this type will be constructed from $\ff$ in various different ways. Write $\PP$ for a vector in $[1,\infty)^n$.

    From~\cite[pp9--10]{SchindlerSofos19}: $w$ is a smooth function $\mathbb R\to [0,\infty)$ with $\operatorname{supp}(w)\subseteq[-2,2]$, while $\z\in[-1,1]^n$ and
    $$
    S_w(\bm{\alpha})
    :=
    \sum_{\y\in\Z^n}
    \prod_{i=1}^n
    w\left(\frac{y_i}{P_i}-z_i\right)
    e(\bm{\alpha}\cdot\vec{g}(\y)).
    $$
    In fact $w$ is later taken to 
    satisfy
    \begin{equation}
        \label{eq:eta}
    [-\eta/4,\eta/4]\subseteq
\operatorname{support}(
w)\subseteq
[-\eta/2,\eta/2]
    \end{equation}
where $\eta$ is any small fixed positive constant (say $0.1$). It is harmless to interpret it as taking this form throughout, and for simplicity we will always do so.

    From~\cite[p4, p9, p13]{SchindlerSofos19}: The Birch rank $\B*(\Gn)=n-\V$ is the codimension of the affine variety $V^*$ defined in $\C^n$ by
    $$
    \operatorname{rank}\left(
    \left(\frac{\partial g_i^\natural(\x)}{\partial x_j}\right)_{1\leq i \leq R,1\leq j\leq n}
    \right)<R.
    $$ 
    We write
    \begin{equation*}
    K = 2^{-(d-1)}\B*(\Gn)
    \qquad\text{or}\qquad
    K = 2^{-(d-1)}\B*(\ff),
    \end{equation*}
    according to context (there is no ambiguity as, whenever both definitions make sense, they will always give the same value).
    
    From~\cite[p21]{SchindlerSofos19}: We further write
    $$
    \Theta = \frac{\B*(\ff)}{R(d-1)2^{d-1}}.
    $$
    
    From~\cite[pp21--2]{SchindlerSofos19}: We write $\jj$ for a vector in $(\Z_{\geq0})^n$. If moreover $\jj \in \{0,1\}^n$ then we write
    \begin{equation}
        \label{eq:fj}
    \fj(\x)
    = \ff(\x)|_{x_i=0\text{ if }j_i=1}.
    \end{equation}
    That is, the variables in the positions indicated by 1's in the vector $\jj$ are understood to be equal to zero. In particular $\fj$ is a polynomial in $n-\jl$ free variables. (This is compatible with Notation~\ref{no:fj-and-nonsing}; if $m=n$, $\Li(\x)=x_i$ and $U_\jj=I_n$ then our definition of $\FJ(\y^0)$ there differed merely in the labelling of the variables.) We then define
    $
    \B*(\fj)
    $
    as above, remembering that this refers now to a codimension in
    $\C^{n-\jl}$, and we write
    $$
    \Theta(\jj) =\frac{\B*(\fj)}{R(d-1)2^{d-1}}.
    $$
    
   Following the standard definition~\cite[p20]{SchindlerSofos19}, write
   \begin{equation}
       \label{eq:sigma_p-g}
    \sigma_p(\vec{g}(\x)) = \lim_{t\to\infty} p^{-t(n-R)}\#
    \{\mathbf s\in (\Z/p^t\Z)^{n}: \vec{g}(\mathbf s) \equiv \0 \parmod{p^t}\}.
   \end{equation}
   When we simply write $\sigma_p$ it is always $\sigma_p(\ff)$ that is meant, as is the case in~\cite[end of p27 and onwards]{SchindlerSofos19}\bDeleteIfFolkloreSplit{} and indeed in \eqref{eq:sigma-p} above\eDeleteIfFolkloreSplit.
%
    As on~\cite[p23]{SchindlerSofos19}, set\footnote{Not to be confused with $E(B;\vec{m})$, defined on~\cite[p28]{SchindlerSofos19}, of which we have no need.}
    \[
    E(p^t;\jj)
    :=
    \#
    \{\x\in (\Z/p^t\Z)^{n}: \vec{f}(\x) \equiv \0 \parmod{p^t}, \,p^{\jj}\mid \x\},
    \]
        where the system of forms in question is always $\ff$.
        
    Two definitions from~\cite[pp21--2]{SchindlerSofos19} can then be glossed as 
    \begin{align*}
        \sigma_p(p^{\jj} \mid\x)&= \lim_{t\to\infty} p^{-t(n-R)} E(p^t;\jj)
        \\
    \delta(\jj) &= p^{\jone} \sigma_p(p^{\jj} \mid\x).
        \end{align*}
        
There are two editions of the singular series and integral to consider.
The first, from~\cite[pp18--19]{SchindlerSofos19}, is denoted by the symbols \(\S(Q),\S,J_w(Q),J_w\) and as we will not be concerned with the exact values of these we will not repeat the definition. 
The second version of the singular series and integral, $\S(\ff,W),$ and $ \mathscr{J}_w(\ff,W),$ are defined on~\cite[p29]{SchindlerSofos19}.  They involve quantities~\cite[p28]{SchindlerSofos19}
\begin{gather}\nonumber
    z=z_0(\ff)\in \N,
    \qquad
    W=\prod_{p\leq z_0}p,
  \qquad
    \y\in (\Z\cap [1,W])^n,
    \\
    \bm{\zeta}\in(0,1)^n,\qquad\ff(\bm{\zeta})=\0.
        \label{eq:zeta2}
\end{gather}
Here we have already fixed $m(\ff)=1$, which is the choice ultimately taken by
Schindler and Sofos (see Remarks~\ref{re:equation13} and~\ref{re:using-1.3}).
Note that the quantities $\S(\ff,W),$ and $ \mathscr{J}_w(\ff,W),$ depend implicitly on $\y$ and $\bm \zeta$, see Lemma~\ref{le:eval-sing-int-series} below.
From the definition of $X_{\vec{l}}$ on~\cite[p40]{SchindlerSofos19} onwards the contraction $\S(\ff)=\S(\ff,W)$ is also frequently used; here $W$ is as above and $\S(\ff)$ should not be mistaken for the standard Hardy--Littlewood singular series $\SHL$.

The number $z_0$ is always assumed to be sufficiently large in terms of $\ff$, and $\bm\zeta$ is always chosen away from $\zeta_i=0,1$, so that\footnote{There is a typographical error in the range for $\eta$ printed between~\cite[(4.3)--(4.5)]{SchindlerSofos19}, but the intention is clearly along the lines presented here.}
      \begin{equation*}
\operatorname{support}
\left(w\left(\,\cdot\,-\frac{\zeta_i}{2\max_j|\zeta_j|} \right)\right)
\subseteq (\eta,1-\eta),
      \end{equation*}
        with $\eta$  as in \eqref{eq:eta}.
        Additionally, we must somehow choose
$\y$ so that for each $p\leq z_0$ we have~\cite[(4.2)]{SchindlerSofos19}
\begin{equation}
    \label{eq:sigma_p_positive}
    \sigma_p(\ff(\y+W\x))>0.
\end{equation}
This $\y$ appears in the second half of~\cite{SchindlerSofos19} and is distinct from the vector of variables in $\GG(\y)$, which appears in the first half and was mentioned near the start of Notation~\ref{no:SchindlerSofos19}.
%
%

To read the second half of~\cite{SchindlerSofos19} it is essential to remember that by~\cite[(4.3)]{SchindlerSofos19},
$$
\mathscr A
= \{\x\in\Z^n:\ff(\x)=\0,\x\equiv \y\parmod W\}.
$$

    From~\cite[p10]{SchindlerSofos19}: 
    Write
    \[
    \G^\natural(\y) = d! \sum_{1\leq j_1,\dotsc,j_d\leq n} g^{(i)}_{j_1,\dotsc,j_d}y_{j_1}\dotsm y_{j_d} ,
    \]
    where permutations of the $j_i$ leave the coefficients unchanged. Define
    \[
        \Ph[i](\yy[1],\dotsc,\yy[d]) =
        d! \sum_{1\leq j_1,\dotsc,j_d\leq n} g^{(i)}_{j_1,\dotsc,j_d}y^{(1)}_{j_1}\dotsm y^{(d)}_{j_d}.
   \]
\end{notation}

We now extend the notation of~\cite{SchindlerSofos19} a little.

   \begin{definition}\label{de:gTilde}
   Given $\bm\alpha\in \mathbb{R}^R$, write $\PPh[\bm\alpha\cdot\ff] = \sum \alpha_i \Ph[i]$. Imitating~\cite[p10, p14]{SchindlerSofos19},
    given a non-zero vector $\aa \in \Z^R$ and a number $B\geq 1$, let
    \begin{align*}
    \E_{\af}(B)
    =
    \{&
    (\xx[1],\dotsc,\xx[d-1])\in\Z^{(d-1)n}:
    |x^{(i)}_j|\leq 
    B
    , \,
    \\&
    \PPh(\xx[1],\dotsc,\xx[d-1],\e[j])=0,
    \forall 1\leq i \leq d-1,
    \, 1\leq j \leq n\}.
    \end{align*}
    Define 
    $\g*(\Gn)$ to be the largest real number which 
    for every $\epsilon>0$, $B>1$ and every non-zero $\aa\in\Z^R$, satisfies
    \[
    \#\E_{\aa\cdot \Gn}(B)
    \ll_{\epsilon} B^{(d-1)n-\g*(\Gn)+\epsilon},
    \]
    with an implicit constant depending only on $\ff$ and $\epsilon$. Recall that $\Gn$ will be constructed in various ways from the fixed system $\ff$, and that all implicit constants may depend on $\ff$, so the occurrence of $\ff$ here is not merely an error.
    
    We define $\E_{\aa\cdot \fj}$ and $\g*(\fj)$ in a precisely analogous way with $(n-\jl)$-vectors in place of $n$-vectors, so that
    \begin{align*}
    \E_{\aa\cdot\fj}(B)
    =
    \{&
    (\xx[1],\dotsc,\xx[d-1])\in\Z^{(d-1)(n-\jl)}:
    |x^{(i)}_k|\leq 
    B
    , \,
    \\&
    \PPh[\aa\cdot\fj](\xx[1],\dotsc,\xx[d-1],\e[k])=0,
    \forall i,\,\forall k \text{ with }
    \, j_k=0\},
    \end{align*}
    and
    \[
    \#\E_{\aa\cdot \fj}(B)
    \ll_{\epsilon} B^{(d-1)(n-\jl)-\g*(\fj)+\epsilon}.
    \]
    Finally we write $\ff_{\vec k}(\x)$ for $\ff(\langle\vec k \x\rangle)$, and 
    set $\gd(\ff)=\inf_{\jj\in\{0,1\}^n,\vec k\in\N^n}\g*(\fj_{\vec k})+2\jl.$ In fact we could equally well work with
    $$
    \min\{\min_{\jj\in\{0,1\}^n}\g*(\fj)+2\jl,\inf_{\vec k\in\N^n}\g*(\ff_{\vec k})\},
    $$
    as $\jj$ is only needed to handle certain local densities while $\ff_{\vec k}$ is used to obtain a level--of--distribution type result. We prefer $\gd$ to simplify notation.

\end{definition}

\begin{remark}\label{re:level}
    In~\cite[Definition~1.3]{SchindlerSofos19} Schindler and Sofos require only that non-zero co-ordinates have few prime factors,  so that their results would seem to concern what in our Definition~\ref{de:saturation} we named as relative saturation. 
    Yet one can see in their Theorems~1.1,~1.5 and~1.6 and Corollary~1.2 that all the co-ordinates of all the rational points produced by their method are coprime to a non-empty set of primes, so even without reference to the support of $w$ it is clear that none of the co-ordinates may vanish.
    Thus we are free to alter~\cite[Definition~1.3]{SchindlerSofos19} as follows.
\end{remark}
    
\begin{definition}\label{de:level}
Let $P^-(x)$ be the smallest prime divisor of a non-zero integer, where we set $P^-(\pm1)=1$ by convention.
Define the function $\mathscr{L} : \mathbb{P}^{n-1}(\mathbb{Q}) \to \mathbb{R}_{\geqslant 0}\cup\{\infty\}$ to take the value $
\mathscr{L}([\x]) =\infty $ if some co-ordinate $x_i$ vanishes, and through
\[
\mathscr{L}([\x]) := \max_{1 \leqslant i \leqslant n } \max \left\{ \frac{\log|x_i|}{\log p} : p \text{ is a prime dividing } x_i \right\},
\]
otherwise.
Thus $\mathscr{L}([\x]) \leqslant u$ holds if and only if
\[
P^-(x_i) \geqslant |x_i|^{1/u}>0,
\]
for all $i.$
The \emph{level of saturation} of a variety $X$ defined over $\Q$ in $\P$ is the infimum of all $u \in \mathbb{R}_{\geqslant 0}\cup \{\infty\}$ such that
\[
\{x \in X(\mathbb{Q}) : \mathscr{L}(x) \leqslant u\}
\]
is Zariski dense in $X$.
Note that if $X$ has level of saturation $\ell$ then all its components have finite absolute saturation in the sense of Definition~\ref{de:saturation}, with saturation number bounded by $n \ell$.
\end{definition}

\subsection{Adjustments}\label{se:adjustments}



Soon we will have to redefine a large number of quantities, and verify that all the arguments of Schindler and Sofos are compatible with these substitutions. It is therefore useful to make some of the steps in~\cite{SchindlerSofos19} more explicit.

The main conclusion of this section is that, in Schindler and Sofos' Theorem~1.5, 
we should add the condition that
\begin{equation}
    \label{eq:first-adjustment}
\B*(\ff)> 
    \max\{R(R+1)(d-1)2^{d-1},6\}.
\end{equation}
This condition is needed for  Lemma~4.3 of Schindler and Sofos, which occurs inside the proof of their Theorem~1.5. This lemma is used in their other theorems -- at the top of~\cite[p37]{SchindlerSofos19} to establish (4.11)--(4.15) and on p53 to show that $g(p)=n/p+O(p^{-1-\epsilon})$ holds -- but those theorems' original hypotheses are not affected as they already assume something stronger than \eqref{eq:first-adjustment}.

After dealing with \eqref{eq:first-adjustment},  
out of an abundance of caution, we 
give what could otherwise be an excessively detailed correction of a 
typographical error in the singular series on~\cite[p18]{SchindlerSofos19}, and specify what properties of the singular series and integral are required for the operation of the sieve.

\begin{remark}
    The reason we need \eqref{eq:first-adjustment} is that,
    on p32 of~\cite{SchindlerSofos19} during the proof of Lemma~4.3, there is an invocation of Lemmas~11--12 of Cook and Magyar~\cite{CM14}. These lemmas apply when the Birch rank exceeds $2^d(d-1)R(R+1),$
but in the proof of Theorem~1.5 we have only the more familiar bound $2^{d-1}(d-1)R(R+1).$ Examining closely the proof of~\cite[Lemma~10]{CM14} indicates that a factor $2^d$ is genuinely needed\footnote{It seems that in reading the proof of~\cite[Lemma~10]{CM14}, whenever $\mathcal B(\mathfrak p)/(r+1)$ is written, $\mathcal B(\mathfrak p)/2(r+1)$ should be understood. The reason is that above the second display on~\cite[p734]{CM14}, we evidently need $\mathcal{B}(\mathfrak p)-|I|(r+1)$ to be large, and the condition $|I|\geq \mathcal B(\mathfrak p)/(r+1)$ which appears there is insufficient. 
When $d=2$ this reading poses a problem for the estimates in the first display on~\cite[p734]{CM14}, possibly requiring an extra factor $(r+1)/r$ in the hypothesis in this case. In any case Lemma~11 still holds, with the formerly excessive hypothesis $\mathcal{B}(\mathfrak p)>(d-1)2^dr(r+1)$ now being just sufficient. Meanwhile Lemma~12 can be proved by the argument from Lemma~\ref{le:CM14} above if necessary.}. Rather than double the number of variables in Theorem~1.5, we supply Lemma~\ref{le:CM14} which requires only the modest increase \eqref{eq:first-adjustment}.
\end{remark}

\begin{lemma}[For the proof of Lemma~4.3 in~\cite{SchindlerSofos19}]
    \label{le:lemma43}
    As in the proof of~\cite[Lemma~4.3]{SchindlerSofos19}, let $p$ be a prime, and for $t\in\mathbb N$
    define
    $$M(p^t)= \# \{1\leq \x\leq p^t: p^t\mid \ff(\x),p\nmid x_1\dotsm x_n\}.$$
    If
    $
    \gd(\ff)>\max\{6,R(R+1)(d-1)2^{d-1}\},
    $
    then there exists a positive $\epsilon_0>0$ such that
    \[
    \left(1-\frac{1}{p}\right)^{-n}
    \lim_{t\to \infty} p^{-t(n-R)} M(p^t)
    =
    1+O(p^{-1-\epsilon_0}).
    \]
\end{lemma}

\begin{proof}
    This follows from Lemma~\ref{le:CM14} on taking $\Li(\x)=x_i$ and $m=m'=n$.
\end{proof}

In view of Lemma~\ref{le:back-to-Birch} we obtain:

\begin{corollary}
    In the proof of Lemma~4.3 in~\cite{SchindlerSofos19}, if \eqref{eq:first-adjustment} holds, then we can replace the problematic reference to \enquote{[11, Lemmas 11--12]} with {a reference to Lemma~\ref{le:CM14} above.}
\end{corollary}

This completes the justification for the condition \eqref{eq:first-adjustment}. 
We turn to the singular series and integral. On~\cite[p18]{SchindlerSofos19}, it is clear that the definition of the truncated singular series $\S(Q)$ is meant to include a sum $\sum_{\aa\parmod q}^*$, where the asterisk stands for the condition $\gcd(q,a_1,\dotsc,a_R)=1$. To be sure of ourselves during the delicate work of the next subsections, we trace the consequences of this update, and obtain the following.

\begin{lemma}
In Schindler and Sofos~\cite{SchindlerSofos19},
the hypothesis of Lemma~2.13 should be $K>R(R+1)(d-1)$, and we should add $R$ to the exponent of $Q$ so that it becomes $Q^{R+1-K/R(d-1)+\epsilon}$.

The hypothesis of Lemma~2.17 should be $K>R(R+1)(d-1)$, and at the very end of the display we should change the exponent $R^2(d-1)\theta$ to become $R(R+1)(d-1)\theta$. 

Theorem~2.1 then follows from Lemma~2.17 by an entirely unchanged argument.
\end{lemma}

\begin{proof}
In Lemma~2.13 this is clear as $\sum_{\aa\parmod q}^*$ has fewer than $q^R$ terms. To clear the path to Lemma~2.17 we can also alter the final bound in Lemma~2.13 to read $|\S(Q)|\ll \|\vec{g}^\natural\|^{K/(d-1)}$ with $\S(Q)$ in place of $\S$.

Glancing at Lemma~2.16 we see it is unaffected; one can note that in the truncated singular integral the parameter $Q$ will typically be much smaller than 1, so that in the second part of Lemma~2.16 the main contribution to $J_w$ comes from $|\bm{\theta}|\sim P_{\max}^{-d} \|\bm{g}^{\natural}\|^{R-1}$.

The revised version of Lemma~2.17 then follows from Lemmas~2.13 and~2.16 by writing, for appropriate $Q_0,Q_\infty$,
     \[
     \S(Q_0)J_w(Q_\infty) = S J_w + \Big(\S(Q_0)-\S\Big)\cdot J_w+ \S(Q_0)\cdot\Big(J_w(Q_\infty)-J_w\Big),
     \]
     and separately bounding each factor in the last two terms above.

     To deduce Theorem~2.1, one can note that from the line \enquote{Theorem~2.1 is now a consequence\dots} on p20, all the hypotheses of the theorem are in force, so that in particular $K>R(R+1)(d-1)$; the argument then survives our buffeting intact.
\end{proof}

We also choose to spell out more explicitly how the singular series and integral are handled later in the article~\cite{SchindlerSofos19}.

\begin{lemma}\label{le:eval-sing-int-series} Recall the standard singular integral $\JHL$ from around \eqref{eq:def-sing-series}.

\begin{enumerate}[label=\textup{\Alph*.}, ref=\Alph*]
\item \label{it:eval-sing-series}
We have 
$\S(\ff,W) = \prod_{p\mid W} \sigma_p (\ff(\y+W\x))\prod_{p\nmid W}\sigma_p(\ff).$
\item 
We have $\mathscr J_w(\ff,W) = W^{-n}\JHL$. 
\end{enumerate}
\end{lemma}

\begin{proof}
For the evaluation of $\S(\ff,W)$, 
recall from~\cite[p29]{SchindlerSofos19} that $\S(\ff,W)=\prod_{p\mid W} \sigma_p(\ff(\bm \tau+W\x))\prod_{p\nmid W} \sigma_p(\ff)$, where $\bm\tau$ is an integral vector such that the component-wise product satisfies $\langle \bm \tau \mathbf k\rangle\equiv \y$ modulo $W$, and $\mathbf k\in\N^n$ such that $\gcd(k_1\dotsm k_n,W)=1$ holds.
By an easy substitution in \eqref{eq:sigma_p-g}
we have
    $$\sigma_p(\ff(\bm \tau+W\x))=\sigma_p(\ff(\langle \mathbf k(\bm \tau+W\x)\rangle)=\sigma_p(\ff(\y+W\x)),$$ and \ref{it:eval-sing-series} follows from the same definition on~\cite[p29]{SchindlerSofos19}.

 The evaluation of $\mathscr J_w(\ff,W)$ is merely the definition on~\cite[top of p29]{SchindlerSofos19}.
\end{proof}

\begin{remark}\label{re:using-1.3}
    On page 40, Schindler and Sofos implicitly use Lemma~\ref{le:eval-sing-int-series}\ref{it:eval-sing-series}, since $X_{\mathbf l}$ must be independent of $\mathbf k$ in order to factor it out.
    
    In three other places Schindler and Sofos arrange that $\mathscr J_w (\ff,W)\S(\ff,W)$ is positive as well as depending only on $\ff,w,\y,\bm\zeta$, implicitly making use of~\cite[(\ref{cond:units})]{SchindlerSofos19} and the facts in Lemma~\ref{le:eval-sing-int-series}.
    In each case $K> R(R+1)(d-1)$, so that $\SHL,\JHL$ converge absolutely by~\cite[Lemmas~2.13,~2.16]{SchindlerSofos19}, and $\prod_{p\nmid W}\sigma_p(\ff)$ is then positive since $z_0(\ff)$ is taken to be sufficiently large. In addition~\cite[(\ref{cond:units})]{SchindlerSofos19} holds. Take $m(\ff)=1$ in the definition of $W$ on~\cite[p28]{SchindlerSofos19}, so that $p\Z_p^n=W\Z_p^n$ holds.
    By~\cite[(\ref{cond:units})]{SchindlerSofos19}, we can then choose a $\y$ with $(\y,W)=1$ which lifts to a non-singular solution $\x'\in \y+p\Z_p^n$ to $\ff(\x')=\0$; by the standard argument in\bDeleteIfFolkloreSplit{} Remark~\ref{re:standard-sing-series-positivity} in Appendix~\ref{ap:RM26}\eDeleteIfFolkloreSplit\bAddIfFolkloreSplit{}~\cite[\enquote{A well-known fact\dots}]{folklore}\eAddIfFolkloreSplit, 
the condition $\sigma_p(\ff(\y+W\x))>0$  
     from \eqref{eq:sigma_p_positive} is then satisfied. Once we also take
    $\bm\zeta$ as in~\cite[(\ref{cond:units})]{SchindlerSofos19}, we find by Lemma~\ref{le:eval-sing-int-series} and the usual argument, see for example\bDeleteIfFolkloreSplit{} Remark~\ref{re:standard-sing-series-positivity} in Appendix~\ref{ap:RM26}\eDeleteIfFolkloreSplit\bAddIfFolkloreSplit{}~\cite[\enquote{A well-known fact\dots}]{folklore}\eAddIfFolkloreSplit,
    that $\mathscr J_w (\ff,W)\S(\ff,W)$ is positive, as required.
    One should understand $m(\ff)$, $\y$ and $\bm\zeta$ to have been chosen in this way:
    \begin{itemize}
        \item from the top of page~31 until the end of that page, to reduce the proof of Theorem~1.5 to the proof of equation~(4.8);
        \item for the discourse occupying page 37, where $X$ is defined and required to satisfy $X>0$ as in~(4.10)--(4.11), to reduce Theorem~1.6 to~(4.19) and an inequality for $u$;
        \item from page 51 onwards, so that $\mathscr J_w (\ff,W)\S(\ff,W)$ can appear as a denominator on the left-hand side of various inequalities.
    \end{itemize}
\end{remark}

\subsection{Proof of the revised theorems}\label{se:g}

Here we recover the theorems stated at the start of this appendix.
Our main tool is Theorem~\ref{th:substitutions} below, but we begin with a warm-up.
In Schindler and Sofos~\cite{SchindlerSofos19} a quantity $\Upsilon$ is defined in (1.4).

\begin{lemma}\label{le:SchindlerSofosUpsilon}
We can replace the definition of $\Upsilon$ by $\Upsilon=dR$.
\end{lemma}
\begin{proof}

    All of Schindler and Sofos' uses of $\Upsilon$ stem from their Lemma~3.7 and Corollary~3.8.

    We may replace Lemma~3.7 with the observation that, by Schindler and Sofos' Lemma~3.3 and the trivial bound $E(p^d;\jj)\leq p^{dn-\jl}$ for the quantity defined immediately prior to that Lemma~3.3, we have whenever $
    \Theta>R$ and $p>z_0$ that
    \begin{equation}
        \label{eq:delta}
    \delta(\jj) \ll p^{dR}+p^{dR-(\Theta-R)}
    \ll p^{dR}.
    \end{equation}
    
    On the line above
    Corollary~3.8, there is an estimate for $\sigma_p$ which should properly be read as $\sigma_p = 1+O(p^{-\epsilon(\ff)})$. This is simply the estimate for $\sigma_p$ which follows from the hypothesis  $\B*(\ff)> R^2(d-1)2^{d-1}$ in the corollary by work of Birch~\cite{Birch62}. We can then immediately deduce the corollary, with our revised value of $\Upsilon$, from \eqref{eq:delta}.

    Corollary~3.8 is the source of the factors of $\Upsilon+1$ in the main theorems. It is also used in the proof of Lemma~5.4, where we should alter the exponent to fit our new definition. However, the exact exponent in Lemma~5.4 is immaterial, as it is used only at the end of~\cite[p47]{SchindlerSofos19} to prove~(5.11) where we only need some constant exponent.
\end{proof}

\begin{theorem}\label{th:substitutions}
In all the numbered results of Schindler and Sofos~\cite{SchindlerSofos19} except for Lemma~3.7, and with the notations defined in Section~\ref{se:notation}, we can make the following simultaneous substitutions. Replace $\Upsilon$ by $\Upsilon=dR$ as in the last lemma, and replace
    \begin{align*}
    \B*(\ff)&\qquad\text{with}\qquad \gd(\ff)=
    \inf_{\jj\in\{0,1\}^n,\vec k\in\N^n}\g*(\fj_{\vec k})+2\jl,
    \\
    \B*(\fj)&\qquad\text{with}\qquad \g*(\fj)
    ,
    \\
    \B*(\Gn)&\qquad\text{with}\qquad \g*(\Gn),
    \\
    \V= n-\B*(\Gn)&\qquad\text{with}\qquad n-\g*(\Gn),
    \\
    K = 2^{1-d}\B*(\Gn)&\qquad\text{with}\qquad \tK(\Gn)=2^{1-d}\g*(\Gn)\text{ (in Section~2 only),}
    \\
    K=2^{1-d}\B*(\ff)&\qquad\text{with}\qquad \Kd(\ff)=2^{1-d}\gd(\ff)\text{ (elsewhere),}
    \\
    \Theta(\jj) = \frac{\B*(\fj)}{R(d-1)2^{d-1}}&\qquad\text{with}\qquad \tT(\jj)=\frac{\g*(\fj)}{R(d-1)2^{d-1}},
    \\
    \Theta = \frac{\B*(\ff)}{R(d-1)2^{d-1}}&\qquad\text{with}\qquad \tT = \frac{\gd(\ff)}{R(d-1)2^{d-1}};
    \end{align*}
    at the same time, replace $\theta'\gg_{d,R}1$ with $\theta' \gg_{d,R,\epsbar} 1,$ where $\epsbar\in(0,1]$ satisfies $$\gd(\ff)- 2^{d-1}(d-1)R(R+1)\geq\epsbar>0,$$
    and in Theorem~1.6, delete
    $$\hat{v}=O_{d,R}(n), \quad r_0=O_{d,R}(n\log n).$$
\end{theorem}

Before we prove the theorem note that the definition of $\gd$ immediately gives
\[
\g*(\fj)
\geq
\gd(\ff)-2\jone,
\]
which is precisely Lemma~3.1 of Schindler and Sofos, with the substitutions in Theorem~\ref{th:substitutions}, and with the factor $(R+1)$ replaced by 2. Following the tracks of that Lemma~3.1 through the proof, we obtain:

\begin{corollary}
    Having made all the substitutions in Theorem~\ref{th:substitutions},
    we can also replace many
    quantities of the form
    $$
    (d-1)R^22^{d-1}+(\dots)(R+1)
    \qquad\text{with}\qquad 
    (d-1)R^22^{d-1}+(\dots)\cdot 2.
    $$
    This applies to Theorems~1.1,~1.4 and~1.6 in~\cite{SchindlerSofos19}. 
    Other examples are Corollary~3.6, on p37 in the proof of Theorem~1.6, in Lemmas~5.2,~5.3 and~5.4, and in Proposition~5.5.
\end{corollary}

\begin{proof}[Proof of Theorem~\ref{th:substitutions}]
The statement about $\theta'$ follows immediately from the definition on~\cite[p4]{SchindlerSofos19}, so we only need to carry out the substitutions in the theorem. These all replace quantities defined in terms of $\B*(\ff)$, $\B*(\fj)$ or $\B*(\Gn)$ with quantities defined in exactly the same way in terms of $\gd(\ff)$, $\g*(\fj)$ or $\g*(\Gn)$. So we only need to show that we can make those first three substitutions.

We identify all the results about $\B*$ that are used, and explain in each case why the substitutions are permissible.
\begin{itemize}
    \item Lemma~2.5 of Schindler and Sofos~\cite{SchindlerSofos19} is used throughout the article. We will deal with this below.
    \item In the proof of  Schindler and Sofos' Lemma~2.12 there is a use of van Ittersum's~\cite[Lemma~2.2]{vanIttersum20}, which also appears as~\cite[Lemma 2.14]{vanIttersum17}. That result is deduced from~\cite[Lemma~2.1]{vanIttersum20}, which is~\cite[Lemma 2.13]{vanIttersum17}. The latter result is precisely a special case of Schindler and Sofos's Lemma~2.5, and so it will be enough to verify our substitutions in that result.
    \item  Schindler and Sofos' Lemma~3.1 has already been dealt with in the corollary to Theorem~\ref{th:substitutions}.
    \item In the proof of Lemma~4.1 the choice $ \vec g(\x)=\ff_{\vec k}(\bm \tau+W\x)$ is made, and our definition of $\gd$ ensures that $\g*(\Gn)\geq \gd(\ff)$, as required by our substitutions.
    \item Lemmas~4.3 and~5.4 of Birch~\cite{Birch62} are used in Section~3 of Schindler and Sofos. Now Birch's Lemma~5.4 is deduced from his Lemma~4.3, which is again a special case of  Schindler and Sofos' Lemma~2.5.
    
    There is also a use of the estimate $\sigma_p=1+O(p^{-\epsilon(\ff)})$ which we referred to in the proof of Lemma~\ref{le:SchindlerSofosUpsilon}, and a use of the estimate $\sigma_p=1+O(p^{-1-\epsilon(\ff)})$ at the end of\cite[p32]{SchindlerSofos19}. These follow from Lemma~5.4 of Birch.
    \item  In the proof of Schindler and Sofos' Lemma~3.7 there is a use of the fact that $$\B*(\ff(p^{j_1}x_1,\dotsc,p^{j_n}x_n)) = \B*(\ff(\x)).$$ 
    The analogous result does not hold with our substitutions. Happily, we have already excluded this Lemma~3.7 and substituted Lemma~\ref{le:SchindlerSofosUpsilon}, without using that fact.
    \item The reference to Lemmas~11--12 of Cook and Magyar~\cite{CM14} on~\cite[p32]{SchindlerSofos19} has been dealt with in the corollary to Lemma~\ref{le:lemma43} above.
    \end{itemize}

It therefore suffices to verify that Schindler and Sofos' Lemma~2.5 continues to hold after making the substitutions from the theorem. This is an exercise on the work of Dietmann~\cite{Dietmann15} or of Schindler~\cite{Schindler15}; the remainder of the proof will be devoted to the most straightforward solution that we are able to provide.

\phantomsection
\begin{lemma25}\namedlabel{le:lemma25}{2.5}
    Assume that $0<\theta<1$. In the notation from Notation~\ref{no:SchindlerSofos19} and Definition~\ref{de:gTilde}, one has either
    \begin{enumerate}[(i)]
        \item $\displaystyle \Sw
\ll\tP^{1+\epsilon} \left(\frac{\Pmax}{\Pmin}\right)^{\tK}
\Pmax^{-\theta \tK}$, or
\item there are integers $1\leq q \leq \gnorm^R\Pmax^{R(d-1)\theta},$ and $0\leq a_1,\dotsc,a_R<q$ with $\gcd(\aa,q)=1$ and
$$
|q\alpha_i-a_i|\leq
\gnorm^{R-1}
\Pmin^{-1}
\Pmax^{-(d-1)+R(d-1)\theta}.
\qquad1\leq i\leq R.
$$
    \end{enumerate}
\end{lemma25}

From~\cite[p13]{SchindlerSofos19}, 
   $\calI=\calI(\bm{\alpha},\theta)$ is defined to be
\begin{multline*}
    \Big\{
(\x^{(1)},\ldots, \x^{(d-1)})\in \Z^{(d-1)n}: |\x^{(i)}|\leq \Pmax^{\theta-1}\vec{P},
\\
\Vert \sum_k \alpha_k \Phi_k(\x^{(1)},\ldots, \x^{(d-1)},\e)\Vert < \Pmax^{(\theta-1)(d-1)}P_j^{-1},\, \forall 1\leq j\leq n
\Big\}.
\end{multline*}
Here $\|\Phi\|$ is the distance to the nearest integer, while $\gnorm$ is the largest absolute value of any coefficient of any of the $g_j^\natural$.

    We may assume that $\Pmax^{\theta-1}\Pmin\geq 1$, as otherwise alternative (i) is trivial.
    
    We have
    $$
    |\Sw|^{2^{d-1}}
    \ll\tP^{2^{d-1}-d+1+\epsilon} \Pmax^{(1-\theta)(d-1)n}\#\calI.
    $$
    We consider two cases.

    (i) Assume that $\calI \subseteq 
    \E_{\aa\cdot \Gn}(\Pmax^\theta)$ for some non-zero integer vector $\aa$. Recall that $\calI$ is contained in the box given by the conditions $|\xx|\leq \Pmax^{\theta-1}\vec{P}$. We can therefore cover $\calI$ by
    $$
    \ll\bigg(\prod_{i=1}^n\frac{P_i}{\Pmin}\bigg)^{d-1}
    $$
    boxes where every side has length $2\Pmax^{\theta-1}\Pmin$. For each such box $\mathscr B$, with centre $(\vec{u}^{(1)},\dotsc,\vec{u}^{(d-1)})\in\Z^{(d-1)n},$ say, we will bound the cardinality of
    \begin{align*}
    \mathscr B\cap \E_{\aa\cdot \Gn}(\Pmax^\theta)=
    \{&
    (\xx[1],\dotsc,\xx[d-1])\in\Z^{(d-1)n}:
    |x^{(i)}_j|\leq 
    \Pmax^{\theta-1}\Pmin
    , \,
    \\
    &\PPh[\aa\cdot \Gn](\vec{u}^{(1)}+ \xx[1],\dotsc,\vec{u}^{(d-1)}+\xx[d-1],\e[j])=0,
    \forall i,j\}.
    \end{align*}If $\xx[2],\dotsc,\xx[d-1]$ are given, the number of possible $\xx[1]$ is bounded by\begin{multline*}
    \#\{
    \yy[1]\in\Z^{n}:
    |y^{(1)}_j|\leq 
    2\Pmax^{\theta-1}\Pmin
    , \,
    \\
    \PPh[\aa\cdot \Gn](\yy[1],\vec{u}^{(2)}+ \xx[2],\dotsc,\vec{u}^{(d-1)}+\xx[d-1],\e[j])=0,
    \forall j\}.
    \end{multline*}
    To see this one can fix a particular solution $\xx[1]=\x$ and then set $\yy[1]=\xx[1]-\x$ as $\xx[1]$ runs over all the possible solutions. One can then repeat the same process for $\xx[2]$, and so on, to obtain
    \begin{align*}
    \# \mathscr B\cap \E_{\aa\cdot \Gn}(\Pmax^\theta)\leq
    \#\{&
    (\yy[1],\dotsc,\yy[d-1])\in\Z^{(d-1)n}:
    |y^{(i)}_j|\leq 2
    \Pmax^{\theta-1}\Pmin
    , \,
    \\
    &\PPh[\aa\cdot \Gn](\yy[1],\dotsc,\yy[d-1],\e[j])=0,
    \forall i,j\}.
   \end{align*}
    The right-hand side here is exactly $\#\E_{\aa\cdot \Gn}(2\Pmax^{\theta-1}\Pmin)$. Summing over all the boxes $\mathscr B$, and using the definition of $\g*(\Gn)$, we have
    \[
    \#\calI
    \ll_\epsilon
    \bigg(\prod_{i=1}^n\frac{P_i}{\Pmin}\bigg)^{d-1}(\Pmax^{\theta-1}\Pmin)^{(d-1)n-\g*(\Gn)+\epsilon}.
    \]
    This gives the bound in alternative (i) of the lemma.

    (ii) Next we assume that
    there is no non-zero integer vector $\aa$ with
    $\calI \subseteq 
    \E_{\aa\cdot \Gn}(\Pmax^\theta)$. This means precisely that the $R\times (n\#\calI)$ matrix with entries
    \[
    \bigg(\Phi_i(\xx[1],\dotsc,\xx[d-1],\e)\bigg)_{i,\,(j,\xx[1],\dotsc,\xx[d-1])}
    \]
    has no left null-vector $\aa$. So there is an invertible $R\times R$ sub-matrix; proceeding exactly as on~\cite[p15]{SchindlerSofos19} we arrive at alternative (ii) of the lemma.

    This proves the revised Lemma~2.5 and hence Theorem~\ref{th:substitutions}.
\end{proof}

\begin{proof}[Proof of the revised theorems
]

In Remark~\ref{re:level} we already justified our redefinition of the level of saturation to forbid vanishing co-ordinates.
%
%
%
%
    It remains only to determine the bounds on $\gd(\ff)$ and on $P^-(x_1\dotsm x_n)$ that should appear in each revised result. 
    The improvement in $\Upsilon$ offered by  Lemma~\ref{le:SchindlerSofosUpsilon} does not depend on any of our other observations. We therefore replace all instances of $\Upsilon$ with $dR$.

\noindent\emph{Hypothesis on $\gd(\ff)$: Theorem~1.5.}
    When Lemma~\ref{le:lemma43} is combined with the 
corollary to Theorem~\ref{th:substitutions}, the hypothesis of Schindler and Sofos' Theorem~1.5 becomes
    \[
    \gd(\ff)
    >
    \max\{R(R+1)(d-1)2^{d-1},6\}.
    \]
    Unless $(d,R)=(2,1)$ the first term in the maximum will dominate, and so the strongest of our assumptions will be \begin{equation}
    \label{eq:epsbar}
\gd(\ff)- 2^{d-1}(d-1)R(R+1)\geq\epsbar>0.
\end{equation}
 When $(d,R)=(2,1)$ the second term dominates and so \eqref{eq:epsbar} always holds. Thus we recover the hypothesis in the revised Theorem~\ref{th:theorem15}.

\noindent\emph{Hypothesis on $\gd(\ff)$: Theorems~1.1 and~1.4.}
    The remaining theorems are affected by Lemma~\ref{le:SchindlerSofosUpsilon} and the corollary to Theorem~\ref{th:substitutions}. The hypothesis of Schindler and Sofos' Theorems~1.1 and~1.4 becomes
\begin{equation*}
\gd(\ff)
>
\max\big\{
2^{d-1}(d-1)
R(R+1),
2^{d-1}
(d-1)R^2
+2
(dR+1),
2^{d-1}
(d^2-1)R^2
\big\}.
\end{equation*}
Now the third term in the maximum dominates unless $(d,R)=(2,1)$, in which case the second term dominates. In every case \eqref{eq:epsbar} holds with $\epsbar=1$. We thus recover the revised Theorems~\ref{th:theorem11} and~\ref{th:theorem14}.

\noindent\emph{Hypothesis on $\gd(\ff)$: Theorem~1.6.} Again applying Lemma~\ref{le:SchindlerSofosUpsilon} and the corollary to Theorem~\ref{th:substitutions},
 the hypothesis in Theorem~1.6 becomes
\begin{equation*}
\gd(\ff)
>
\max\{(d-1)R(R+1)2^{d-1},
(d^2-1)R^2 2^{d-1}
,
(d-1)R^22^{d-1}+4
\}.
\end{equation*}
Now the second term in the maximum always dominates, and we recover the revised theorem as above.

\noindent\emph{Control of $P^-(\prod x_i)$: Theorems.} 
All the theorems estimate $P^-$ in terms of $\theta'$, and state certain lower bounds for that constant.
Theorem~\ref{th:substitutions} gives us $\theta' \gg_{d,R,\epsbar} 1,$ where $\epsbar\in(0,1]$ satisfies \eqref{eq:epsbar}.
We took $\epsbar = 1$ except in the revised Theorem~\ref{th:theorem15}. This verifies the claims.

\noindent\emph{Control of $P^-(\prod x_i)$:  Corollary~1.2.} This result follows from Theorem~\ref{th:theorem11}, but a factor $c_1/d$ replaces $\theta'/c_0$ in the exponent. To justify this one refers to~\cite[(1.5)--(1.7)]{SchindlerSofos19} with $\Kd=2^{1-d}\gd(\ff)$, to see that when $R=1$ and $\gd(\ff)>\max\{2^{d-1}(d^2-1),8\}$, we have $\theta'\gg \frac 1d$.
\end{proof}

%% file: Content/B1.tex
\preB

\renewcommand{\thesubsection}{\arabic{subsection}}

\renewcommand{\thetheorem}{\arabic{theorem}}

\bDeleteIfFolkloreSplit\clearpage\eDeleteIfFolkloreSplit

\bAddIfFolkloreSplit
\vspace{\baselineskip}
\eAddIfFolkloreSplit
\section{Is the circle method for complete intersections alone?}
\label{ap:RM26}

\bAddIfFolkloreSplit
\addtocounter{section}{-1}
\section{\texorpdfstring{%
\bAddIfFolkloreSplit\normalfont\large Simon L.\@ Rydin Myerson
\eAddIfFolkloreSplit}{Abstract}}

\vspace{\baselineskip}
\eAddIfFolkloreSplit
\bDeleteIfFolkloreSplit\textit{Contributed to a special issue of Mathematika in honour of Trevor Wooley.}\\\\2020 Mathematics Subject Classification: 11P55, 14M10, 11G35, 14G05\eDeleteIfFolkloreSplit
\paragraph{Abstract}
The classical circle method is said to pertain to 
geometrically integral, non-degenerate complete intersections.
Here we place this claim on a rigorous footing. Suppose the classical Hardy--Littlewood singular series and $p$-adic densities are well defined for some system of Diophantine equations of any various degrees. We show that such a system of equations must define a geometrically integral affine complete intersection. 
We think this principle may be part of the folklore, and that its full strength perhaps deserves to be better known.

\subsection{Introduction}

Before we answer our headline question in Remark~\ref{re:conclusions}, and before we describe our principal technical result in
Proposition~\ref{pr:folklore-integral-CI}, 
we give a simpler version under the hypothesis of a certain
formula~\eqref{eq:quant-weak-approx}. This formula is the stereotypical output of the Birch--Davenport circle method; see Schmidt~\cite[Section~9]{Schmidt85p280} for the blueprint or~\cite{Skinner97,BHB17,FM17} for self-contained results. 
The next result thus gives an easy way to add some bonus conclusions to a theorem proved by that method.

\begin{notation}\label{no:HL-sing-series-int}
\bRepeatedElsewhere
    Let $\vec{F}$ be a system of $R$ nonconstant polynomials in $\Z[\x]=\Z[x_1,\dotsc,x_n]$\pendingCorrection{, of any degrees}{}. 
    \label{no:non-singular}
By a \emph{non-singular solution} to $\vec{F}=\0$, we mean a solution at which the Jacobian matrix of $\vec{F}$ is non-singular.

For us, varieties are not required to be reduced or irreducible except where explicitly stated (but we understand irreducible components and Zariski closures to be reduced varieties). 
Thus the affine variety $A_{\vec F}$ defined over $\Q$ by $\vec F=\0$ is only {reduced} if the $F_i$ generate the ideal of all polynomials with rational coefficients vanishing on $A_{\vec F}$. A variety is \emph{integral} if it is reduced and irreducible.

If $\vec{f}$ is the system made up of the homogeneous leading parts of the $F_i$, and $\bm \zeta \in \mathbb R^n\setminus\{\0\},$ and $w$ is a non-negative compactly supported function in $L^1(\mathbb R)$, then we define a singular integral
\pendingCorrection{$\JHL[\vec F(\x)]$ and singular series $\SHL[\vec F(\x)]$, which we also write as $\JHL[\vec F]$ and  $\SHL[\vec F]$,}{$\JHL[\vec F]$ and singular series $\SHL[\vec F]$} by
 \begin{gather*}
     \JHL[\vec{F}\pendingCorrection{\ensuremath{(\x)}}{}]=
\int_{\mathbb R^R} J(\bm{\theta})\,d\bm{\theta},\quad
    J(\bm{\theta}) =\int_{\mathbb R^n}
    e( \bm{\theta}\cdot\vec{f}(\x))
\prod_{i=1}^n
w\left(x_i-\frac{\zeta_i}{2\|\bm{\zeta}\|_\infty}\right)\,d\x,
\\
    \SHL[\vec{F}\pendingCorrection{\ensuremath{(\x)}}{}] =\sum_{q=1}^\infty \sum_{\substack{\aa \parmod q\\\gcd(\aa ,q)=1}}q^{-n}
S_{q,\aa} ,\quad S_{q,\aa} = 
     \sum_{\y \parmod q}
    e_q(\aa\cdot \vec{F}(\y)),
 \end{gather*}
 whenever the infinite sum and the $\bm\theta$-integral converge. Note that \eRepeatedElsewhere $
 \JHL[\vec F]=
\JHL$.
\end{notation}

\begin{proposition}
\label{pr:folklore-dense-smooths}
Suppose that  $\deg F_i>1$ for all $i$, and let $D=\sum \deg F_i$.
\begin{enumerate}[label=\textup{\Roman*)}, ref=(\Roman*)]
    \item 
    If $\SHL[\vec F]$ converges absolutely, then 
the system of equations $\vec F=\0$ defines 
a geometrically integral affine variety $A_{\vec F}$ of codimension $R$.
\label{it:application-integral-CI}
\item \label{it:global-dense-smooths}
If the series $\SHL$ associated to the homogeneous parts also converges absolutely, and
$\JHL[\vec F]\SHL[\vec F]>0$,
and
for each fixed $q\in\N$ and $\y\in\Z^n$ both of $\JHL[\vec F(\y+q\x)]$ and $\SHL[\vec F(\y+q\x)]$ converge absolutely, and as $B\to \infty$ we have
\begin{equation}
    \label{eq:quant-weak-approx}\;
\sum_{\substack{\vec F(\bm X)=\0\\\mathclap{\bm X\equiv \y\parmod q}}} \;\,\prod_{i=1}^n
w\left(\tfrac{X_i-y_i}{qB}-\tfrac{\zeta_i}{2\|\bm{\zeta}\|_\infty}\right)
   = (\JHL[\vec F(\y+q\x)]\SHL[\vec F(\y+q\x)]\!+o(1))
   B^{n-D},
\end{equation}
then for any nonconstant linear forms $L_1,\dotsc,L_N$, the non-singular integer solutions to $\vec F=\0$ with $\prod_{i=1}^N L_i\neq 0$ are Zariski dense in $A_{\vec F}$.
\end{enumerate}

\end{proposition}

Note that in part \ref{it:application-integral-CI}, the variety $A_{\vec F}$ is a \emph{complete intersection}, a variety that may be defined by a number of equations equal to its codimension. 

Note also that the hypotheses~\eqref{eq:quant-weak-approx} and $\JHL[\vec F]\SHL[\vec F]>0$ are essentially what is meant by the terms HLS and PHLS in Schmidt~\cite{Schmidt85p280}.

We use the proposition above in\bAddIfFolkloreSplit~\cite{almost-primes} \eAddIfFolkloreSplit\bDeleteIfFolkloreSplit{} Lemma~\ref{le:solutions-in-units} \eDeleteIfFolkloreSplit to obtain solutions in almost-prime variables without additional local solubility hypotheses. It seems it might be useful in contexts such as~\cite[Section~5]{Magyar26}, for example\pendingCorrection{}{; see\bAddIfFolkloreSplit~\cite[\enquote{Local solubility and geometry}]{almost-primes}\eAddIfFolkloreSplit\bDeleteIfFolkloreSplit{} Lemma~\ref{le:solutions-in-units}\eDeleteIfFolkloreSplit}.

\begin{remark}\label{re:sing-series-positive}
In a typical application of Proposition~\ref{pr:folklore-dense-smooths}, only some of the conclusions will be novel. The reason is that 
in order to arrive at $\JHL[\vec F]\SHL[\vec F]>0$ and \eqref{eq:quant-weak-approx}, one would usually assume both the existence of non-singular $p$-adic solutions,
and a \enquote{Birch rank} of size at least $R$. The first of these combined with \eqref{eq:quant-weak-approx} immediately gives Zariski dense non-singular solutions on some component of $A_{\vec{F}}$, while the second implies at once that $\vec{F}=\0$ has codimension $R$. If the Birch rank is bigger than $2R$ then $\vec f=\0$ is also geometrically irreducible, see Example~\ref{ex:vanIttersum17}. 
Nonetheless there are cases where all parts of the proposition are non-trivial, for instance if \eqref{eq:quant-weak-approx} is proved using a bound on the Schmidt $h$-invariant and positivity of $\SHL[\vec F]$ is proved using the \enquote{bottomed} machinery of Schmidt~\cite{Schmidt82bottomed}, as in~\bDeleteIfFolkloreSplit \cite{Dietmann17} and hence in Theorem~\ref{th:Dietmann17}\eDeleteIfFolkloreSplit\bAddIfFolkloreSplit\cite{Dietmann17,almost-primes}\eAddIfFolkloreSplit.
\end{remark}

The following is here our main result.

\begin{definition}
    A variety is \emph{degenerate} if it is contained in an (affine or linear) hyperplane.
\end{definition}

\begin{proposition}\label{pr:folklore-integral-CI}
Under Notation~\ref{no:HL-sing-series-int},  define the $p$-adic density
\begin{equation}
    \sigma_p=\sigma_p(\vec{F}) =
\lim_{\ell\to \infty} p^{-\ell(n-R)}\#
    \{\x\in (\Z/p^\ell\Z)^{n}: \vec{F}(\x) \equiv \0 \parmod{p^\ell}\},
    \label{eq:def-sigma-p}
\end{equation}
for each prime $p$, when the limit exists. 
 Suppose  $\sigma_p$ is well defined for all but finitely many $p$. Then $\vec F=\0$ defines a reduced affine variety  $A_{\vec F}$; if $A_{\vec F}\neq \emptyset$ it has codimension $R$.
If in addition
 $\SHL[\vec F]$ converges (perhaps conditionally), then
\begin{itemize}
    \item[$(\alpha)$]
    \namedlabel{it:general-integral-CI}{$(\alpha)$}
     $A_{\vec F}$ is geometrically integral;
     \item[$(\beta)$]\namedlabel{it:local-dense-smooths}{$(\beta)$}
     for infinitely many $p$, the non-singular integral $p$-adic solutions to $\vec F=\0$ are Zariski dense in $A_{\vec F}$;
    \item[$(\gamma)$] \namedlabel{it:non-degen}{$(\gamma)$}
    provided that $\sigma_p(\vec f)$ is also well defined for all but finitely many $p$, and none of the $F_i$ are linear, the variety $A_{\vec F}$ is non-degenerate.
 \end{itemize}
\end{proposition}

\begin{remark}
\label{re:equidimensional}    
Here, and below, we consider the dimension of a variety to be the maximum of the dimensions of its irreducible components. Any component of a variety defined by $R$ equations has codimension at most $R$; so if such a variety has codimension $R$ then so do all its components (it is \emph{equidimensional}).
\end{remark}

The proposition could be understood as a kind of converse to the circle method, in which one usually makes geometric assumptions about a system of equations in order to prove that the local densities are well defined.

The hypothesis of the proposition is in some ways very mild. It holds in a typical application of the Hardy--Littlewood method (we discuss some exceptions in Remark~\ref{re:trendy}). It also holds for some examples with far fewer variables than needed to apply the circle method. For example, $\sigma_p(F)$ and $\SHL[F]$ are well defined when $F(\x)=x_1^{k}+x_2^{k}+x_3^{k}+x_4^{k}-m$ for any non-zero $m$ and any large $k$~\cite[Theorem~4.3]{Vaughan97}.

\begin{example}
One application of Proposition~\ref{pr:folklore-integral-CI} is to show that in Theorem~1.1 and Corollary~1.2 of Brandes~\cite{Brandes15} one can use the usual (scheme-theoretic) singular locus of $\vec F=\0$ in place of
  the singular locus $\mathfrak S(\vec F)$  in~\cite{Brandes15}, which should be understood as the locus of singular solutions to $\vec F=\0$. The hypotheses of Brandes' results imply that the $\sigma_p$ are all well defined, by work of Dietmann~\cite{Dietmann15} or Schindler~\cite{Schindler15}, and Proposition~\ref{pr:folklore-integral-CI} then shows that $\vec F=\0$ has codimension $R$, so that \pendingCorrection{$\mathfrak S(\vec f)$}{$\mathfrak S(\vec F)$} is equal to the usual singular locus.
\end{example}

\begin{remark}\label{re:real-archimedean-case}
The reader might wonder about an Archimedean version of the last proposition.
If the $F_i$ all have odd degrees, then the real points of $\vec f=0$ have codimension at most $R$, as in~\cite[Section~2]{Schmidt82} (see also \bAddIfFolkloreSplit ~\cite[\enquote{Positivity of the singular integral}]{almost-primes}\eAddIfFolkloreSplit\bDeleteIfFolkloreSplit
Lemma~\ref{le:Schmidt82singular-integral}\eDeleteIfFolkloreSplit). If in addition $\JHL[\vec F]$ is not only positive but also converges absolutely when $w$ is taken as the indicator function of $[-1,1]$, then one can translate the proof of Lemma~\ref{le:non-sing-p-adic-solutions}\ref{it:nonsing-exists} below from $p$-adic to Archimedean language to show that
 $\vec f=\0$  must have a non-singular real solution. From that one can deduce that some component of $\vec f=\0$ must have codimension $R$.
This argument would be a little lighter, and would more or less suffice for our application in\bAddIfFolkloreSplit~\cite{almost-primes}\eAddIfFolkloreSplit\bDeleteIfFolkloreSplit{} Lemma~\ref{le:solutions-in-units}\eDeleteIfFolkloreSplit. Yet we were unable to show that $A_{\vec F}$ is non-degenerate without making use of $\SHL[\vec F]$.
\end{remark}

\begin{remark}
    \label{re:trendy}
We have followed Schmidt~\cite[(3.6)]{Schmidt85p280} in using a resolutely un-\enquote{trendy} definition for $\SHL[\vec F]$ and $\sigma_p$. 
It is widely understood that if one studies less geometrically nice systems of equations, then one must use alternative definitions. This is one reason we think there is already some folklore along similar lines to the last proposition. A few of these alternative definitions for the singular series and $p$-adic densities run as follows:
\begin{enumerate}[label=\textup{\roman*.}, ref=\roman*]
    \item One may replace $n-R$ with the dimension of $\vec F=\0$, as in~\cite[$(*)$, p143]{DRS93} or~\cite[(0.0.3)]{BorovoiRudnick95} or~\cite[Remarque 1.7(ii), Section~4]{Peyre03}.\label{it:trendy-dimension}
    \item One may define $\sigma_p$ and $\JHL[\vec F]$ using Tamagawa measures~\cite{BorovoiRudnick95},~\cite[Remarque 1.7(ii), Section~4]{Peyre03} or measures constructed in other ways~\cite[Remark~1.6]{EMS96},~\cite[(1.7)]{DRS93}.\label{it:tamagawa}
    \item One may introduce convergence factors when defining the singular series~\cite[Remarque 1.7(ii), Section~4]{Peyre03},~\cite[(11.8)]{HB07}.
\end{enumerate}
\end{remark}

\subsection{Well, is it?}\label{se:CI-q}

We can now address the advertised question.
The prototypical target of the circle method is a system of polynomials which are in some sense \enquote{not too singular,} and in which the number of variables is large compared to the number of polynomials. 
We now give several reasons to expect that \emph{in the presence of typical non-singularity conditions}, the circle method is limited to complete intersections. We continue to use Notation~\ref{no:HL-sing-series-int}.

\begin{remark}\label{re:contrapositive}
    If $\vec f=\0$ has codimension $R$, it is not hard to see that $\vec F=\0$ will also; if $\vec f=\0$ is also reduced then the Zariski closure of $\vec F=\0$ in $\P[n]$ will have a locus at infinity given as a sub-variety of $\P$ by $\vec f=\0$. By the same token, if 
    $H$ is a linear space of dimension at least $R$ in $\P$, and $\vec{f}=\0$ defines a variety of codimension $R$ when restricted to $H$, then it does so in $\P$ as well. 
\end{remark}

\begin{example}
    \label{ex:vanIttersum17}
In the circle method, the system $\vec F$ is often assumed to be \enquote{not too singular} in a way that immediately forces it to define a complete intersection. For instance, homogeneous systems of $R$ forms of a single fixed degree $d$, and which have Birch rank at least $R$, define a variety of codimension $R$ by a remark of van Ittersum~\cite[after Theorem~2.5]{vanIttersum17}. Since the Birch ranks of $\vec f$ and $\vec F$ are equal, the same is true for general systems $\vec F$ with Birch rank at least $R$ by Remark~\ref{re:contrapositive}.
If moreover the Birch rank is more than $2R$, then as the intersection of any two components of $\vec f=\0$ would be contained in the Birch singular locus, we see that $\vec f=\0$ must define a geometrically irreducible variety.
Note that once we know we have a complete intersection, \ref{it:general-integral-CI}--\ref{it:non-degen} become much easier to prove.
\end{example}

To go further we need a standard result; we opt to give a self-contained proof.

\begin{definition}
    If some form $f_i$ belongs to the ideal generated by the others in $\Q[\x]$, then we say $\vec f$ is \emph{redundant}. Let $\langle \vec f\rangle$ be the ideal generated by all the $f_i$.
\end{definition}

\begin{lemma} \label{le:redundant}
    If $\langle \vec f\rangle$ is the ideal corresponding to a projective complete intersection $V$ -- that is, if the variety $V$ defined in $\P$ by $\vec f=\0$ is a complete intersection and $\langle \vec f \rangle$ is saturated -- then either $V$ has codimension  $R$ or $\vec f$ is redundant.
\end{lemma}

\begin{proof}
Let $\vec f$ be a non-redundant system with $\langle \vec f\rangle=I$ where  $I$ is the  ideal of $V$. Use a subscript $I_{d}$ to indicate the part of $I$ consisting of polynomials with degree \emph{at most} $d$, together with the zero polynomial. 
Let  $\vec f^{(d)}$ be the subsystem (possibly empty) consisting of those forms $f_i$ of degree $d$.
Observe that because the $f_i$ are homogeneous we have
$$
I_{d}=\langle \vec f^{(1)},\dotsc, \vec f^{(d)}\rangle_{d},
$$
where the empty set generates the zero ideal.
As $\Q$-vector spaces, we then have
$$
I_{d}/
\langle I_{d-1}\rangle_d
=
\frac{
\langle I_{d-1}\rangle_d+
\langle \vec f^{(d)}\rangle_d
}{
\langle I_{d-1}\rangle_d}.
$$
The $\vec f^{(d)}$ must be a basis for this quotient, or else $\vec f$ would be redundant. So ranglember of $f_i$ of degree $d$ is equal for every non-redundant system with $\langle \vec f \rangle=I$.
 Since $V$ is a complete intersection, some such $\vec f$ consists of $\operatorname{codim} V$ forms; hence they all do.
\end{proof}

\begin{example}\label{ex:BHB17}
If $\vec F$ is a system of $R$ polynomials with given degrees, such that $\vec f$ is not redundant and $\langle \vec f\rangle$ is the vanishing ideal of \emph{an integral projective variety of large dimension and small singular locus}, then heuristically we expect to be able to apply the circle method. The reason is that exponential sums over $\vec F$ should be much smaller than the trivial bound (see  Katz~\cite{Katz99} for a more precise statement over finite fields, in the case $R=1$).
As observed by Browning and Heath-Brown~\cite[\pendingCorrection{pp365-366}{pp365--6}]{BHB17}, this is one of the most general situations in which one can possibly hope to use the circle method, yet the \emph{Hartshorne conjecture} suggests that such systems must cut out a complete intersection. This conjecture states that if $V$ is a smooth, integral projective variety with $\dim V > 2\operatorname{codim} V$ then it is a complete intersection.
In fact we now show:
\begin{lemma}
    If $\vec f$ is not redundant, and $\langle \vec f\rangle$ is the vanishing ideal of an integral projective variety $W$, then the Hartshorne conjecture would imply that $W$ has codimension $R$ as soon as
$$n\geq 3R+\dim \operatorname{sing} W.$$
\end{lemma}
By Remark~\ref{re:contrapositive} it follows that $\vec F=\0$ also defines a variety of codimension $R$.
\begin{proof}
We suppose that  $n\geq 3R+\dim \operatorname{sing} W$ and $\operatorname{codim} W < R$ and derive a contradiction.
If we take a generic linear space $H$ in $\P$, of codimension $1+\dim\operatorname{sing} W$, then as $W$ is integral all components of $H\cap W$ have dimension
$$
\dim W-\operatorname{codim} H=\dim W-1-\dim\operatorname{sing} W>0
$$
and the variety $H\cap W$ is \pendingCorrection{reduced
 and smooth.}{integral with ideal $\langle \vec f|_H\rangle$, and is smooth. }
This follows by applying Bertini's theorem to the smooth locus of $W$\pendingCorrection{}{, noting that if $W\cap H$ has codimension }\pendingCorrection{}{$R$ then $\langle \vec f|_H\rangle$ is its ideal,} and using induction on $\dim H$. Since $n\geq 3R+\dim \operatorname{sing} W$ we also have
\begin{equation*}
\dim H \geq 3R-2.
\end{equation*}
Also, since $\operatorname{codim} W < R$, the codimension of $H\cap W$ is less than $R$
by Remark~\ref{re:contrapositive}.
This means that 
$
\dim H\cap W
\geq 
\dim H-R+1$, and by the last display it follows that
$$
\dim H\cap W\geq 3\dim H-3R+3-2\dim H\cap W
>
2(\dim H-\dim H\cap W).
$$
Therefore $H\cap W$ falls in the ambit of the Hartshorne conjecture. We conclude that the variety $H\cap W$, with codimension in $H$ equal to $\operatorname{codim}W$, is a complete intersection. By Lemma~\ref{le:redundant} we have
$$
H\cap W=H\cap W',
$$
where $W'\supseteq W$ is defined in $\P$ by $\operatorname{codim}W$ of the equations $f_i=0$.
By Remark~\ref{re:contrapositive} we have $\dim W'=\dim W$, and $W$ is then an irreducible component of $W'$ by Remark~\ref{re:equidimensional}.
The varieties in the last display are reduced and smooth, and so cannot contain any points on the intersection of two components of $W'$.
So the $H\cap V$ are disjoint for each irreducible component $V$ of $W'$, and the last display implies $W=W'$; that makes $\vec f$ redundant, which is a contradiction.
%
%
%
%
%
\end{proof}\end{example}

\begin{remark}[Conclusions]\label{re:conclusions}
The examples above indicate that if the circle method \emph{were} to apply to a variety that is not a complete intersection, then exponential sums over highly singular polynomials would appear. This is not an insurmountable obstacle\pendingCorrection{}{~\cite{BBGW26}}. In an exciting recent development~\cite{NEW3}, singular cubic exponential sums were even used to obtain better than square-root cancellation in the circle method.
It also seems empirically that applying the circle method over a ring with zero-divisors produces highly singular exponential sums which actually vanish on most of the minor arcs~\cite{GlasHaseLiu24,AralaEtAl24}, a pattern which to the author's knowledge presently lacks a theoretical explanation. \pendingCorrection{\textcolor{red}{\url{https://arxiv.org/pdf/2611.03487}}}{For mean values in a related setting see Wooley~\cite{Wooley26}.}

Proposition~\ref{pr:folklore-integral-CI} shows that modified definitions for the densities $\sigma_p$ would also be needed.  Remark~\ref{re:trendy} parts~\ref{it:trendy-dimension} and~\ref{it:tamagawa} provide some possibilities for $\sigma_p$. Perhaps these could be made to occur in the circle method when a
sum of products $\sum_i\prod \sigma_{p,i} $ is found in place of the single product $\prod \sigma_p$, as seen in~\cite{HB96,CLTBT26}.
\end{remark}

\subsection{A well-known fact about local densities}\label{se:absolute-convergence}

The following lemma communicates a fact which is exceedingly well-known. We were unable to locate a proof in the literature which does not involve additional assumptions, such as an explicit rate of decay for $J(\bm{\theta})$, which would have rendered Proposition~\ref{pr:folklore-dense-smooths} rather opaque.

\begin{lemma}\label{le:absolute-convergence}
    If  $\JHL[\vec{F}]$ converges absolutely, we have the standard evaluation
\begin{equation}\label{eq:standard-evaluations}
\JHL[\vec{F}]
=
\lim_{\delta\searrow 0}
\frac{1}{(2\delta)^R}\int_{\vec f(\x)\in [-\delta,\delta]^R}
\prod_{i=1}^n
w\left(x_i-\frac{\zeta_i}{2\|\bm{\zeta}\|_\infty}\right)\,d\x.
\end{equation}
If $\SHL[\vec{F}]$ converges absolutely then all the $\sigma_p$ are well defined and $\SHL[\vec{F}] = \prod_p \sigma_p
,
$
where $\prod_p \sigma_p$ converges in the sense that  $\prod_{p>z} \sigma_p \to 1$ as $z\to\infty$.
\end{lemma}

\begin{remark}[standard positivity]
     \label{re:standard-sing-series-positivity}
     If \eqref{eq:standard-evaluations}  holds, $\bm \zeta$ is  a non-singular real solution of $\vec f=\0$, and $w>0$ near the origin, then $\JHL[\vec F]>0$ by the (multi-variate) implicit function theorem. Analogously, if $\sigma_p$ exists and $\vec F=\0$ has a non-singular solution in $p$-adic integers then $\sigma_p>0$, by a suitable version of Hensel's lemma.
    For example we could write the Jacobian in Smith normal form (by the Cauchy--Binet formula this preserves the maximal $p$-adic absolute value of the $R\times R$ sub-determinants) and imitate the proof of~\cite[Theorem~1.13]{Browning21}, or we could adapt
    the case $m=1$ of Lemma~3.2 in Brandes~\cite{Brandes15} to the inhomogeneous setting, see the definition after~\cite[(2.3)]{Brandes15}.

\end{remark}

\begin{proof}
    For $\SHL[\vec{F}]$ the proof is very direct, see~\cite[pp\pendingCorrection{49-50}{49--50}]{Browning21}.
    For $\JHL[\vec{F}]$, the traditional proof assumes more than mere absolute convergence; we sketch the necessary changes.
    By our assumption in the lemma, we may choose a non-decreasing sequence of numbers $\Delta_j\geq 1$ with
    \[
    \int_{\substack{\mathbb R^R\setminus[-\Delta_j,\Delta_j]^R}}
    \lvert J(\bm{\theta})\rvert \,d\bm{\theta}
    \leq 2^{-j}.
    \]
    Define
    $$
    \delta_j = 2^{-j/2}\Delta_j^{-1-R/2},
    $$
    so that $\delta_j\to 0$.
    
    We now let $\delta<\delta_j$, and following Browning's argument in~\cite[proof of Lemma~1.19]{Browning21} we obtain,    uniformly in $T\geq \Delta_j$, that 
    \[
    \int_{\mathbb R^R} J(\bm{\theta})\,d\bm{\theta}
    =
    \int_{[-T,T]^R}
    J(\bm{\theta}) \prod_{i=1}^R\frac{\sin 2\pi\theta_i\delta}{2\pi \theta_i\delta}\, d\bm{\theta}
    +O(2^{-j}),
    \]
this being proved by 
    writing $(\sin x)/x \ll 1
    $ to truncate the integrals to $[-\Delta_j,\Delta_j]^R$ on both sides, and then applying the bounds $J(\bm{\theta})\ll 1$ and 
    $
    1-(\sin x)/x \ll x^2.
    $
    
    The parameter $T$ allows the integral to be, in Browning's words, \enquote{extended to infinity with acceptable error}.
    Namely, expanding $J(\bm\theta)$ and \pendingCorrection{using the compact support of $w$}{using the fact that $w$ belongs to $L^1(\mathbb R)$} we arrive at
    \begin{multline*}
    \int_{\mathbb R^R} J(\bm{\theta})\,d\bm{\theta}
    =O(2^{-j})+
    \\
    \int_{\mathbb R^n}
    \prod_{i=1}^n w\bigg(x_i-\frac{\zeta_i}{2\|\bm{\zeta}\|_\infty}\bigg)
    \prod_{i=1}^R
         \int_{-T}^{T}
     \frac{\sin 2\pi\theta_i\delta}{2\pi \theta_i\delta}
     e( \theta_i f_i(\x))
     \,d\theta_i
     \,d\x.
    \end{multline*}
    The inner integral above can be shown to be $O_{\delta}(1)$ uniformly in $T$ and $\x$, and as $T\to \infty$ it converges to $(2\delta)^{-1}$ if $|f_i|<\delta$ holds, and to 0 if $|f_i|>\delta$ holds.
     Thus we can take the limit $T\to \infty$ inside the integral to obtain
    \[
    \int_{\mathbb R^R} J(\bm{\theta})d\bm{\theta}
    =O(2^{-j})+
        \int_{\mathbb R^n}
    \frac{\bm{1}_{\vec{f}(\x)\in [-\delta,\delta]^R}}{(2\delta)^R}
        \prod_{i=1}^n w\bigg(x_i-\frac{\zeta_i}{2\|\bm{\zeta}\|_\infty}\bigg)
        \,d\x,
    \]
    where $\bm{1}_P$ is 1 if $P$ is true and 0 otherwise.
    Recall that we proved this under the assumption $\delta<\delta_j$; taking $j\to \infty $ completes the proof.
\end{proof}


\subsection{Proof of the propositions}
\label{se:RM26-proofs}

\begin{definition}
    Let $A_{\vec F}$ be the affine variety  defined by $\vec{F}=\0$; 
    let $A_{\vec F,p}$ be the reduction modulo $p$, that is the affine $\mathbb F_p$-variety defined by  $\vec F\equiv\0$\pendingCorrection.{. }
   Here, and in what follows, by a \emph{point} on a variety we always mean a $K$-point for one or another field $K$.
    
    Let $\mathcal A$ be the set of geometrically irreducible components of $A_{\vec F}$, and for each $A\in\mathcal A$, let $P_A$ be a $\overline \Q$-point on the smooth locus of the component $A$ which does not lie on any of the other components.
    
    We say that a prime $p$ is \emph{admissible} if all the $A$ and $P_A$ are defined over $\Q_p$ (that is, the compositum of their fields of definition embeds into $\Q_p$) and the co-ordinates of $P_A$ are $p$-adic integers. There are infinitely many admissible primes~\cite{Iwata72}.
\end{definition}

    \begin{remark}\label{re:smooth-points} 
        Recall that a $\overline \Q$-point on $A_{\vec F}$ is smooth if it lies on a unique component $A\in\mathcal A$, and the Jacobian of $\vec F$ has rank equal to the codimension of that component. 
    A smooth point of $A$ might not be a smooth point of $A_{\vec F}$, for example if $A_{\vec F}$ is not reduced. A complete intersection over a field $K$ is reduced if and only if it has Zariski dense smooth points over the algebraic closure $\overline{K}$.
        \end{remark}

\begin{lemma}\label{le:non-sing-p-adic-solutions}
    Suppose
    $p$ is admissible and $\sigma_p$ is well defined. Then 
    \begin{enumerate}[label=\textup{\arabic*)}, ref=(\arabic*)]
        \item every component $A\in\mathcal A$ has Zariski dense $\Q_p$-points and dimension $n-R$;\label{it:p-adic-dimension}
        \item  for every $A$, there is a point in $A(\Z_p)$ representing a non-singular solution to $\vec{F}=\0$;\label{it:nonsing-exists}
        \item if $A_{\vec F}\neq \emptyset$ then it is a reduced affine variety of codimension $R$. \label{it:reduced-lemma}
    \end{enumerate}
\end{lemma}

\begin{proof}
Fix a component $A\in \mathcal A$.
Write $\lVert \mathbf\x\rVert_{p,\infty}$ for the norm $\max_i |x_i|_p$; a ball with respect to this norm will be called a $p$-adic ball. Equip $\Q_p^n$ with the metric coming from the norm $\lVert \mathbf\x\rVert_{p,\infty}$ and the Haar measure normalised so that $\Z_p^n$ has measure 1.

Let $\ell$ be a variable positive integer as in \eqref{eq:def-sigma-p}. By hypothesis
$$
\operatorname{measure}
\{
\x\in \Z_p^n
:\lVert \vec{F}(\x)\rVert_{p,\infty} \leq p^{-\ell}
\}
\ll_{\vec F,p} p^{-R\ell}.
$$
Let $S_\ell$ be the region of $\mathbb Z_p^n$ on the left-hand side.

\medskip\noindent \emph{Part $(1)$.}
Let $A$ have dimension $k$.
Let $T_0$ be the tangent space to the component $A$ at $P_A$; this is an affine linear space defined over $\Q_p$, with the same dimension as $A$.

We wish to change co-ordinates so that $P_A$ is at the origin and $T_0$ is the space $x_{k+1}=\dotsm=x_n=0$, while preserving the integer points $\Z_p^n$.

Because $P_A$ has co-ordinates in $\Z_p^n$ we can translate it to the origin, and $T_0$ is then of the form $M\x=\0$ for some matrix $M$. Then $BMQ$ is diagonal for some matrices $B\in \operatorname{GL}_{n-k}(\Z_p),Q\in \operatorname{GL}_{n}(\Z_p)$, and permuting the \pendingCorrection{rows}{columns} of $Q$ gives the required change of variables.

Having made this change of variables, we will identify $\Q_p$-points in affine $n$-space with their co-ordinate vectors in $\Q_p^n$, and write $\pi_0$ for the projection onto the first $k$ co-ordinates.

Since $P_A\in\Z_p^n$ 
and is a smooth point of $A$, Hensel's Lemma shows that if \pendingCorrection{$Q$}{$P^*$} is a point in $T_0(\Z_p)$ sufficiently close to $P_A$, then there is a unique point close to $P_A$ in $A(\Z_p)$ which projects to \pendingCorrection{$Q$}{$P^*$} under $\pi_0$. This gives us a homeomorphic image in $A(\Q_p)$ of a small $p$-adic ball with the same dimension as $A$, showing that $A$ has dense $p$-adic points.

Moreover,  every point within a metric distance $p^{-\ell-1}$ of a point of $A(\Z_p)$ lies in $S_\ell$, and so the measure of $S_\ell$ is $\gg_{\vec F, P_A, p} p^{-\ell(n-\dim A)}$; taking $\ell$ large we get $\dim A\leq n-R$. Since $A_{\vec F}$ is an intersection of $R$ hypersurfaces, its components all have dimension at least $n-R$, and hence $\dim A = n-R$.

\medskip\noindent \emph{Part $(2)$.}
Suppose for a contradiction that all points in $A(\Z_p)$ represent singular solutions to $\vec F=\0$.
Let $P'$ be a generic point of $A$, defined over $\Q_p$, and lying in a $p$-adic neighbourhood of $P_A$ so small that $P'$ has co-ordinates in $\Z_p$. Let $T_1$ be the tangent space to $A_{\vec F}$ at the point $P'$.
Since $P'$ is generic, the tangent spaces to $A_{\vec F}$ at points of $A$ sufficiently close to $P'$ come arbitrarily close to $T_1$. 
Since $P'$ is a singular solution to $\vec F=\0$, the codimension of $T_1$ is smaller than $R$. 

After a change of variables if necessary, as in part $(1)$, we can assume that $P'$ is the origin, and that $T_1$ is given by $x_{m}=\dotsb=x_n=0$ where $m>n-R+1$. After a further change of variables we can also assume that the $(n-R)$-dimensional tangent space to $A$ at $P'$ is the space $T_2$ given by $ x_{n-R+1}=\dotsb=x_n=0$.

Just as we found with $T_0$, if we take a point $(y_1,\dotsc,y_{n-R},0,\dotsc,0)$  sufficiently close to the origin in $T_2(\Q_p)$, then it lifts to a unique point in $A(\Z_p)$ with small co-ordinate vector $\y=(y_1,\dotsc,y_n)$, by Hensel's lemma. By making $\y$ smaller if necessary, we can make the tangent space to $A_{\vec F}$ at this point come very close to $T_1$. In particular we can ensure there is a tangent vector to $A_{\vec F}$ at this point $\y$ which is close to the standard basis vector $\e[n-R+1]$, that is to say which has the form
$$
\bm\delta =
\bm\delta(\y) =(0,\dotsc,0,1,\delta_{n-R+2},\dotsc,\delta_n),
$$
where $|\delta_i|_p<1$ and it is understood that if $n-R+2>n$ then all the $\delta_j$ should be omitted. To say this is a tangent vector to $A_{\vec F}$ at $\y$ is precisely to say that
$$
\lVert \vec F(\y+\lambda\bm\delta )\rVert_{p,\infty}
\leq |\lambda|_p^2,
$$
for all $\lambda\in\Z_p$,
and hence that
$$
\lVert \vec F(\y+\lambda_1\bm\delta +\lambda_2\e[n-R+2]+\dotsb+\lambda_R\e[n]) \rVert_{p,\infty}
\leq \max\{|\lambda_1|_p^2,|\lambda_2|_p,\dotsc,|\lambda_R|_p\},
$$
where $\e$ are the standard basis vectors and, if $n-R+2>n$, then the $\e$ are to be omitted. It follows that, for each small $(y_1,\dotsc,y_{n-R},0,\dotsc,0)$ in $T_2(\Z_p)$, the points
\begin{align*}
\y+\lambda_1\bm\delta +\lambda_2\e[n-R+2]+\dotsb+\lambda_R\e[n]
&&\text{with}&&|\lambda_1|_p^2,|\lambda_2|_p,\dotsc,|\lambda_R|_p\leq p^{-\ell}
\end{align*}
all lie in $S_\ell$, which therefore has $p$-adic measure $\gg_{\vec F, P_A,p} p^{-R\ell+\ell/2}$, contradicting our observation at the start of the proof. So $A(\Z_p)$ contains a non-singular solution to $\vec F=\0$.

\medskip\noindent \emph{Part $(3)$.}
Every component $A\in \mathcal A$ of $A_{\vec F}$ has a smooth $\Qp$-point and dimension $n-R$, and the claim follows by Remark~\ref{re:smooth-points}
\end{proof}



\begin{lemma}\label{le:integral}
        If $\SHL[\vec F]$ and all but finitely many of the $\sigma_p$ are well defined, then $A_{\vec F}$ is geometrically integral.
\end{lemma}

\begin{proof} 
Under the hypotheses of Lemma~\ref{le:non-sing-p-adic-solutions},  $\vec F=\0$ defines a reduced affine variety of codimension $R$. This implies that the points $P_A$, as smooth points on components of $A_{\vec F}$, are non-singular solutions of $\vec F= \0$.

    If Lemma~\ref{le:non-sing-p-adic-solutions} applies for sufficiently many primes $p$ (for example if all but finitely many $\sigma_p$ are well defined), then there are infinitely many $p$ such that the points $P_A$ all reduce modulo $p$ to $\mathbb F_p$-points, say $P_{A,p}$, which are non-singular solutions of $\vec F\equiv \0$ over $\mathbb F_p$.

    For large admissible $p$, the geometrically irreducible components $C_{A,p}$ of $A_{\vec F,p}$ are precisely the reductions of the components $A$ modulo $p$. The points $P_{A,p}$ then lie on distinct components $C_{A,p}$. If the singular series converges, even conditionally, then
    \begin{align*}
        \frac{\#\{ \y\parmod p : \vec F(\y)\equiv \0 \}-p^{n-R}}{p^{n-R}}
        &= p^{-n} \sum_{\gcd(\aa,p)=1} S_{p,\aa}
        \\
        &\to 0\qquad\text{as } p \to \infty.
    \end{align*}
    But by the Lang--Weil estimates, for large $p$ we have
    \begin{align*}
    \#\{ \y\parmod p : \vec F(\y)\equiv \0 \}&= c_p p^{n-R} +O(p^{n-R-1/2}),
    \end{align*}
    where $c_p = \#\mathcal A$ is the number of geometric components of $A_{\vec F,p}$ which are defined over $\mathbb F_p$. So in this case \pendingCorrection{$\#\mathcal A \leq 1$}{$\#\mathcal A = 1$} and $A_{\vec F}$ is geometrically irreducible.
\end{proof}

\begin{proof}[Proof of Proposition~\ref{pr:folklore-integral-CI}]
    Choosing any admissible prime such that $\sigma_p$ is well defined, if $A_{\vec F}\neq \emptyset$ then it is an affine variety of codimension $R$ by Lemma~\ref{le:non-sing-p-adic-solutions}\ref{it:reduced-lemma}.
 
    Now assume all the remaining hypotheses of the proposition. Part~\ref{it:general-integral-CI} follows from Lemma~\ref{le:integral}. For part~\ref{it:local-dense-smooths}, Lemma~\ref{le:non-sing-p-adic-solutions} shows that every $A$ has a smooth $p$-adic integral point, and as in Lemma~\ref{le:non-sing-p-adic-solutions}\ref{it:p-adic-dimension} this is sufficient to ensure that $A^{\mathrm{smooth}}(\Z_p)$ is Zariski dense. For part~\ref{it:non-degen}, applying the very first part of the proposition to $\vec f$ and using Remark~\ref{re:contrapositive} we see that $\vec f=\0$ defines the locus at infinity of the Zariski closure of  $A_{\vec F}$  in $\P[n]$, as a reduced variety. None of the $F_i$ are linear, so neither are any $f_i$, and so no linear form can vanish on $\vec f=\0$, and hence not on $A_{\vec F}$ either.
\end{proof}

\begin{proof}[Proof of Proposition~\ref{pr:folklore-dense-smooths}] By Lemma~\ref{le:absolute-convergence}, all hypotheses in Proposition~\ref{pr:folklore-integral-CI} are met.
    Part~\ref{it:application-integral-CI} follows at once. For~\ref{it:global-dense-smooths}, 
    note first that an irreducible, non-degenerate variety cannot be contained in a finite union of hyperplanes.
    So it suffices to fix a prime $p_0$ as in Proposition~\ref{pr:folklore-integral-CI}\ref{it:local-dense-smooths}, and a non-singular solution  $\x_0$ in $\Z_{p_0}^n$ to $\vec F(\x_0)=\0$, and show that there are solutions in $\Z$ within an arbitrarily small $p_0$-adic distance of this one. Let $q=p_0^m$ for some large $m$, and choose $\y$ so that $\x_0\in\y+q\Z_{p_0}^n$; then 
    $$
    \SHL[\vec F(\y+q\x)] = {\sigma_{p_0}(\vec F(\y+q\x))}
    \prod_{p\neq p_0} \sigma_p(\vec F)=
     \frac{\sigma_{p_0}(\vec F(\y+q\x))}{\sigma_{p_0}(\vec F)}\SHL[\vec F] ,
    $$
    which is positive by
    Lemma~\ref{le:absolute-convergence} and Remark~\ref{re:standard-sing-series-positivity}. 
    Also, by assumption,
    $$\JHL[\vec F(\y+q\x)]=q^{-D}\JHL[\vec F]>0.$$ So \eqref{eq:quant-weak-approx} indeed finds many solutions in rational integers near $\x_0$.
\end{proof}

\paragraph{Acknowledgments}

The author was supported by a Wallenberg Academy Fellowship.
A large portion of this work was composed during the  Analytic Number Theory 2025 meeting at the Mathematischen Forschungsinstitut Oberwolfach and the  Elementare und 
Analytische Zahlentheorie 2026 meeting at the Bundesinstitut für Erwachsenenbildung. The author is grateful for the kind hospitality, good company and elegant environment provided by these institutions, and especially for the vital library of the Oberwolfach institute.

The author is grateful to Julia Brandes and Anna Theorin Johansson for asking questions which led to this work. 

\bDeleteForAI
\vspace{\baselineskip}
\noindent
\pendingCorrection{\begin{minipage}{\textwidth}
\paragraph{AI use statement}
Assorted AI chatbots were used to convert RIS files to bibTeX entries. Opus 5.5 (Anthropic, PBC) was used to generate several \enquote{referee reports} for earlier versions of this manuscript, which are available on request.\end{minipage}}{\begin{minipage}{\textwidth}\paragraph{AI use statement} Opus 5.5 (Anthropic, PBC)  generated \enquote{referee reports} for earlier versions of this manuscript, which are available on Figshare~\cite{reviews}. AI chatbots were used to convert RIS files to bibTeX entries.\end{minipage}}
\eDeleteForAI

%% file: Content/C1.tex
\preC

\renewcommand{\thesubsection}{\arabic{subsection}}

\renewcommand{\thetheorem}{\arabic{theorem}}

\bDeleteIfCounterexamplesSplit\clearpage\eDeleteIfCounterexamplesSplit

\bAddIfCounterexamplesSplit
\vspace{\baselineskip}
\eAddIfCounterexamplesSplit
\section{A note on varieties with infinite saturation number}
\label{ap:EK05}

\bAddIfCounterexamplesSplit
\addtocounter{section}{-1}
\section{\texorpdfstring{\bAddIfCounterexamplesSplit\normalfont\large Simon L.\@ Rydin Myerson
\eAddIfCounterexamplesSplit}{Abstract}}
\eAddIfCounterexamplesSplit

\bDeleteIfCounterexamplesSplit\textit{Contributed to a special issue of Acta Arithmetica dedicated to Roger Heath-Brown on his 75th birthday.}\\\\2020 Mathematics Subject Classification: 11U05, 11G05\eDeleteIfCounterexamplesSplit
\paragraph{Abstract}
A set of rational points has finite saturation number, in the sense of Sarnak, if it has a Zariski dense subset consisting of points whose co-ordinates have a bounded number of terms in their prime factorisations. 
We present  a collection (seemingly the first) of varieties having infinite saturation number over various rings. This includes, for instance, examples of affine varieties whose {integral} points have infinite saturation number. A conjecture of Everest and King would imply that this may also occur for the set of all rational points of a variety. As a step in that direction, we show that it can happen for the set of points defined over certain extremely big sub-rings of the rational numbers.

\subsection{\texorpdfstring{The Sarnak saturation problem}{The saturation problem}}

The saturation problem is to determine whether the solutions to some Diophantine problem have a dense subset consisting of solutions for which the variables all have a bounded number of prime factors.
Two divergent formulations of the saturation problem are found in the literature.
We can unite the original affine notion of saturation in~\cite{Sarnak08primes,BGS10,NEW1,NEW2} with the projective version found in the literature on saturation for complete intersections~\cite{SofosWang19,SchindlerSofos19,Wang15,WangYao23}, as follows.

\begin{notation}
We represent elements of $\P[s](\Q)$ by pairs of integer vectors $\pm\x$ for which $\gcd(x_1,\dotsc,x_{s+1})=1$; we call these as \emph{homogeneous co-ordinates}.
Since we have fixed a choice of homogeneous co-ordinates on $\P[s]$, we identify $\A[s]$ with its image in $\P[s]$ obtained by writing $$\x'/x_{s+1} =(x_1/x_{s+1},\dotsc,x_{s}/x_{s+1}).$$
In particular this choice of co-ordinates fixes an integral model for $\A[s]$, and for every sub-variety of $\A[s]$  over $\Q$ defined by any given list of equations.

Let $\O$ be some subset of interest in \pendingCorrection{$\P(\Q)$}{$\P[s](\Q)$} (or $\A[s]$). Typically $\O$ will be the set $X(R)$ of $R$-points of an irreducible variety $X\subseteq \A[s]$, where $R$ is a sub-ring of $\Q$. Without loss of generality $X$ is then defined over $\Z$, by the last paragraph.

Let $\varphi(\x)\in\Q[\x]$ be a homogeneous form in the \pendingCorrection{homogenenous}{homogeneous} co-ordinates such that $\varphi$, as a function on $\O$, is both integer-valued and unbounded.
Note that many authors refer to $f(\x'/x_{s+1})=x_{s\pendingCorrection-+1}^{-\deg \varphi}\varphi(\x)$ rather than $\varphi$; in the case of integral points these are equal.
        
We say that
$(\O,\varphi)$ \emph{saturates} if the points of $\O$ with $\Omega(\varphi(\x))\leq \r$ are Zariski dense in the Zariski closure $\O^{\operatorname{Zcl}}$, for some positive integer $\r$. Here $\Omega$ represents the number of prime factors counted with multiplicity. The smallest such $\r$ may be called the \emph{saturation} or the \emph{saturation number}. If there is no such $\r$, the saturation number may be said to be $\infty$, or alternatively to be ill-defined.
Determining if there is one, and estimating it if so, is \emph{Sarnak's saturation problem}~\cite{Sarnak08primes}. \bAddIfCounterexamplesSplit See for example~\cite[\pendingCorrection{\S }{Section~}2]{almost-primes} for the literature on the saturation number of $X(\Q)$.\eAddIfCounterexamplesSplit
\end{notation}

Here we are concerned only with the case when $\O=X(R)$, and ask only if the saturation is finite or not.  Note that there is now a highly developed theory for the saturation-or-not question in the original setting of linear group orbits~\cite{NEW1,NEW2}; a very crude simplification of their conclusions might be as follows:

\begin{heuristic}
    Let $\delta>0$ be fixed.
    Suppose that for each $B\geq 1$, the number of points in $\O$  with height between $B$ and $2B$ is of order $ (\log B)^\gamma$.  Suppose that at each of those points $\varphi$ is a product of $f$ factors, each of size at least $B^\delta$,  in some natural way.
    Then $(\O,\varphi)$ will saturate if $f<\gamma+1$ for all such $f$, and  if $f>\gamma+1$ for some such $f$ it will not saturate.
\end{heuristic}

The general question of whether  $(X(R),\varphi)$ saturates can be reduced to the case $(X'(R),x_1)$, see Section~\ref{se:counterexample-conventions}. Our question is therefore:

\begin{question}\label{qu:saturation}
    \pendingCorrection{Is there}{Can one exhibit (a simple example of)} an irreducible variety $X$ in $\P[s]$ (or equivalently, $\A[s]$) such that $(X(\Q),x_1)$ does not saturate?
\end{question}

\pendingCorrection{\begin{minipage}{\textwidth}
The answer is expected to be \enquote{yes}, see Example~\ref{ex:elliptic-curve} below.
Replacing $\Q$ with $\Z$, we will see in Example~\ref{ex:Sun92} that instances in which $(X(\Z),x_1)$ has infinite saturation number are provided by the literature on Hilbert's Tenth Problem; see also Section~\ref{se:ZS} for recent developments in that field. Building on this, we will here exhibit elliptic curves $E$ such that $E(R)$ does not saturate, where $R$ is a particularly large sub-ring of $\Q$.
\end{minipage}}{\begin{minipage}{\textwidth}Such varieties do exist.
Replacing $\Q$ with $\Z$, we will see in Example~\ref{ex:Sun92} that instances in which $(X(\Z),x_1)$ has infinite saturation number are provided by the literature on Hilbert's Tenth Problem. After this manuscript had been written, it was proved that $\Z$ is Diophantine over $\Q$~\cite{Burungale26,Sun26}; applying this to $X(\Z)$ would lead to an explicit but very elaborate variety, one of whose irreducible components has the desired property. We wonder if a more accessible example is implicit in part of the proof. Here we will instead use these ideas to exhibit elliptic curves $E$ such that $E(R)$ does not saturate, where $R$ is a particularly large sub-ring of $\Q$.\end{minipage}}

\begin{definition} For a set $S$ of rational primes, we write $\OQS$ for the ring of $S$-integers $\Z[S^{-1}]$, the ring generated over $\Z$ by $\{p^{-1}:p\in S\}$.  Recall that all sub-rings of $\Q$ are of this form.
    When $S$ has natural density 1 in the primes we say $\OQS$ is \emph{very big}.
\end{definition}

Note that if $(X(\OQS),x_{1})$ failed to saturate for some $S$ containing all but finitely many primes, then Question~\ref{qu:saturation} could be resolved by an argument of Robinson, see Lemma~\ref{le:Robinson49}. The following theorem is proved in Section~\ref{se:ZS}\pendingCorrection{}{.}

\begin{theorem}\label{th:ZS}
Suppose that $E$ is an elliptic curve given by a long Weierstrass equation over $\Z$, as in \eqref{eq:Weierstrass} below. Let   $P\in E(\Q)$ be a non-torsion point. Let $\mathcal G$ be the subgroup of $E(\Q)$ generated by $P$.
Suppose $\ell \mid x_3(\ell^M P)$ for some $M\in\N$ and some prime $\ell$. Let $A_N$ be any unbounded non-decreasing sequence. There is a set of primes $S$ with natural density 1, and which in fact satisfies
    \begin{equation}
        \# \{p\leq N: p\notin S\} \leq \sqrt{A_N\log N},
    \label{eq:S}
    \end{equation}
such that on putting $\O=\mathcal G\cap E(\OQS)$, the pair $(\O,x_3)$ does not saturate.
\end{theorem}

If $E(\Q)$ is torsion free of rank 1, and $P$ is a generator, then the theorem (when it applies) shows that $(E(\OQS),x_3)$ does not saturate, where the set of primes $S$ satisfies \eqref{eq:S}.
As well as Question~\ref{qu:saturation}, one can also relate this to a conjecture of Everest and King~\cite[p2\MM 063]{EK05}. In the notation of Theorem~\ref{th:ZS}, the first part of that conjecture states that $(\mathcal G\cap E(\Q),x_3)$ never saturates for any non-torsion rational point $P$. The theorem is non-trivial:

\begin{example}\label{ex:main}
Let $E$ be the elliptic curve $y^2=x^3+x^2-1$. Then $E(\Q)\cong \Z$, with $P=(1,1)$ as a generator where $2P = (\frac {13}4,-\frac{53}8)$ and $3P = (\frac{5\cdot 101}{3^4},\frac{12\MM 203}{3^6})$, and so the hypothesis of the theorem is satisfied for both $\ell=2$ and $\ell=3$ with $\O=E(\OQS)$. See
\cite[\href{https://www.lmfdb.org/EllipticCurve/Q/368.e1}{Elliptic Curve 368.e1}]{lmfdb}.

Alternatively, let $E$ be the elliptic curve $y^2 +xy+y=x^3-x^2$. Then $E(\Q)\cong \Z$ is generated by $P=(0,0)$, and we have $4P = (-\frac 14,-\frac 58)$, so the theorem applies with $\ell=2$ and $\O=E(\OQS)$. See 
\cite[\href{https://www.lmfdb.org/EllipticCurve/Q/53.a1}{Elliptic Curve 53.a1}]{lmfdb}.

These examples were identified (rather inefficiently) by leafing through all the elliptic curves such that $E(\Q)\cong \Z$, with at least one integral point, and whose discriminant is small and not divisible by small odd primes.
\end{example}

The estimate \eqref{eq:S} in fact makes $\OQS$ rather more than very big. In related results, the bound implicit in \enquote{very big} is typically only $O(\sqrt{N})$, see~\cite[Lemma~7.1]{Poonen03},~\cite[Lemma~4.3]{CornelissenShlapentokh09en,CornelissenShlapentokh09ru}. 
We do not, however, see any way to make $S$ co-finite and hence answer Question~\ref{qu:saturation} under this approach. It is conceivable that one of the following lines of flight may be available.

\begin{question}[Another way to interpolate between $X(\Z)$ and $X(\Q)$] One could consider \emph{semi-integral} points instead of $R$-points. See~\cite{MU25} for a very direct account and~\cite{CLT26} for recent developments. Can one \pendingCorrection{find}{exhibit a simple example of} a variety $X$ and a set of semi-integral points $\O\subseteq X(\Q)$ such that some pair $(\O,x_{1})$ fails to saturate, and in some sense $\O$ is a very large subset of $X(\Q)$?
\end{question}

\begin{question}[A thin set version of saturation] A set of $\Q$-rational points is \emph{thin} (in the sense of Serre) if after removing the images $\psi_i(Y_i(\Q))$ for some irreducible varieties $Y_i$ and \pendingCorrection{}{dominant, generically finite} rational maps $\psi_i$ of degree at least 2, the points that remain are not Zariski dense.  
Can one \pendingCorrection{find}{exhibit a simple example of} a variety whose $\Q$-points are non-thin, such that the $\Q$-points with \pendingCorrection{$\Omega(x_{s+1})\leq \r$}{$\Omega({x_1})\leq \r$} are thin for every $\r$?\label{qu:thin}
\end{question}

\begin{remark}
    Our  motivation for Question~\ref{qu:thin} is the fact that $\Q\setminus \Z$ is of the form $\psi(Y(\Q))$ for some (reducible) variety $Y$ and some rational map \pendingCorrection{$Y$}{$\varphi$}; one can even take $Y\subseteq \A[8]$ by recent work of Sun~\cite{NEW6}. There is a tantalising suggestion here that the non-integers are a little similar to a thin set. One might hope to make $X(\Q)\setminus X(\Z)$ thin, while arranging that $(X(\Z),x_{1})$ does not saturate (see Example~\ref{ex:Sun92}); this would answer Question~\ref{qu:thin}. If that is overoptimistic, there might at least be a rational map at some point in the constructions cited above~\cite[Theorem~1.1]{NEW6} which could be used to resolve this thin saturation problem.
\end{remark}




\subsubsection{Conventions}\label{se:counterexample-conventions}

Given a sub-ring $R$ of $\Q$, and given a pair $(X(R),\varphi)$, one can define a variety $X'$ in $\P[s+2]$ by adding the equation $y_1^{\deg \varphi+1}=y_2\varphi(\x)$, passing to the open set $\varphi(\x)\neq 0$, and taking its closure in $\P[s+2]$. Then $(X(R),\varphi)$ saturates if and only if  $(X'(R),y_1)$ does. For this reason, at the cost of complicating the underlying variety, we will always take $\varphi$ to be one of the co-ordinates (the first, say).

We always understand elliptic curves to be given by a long Weierstrass equation with integer coefficients,
\begin{equation}
    \label{eq:Weierstrass}
x_2^2x_3+a_1x_1x_2x_3+a_3x_2x_3^2=x_1^3+a_2x_1^2x_3+a_4x_1x_3^2+a_6x_3^3\pendingCorrection{=0}{}.
\end{equation}

\subsection{Bestiary}

\subsubsection{Conjectural examples}

\begin{example}[$s=2$, over $\Q$]\label{ex:elliptic-curve}
We conjecture that saturation may fail over $\Q$; specifically,
we expect that the following pair $(E(\Q),x_3)$ should not saturate.
Let $E$ be an elliptic curve as in \eqref{eq:Weierstrass}, such that $E(\Q)$ is of rank 1 and is torsion-free. Then $E(\Q)$ is Zariski dense in $E$. Yet, according to 
\bAddIfCounterexamplesSplit a \eAddIfCounterexamplesSplit\bDeleteIfCounterexamplesSplit the \eDeleteIfCounterexamplesSplit conjecture of Everest and King~\cite[p2\MM 063]{EK05}\bDeleteIfCounterexamplesSplit{} referred to in Example~\ref{ex:EK05}\eDeleteIfCounterexamplesSplit\bAddIfCounterexamplesSplit\pendingCorrection{}{ (see also~\cite[Conjecture~1]{EW11})}\eAddIfCounterexamplesSplit, for any fixed $C$ there should be only finitely many points $P$ of $E(\Q)$ such that $x_3$ has $C$ or fewer prime factors. 
\end{example}

\begin{example}[$s=2$, over $\Z$]
We can construct an analogue of Example~\ref{ex:elliptic-curve} using integral points on conics.
Considering $x_1^2+x_1x_2-x_2^2=1$ as a variety $X\subseteq\A[2],$ we conjecture that $(X(\Z),x_2)$ does not saturate. This is a slightly modified case study from~\cite[p568]{BGS10}, see also~\cite[Section 3.4.1]{Kontorovich14}.
The integral points are $\pm(F_{2n-1},F_{2n})$ where $F_m$ is the $m$th Fibonacci number and we put $F_{-m}=(-1)^{m+1}F_m$. It is conjectured that $\omega(F_{2n})\to\infty$ as $n\to\infty$, see~\cite[Conjecture~5.1]{BLMS05} and~\cite{NEW2}. Then $\Omega(x_2)\leq \r$ defines a finite subset of $X(\Z)$.
\end{example}

\begin{remark}
It seems to us that the reader would be ill advised to try to construct a rigorous counterexample to saturation over $\Q$ or $\Z$ by direct analogy with the last two examples. Those both concerned nice group orbits in $\P[s]$, for which the set of values taken by the homogeneous co-ordinates is very sparse. If one tries to think of such an orbit which \emph{demonstrably} consists of integers with an ever increasing number of prime factors, it is hard to avoid thinking of orbits like $\{2^m 3^\ell:(m,\ell)\in \Z^2\}\subseteq \A[1]$, that is, orbits which consist of $S$-integers for some set of primes $S$. 
The idea that a set at all resembling this might be, say, the set of values of the $x_1$ co-ordinate of the $\Q$-points on some variety, seems wildly improbable in light of the philosophy around Vojta's conjecture, see for example~\cite[Conjecture~4.11]{DasTurchet15}.
\end{remark}

\begin{remark}\label{re:AI-suggests}
We document two more attempts to answer Question~\ref{qu:saturation}. 
First, another approach that we consider unwise is to look for a parametric family of curves which only have non-trivial rational points when the parameters have many prime factors. Such prime factors seem more plausible as impediments to solubility than as prerequisites for it.
Second, although we hesitate to actually recommend trying this, it is just conceivable that one could find a K3 surface that answers Question~\ref{qu:saturation}. 
 This strategy was often found in the thinking traces of chatbots. 
Baragar~\cite{Baragar96} gives a very explicit description of the rational points on a smooth surface of multi-degree $(2,2,2)$ in $(\P[1])^3$, which is a K3 surface.
\end{remark}

\subsubsection{From Hilbert's tenth problem over the integers}

\begin{example}[$s=11$, over $\Z$]\label{ex:SMRDPS}
    Sarnak~\cite[pp\pendingCorrection{232-3}{232--3}]{Sarnak08primes}, drawing on the work of Matiyasevich--Robinson--Davis--Putnam around Hilbert's tenth problem, illustrates that strange things may happen if one asks not only that $\Omega(f)\leq \r$ but that $f>0$ as well.
To do this he employs the universal Diophantine equation of Matiyasevich in nine positive\footnote{At the top of~\cite[p233]{Sarnak08primes}, $\Z^{10}$ is printed for $\N^{10}$.} integral unknowns.

A slight modification of Sarnak's example in fact gives a variety such that $(X(\Z),x_1)$ does not saturate. This fact seems not to have been observed before in the literature.

To keep the number of variables low we use a very recent breakthrough of Sun~\cite{NEW0}. His Theorem~1.1 gives us for any recursively enumerable set $\mathcal A\subseteq \N$, a polynomial $F$ in 11 variables such that $\mathcal A$ is precisely the set of positive values taken by $y_1$ at the integral solutions to $F(y_1,\dotsc,y_{11})=0$. Choose $\mathcal A$ to be the powers of $4$, and let $X$ be the affine variety $F(x_1^2,x_2,\dotsc,x_{11})=0$. Then, at the integral points of $X$, we have
$$\Omega(x_1)\leq \r\quad\implies \quad(|x_1|\leq 2^{\r}),$$
yet $x_1$ is unbounded on $X(\Z)$. Hence the pair $(X(\Z),x_1)$ does not saturate.
\end{example}

In fact we can simplify the last construction by using a related result of Sun.

\begin{example}[$s=8$, over $\Z$]\label{ex:Sun92}
In Theorem~4 of Sun~\cite{Sun92} set $k=A_1=S=T=1, V=2,$ and let $B=2+E^2$ so that $B>1$. We  obtain a polynomial $F$ with integral coefficients such that, for all $W,E\in \Z$, we have
$$W = 2^{2+E^2} \iff \exists m,w,u,v,y,z\in \Z : F(W,E,m,w,u,v,y,z)=0.$$
Letting $X$ be the variety in $\A[8]$ defined by $F=0$, we see that on $X(\Z)$ the $W$ co-ordinate is unbounded but its values are all powers of 2. As in Example~\ref{ex:SMRDPS}, $(X'(\Z),W)$ does not saturate, for some irreducible component $X'$ of $X$.
\end{example}


\subsection{A construction}\label{se:ZS}

To go beyond $\Z$, we turn to the literature on Hilbert's tenth problem for rings larger than the integers.
OpenAI recently announced a resolution of the problem over the rational numbers~\cite{OAI26Hilbert}. The year before, there had already been dramatic progress concerning finitely generated rings; an early summary of those developments is found in~\cite[Section~1.1]{poonen25}, see~\cite{KoymansPagano26} for the long view. The use of elliptic curves is key to all these advances. This seems to have begun with work of Denef~\cite{Denef78}. It was then the subject of some discussion in the following decades~\cite{Pheidas1991,Pheidas00}, and take-off was achieved with the work of Poonen~\cite{poonen02,Poonen03}; see the overview of this trajectory by Shlapentokh~\cite[Sections~\pendingCorrection{3-5}{3--5}]{Shlapentokh11}.
We use only a very simplified version of the \enquote{indicator primes} construction of Cornelissen and Shlapentokh~\cite{CornelissenShlapentokh09en
,Shlapentokh12}.

 Before proving Theorem~\ref{th:ZS}, we
give some motivation for maximising the size of $S$. 
We show \pendingCorrection{}{that} if $S$ is co-finite then a counterexample over $\OQS$ gives a counterexample over the rationals.


\begin{lemma}
    \label{le:Robinson49}
    If $S$ contains all but finitely many primes, and $(X(\OQS),\varphi)$ fails to saturate for some irreducible variety $X\subseteq \A[s]$, then there is a natural number $m=m(s,S)$ and an irreducible variety $X'=X'(X,S)\subseteq \A[s+m]$ as follows. Write $\pi$ for the projection $\A[s+m]=\A[s]\times\A[m]\to \A[s]$ onto the first factor. Then the composition
    $\varphi\circ\pi$ is an unbounded integer-valued function on $X'(\Q)$, and the pair $(X'(\Q),\varphi\circ \pi)$ does not saturate.
\end{lemma}

\begin{proof}
Let $X,S,\varphi$ be as in the lemma. Pick an irreducible component $X_0$ of the Zariski closure $X(\OQS)^{\operatorname{Zcl}}$ such that $(X_0(\OQS), \varphi)$ does not saturate. By replacing $X$ with $X_0$ if necessary, we can assume that $X$ is irreducible and $X(\OQS)$ is Zariski dense in $X$.

We invoke the argument first introduced in Lemmas~\pendingCorrection{3-4}{3--4} of Robinson~\cite{Robinson49}; modern forms of this principle are discussed in~\cite[Section~4.2]{AnscombeEtAl2024}. In either case we obtain a system of quadratic equations $\vec{F}(\x,\y)=\0$ in $\x$ and some number $m=m(s,S)$ of additional variables $\y$, with the following property: given \pendingCorrection{$\x\in \Q$}{$\x\in \Q^s$}, there is a solution $\y\in\Q^m$ if and only if $\x\in \OQS^{s}$.

Now let $$Y=\pi^{-1}(X)\cap \{\vec{F}=\0\}\subseteq\A[s+m].$$ By construction $\pi(Y(\Q))=X(\OQS)$, and so by our reduction at the start of the proof, $\pi(Y(\Q))$ is Zariski dense in the irreducible variety $X$. Pick a component $X'$ of $Y$ such that $\pi(X'(\Q))$ is Zariski dense in $X$; the claim follows.
\end{proof}

\begin{proof}[Proof of Theorem~\ref{th:ZS}]
The following notations and properties are drawn from Silverman~\cite[Section~2, pp\pendingCorrection{231-234}{232-4}]{Silverman88}. 
For each $n\in \Z$ let $ nP$ have homogeneous co-ordinates $(a_n,b_n,d_n^3)$ where $d_n>0$; note that $d_{-n}=d_n$. For \pendingCorrection{$q$}{$p$} a prime
, let \pendingCorrection{$m_q$}{$m_p$} be the smallest positive integer with 
\pendingCorrection{$q\mid d_{m_q}$}{$p\mid d_{m_p}$}; then \pendingCorrection{$q\mid d_n$}{$p\mid d_n$} precisely when \pendingCorrection{$m_q\mid n$}{$m_p\mid n$}. Slightly elaborating on the comments following~\cite[(14)]{Silverman88}, we have
\begin{equation}
    \label{eq:formal-group}
|d_{qm_p}|_p\leq|qd_{m_p}|_p\pendingCorrection.,
\end{equation}
with respect to the $p$-adic absolute value, see~\cite[Lemma~2.4]{BLRMN23}\pendingCorrection{}.
Let $D_n$ be the largest divisor of $d_n$ which is composed of primes with $m_p=n$. Given $E$ and $P$, for  some constants $n_0(E)>0$, $C_{P,E}>0$ we have
\begin{equation}
    \label{eq:primitive-divisors}
    n\geq n_0(E)\implies
|D_n|
\geq \exp(C_{P,E}n^2);
\end{equation}
in fact Silverman~\cite[Lemma~9]{Silverman88} gives a more precise result.

Now let $P$,  $\mathcal G$, $\ell$, $M$ and $A_N$ be as in the theorem. Without loss of generality $A_N\leq N$.
We will partition  $\Z\setminus\{0\}$ into the following classes:
\begin{enumerate}[label=\textup{\alph*.}, ref=\alph*.\@]
    \item The set $L=\{\pm \ell^k :k\in \Z, k\geq 0\}$, noting that these certainly satisfy $\ell^{k-M} \mid d_{\ell^k}$ whenever $k> M$ because of \eqref{eq:formal-group},
    \item a certain set $F$ such that \pendingCorrection{$\Omega(D_n)\gg_{E,P} A_n$}{$\Omega(D_n)\gg_{E,P} A_{|n|}$} for all $n\in F$ with $n\geq n_0(E)$, \label{it:F}
    \item and the remainder $R=\Z\setminus(\{0\}\cup L\cup F)$.
    \end{enumerate}
We will choose the set $S$ to contain all primes except one \emph{indicator prime} for each point $nP$ where $n\in R$; by this device we can arrange that
\begin{equation}
    \label{eq:choose-S}
\{n P : n \in L\}\subseteq  \O 
\subseteq \{n P : n \in L\cup F\},
 \end{equation}
 where  $\O$ is as in the theorem.
On $n\in L$ the co-ordinate $x_3(nP)=d_n^3$ is unbounded, since it is non-zero and can be divisible by any power of $\ell$. However, for any $\r$, the condition $\Omega(d_n^3)\leq \r$ rules out all but finitely many elements of $L$ and $F$. Thus there are only finitely many points $nP \in  E(\OQS)\cap \mathcal G$ with $\Omega(x_3(nP))\leq \r$, and $(\O,x_3)$ does not saturate.

We must still choose $F$ satisfying~\ref{it:F} and $S$ satisfying \eqref{eq:S} and \eqref{eq:choose-S}. Set
$$
F = \{ n \in \Z\setminus (\{0\}\cup L): p<\exp(n^2/\pendingCorrection{\ensuremath{A_n}}{\ensuremath{A_{|n|}}}) \text{ for all }p\mid D_n\}.
$$
Then the statement in \ref{it:F} follows from~\eqref{eq:primitive-divisors}. We choose $S$ as follows. For each $n\in R$, choose a prime $p_n$ such that $p_n\mid D_n$ and \pendingCorrection{$p_n\geq \exp(n^2/A_n)$}{$p_n\geq \exp(n^2/A_{|n|})$}, so that \pendingCorrection{$n\leq \sqrt{A_n\log p_n}$}{$n\leq \sqrt{A_{|n|}\log p_n}$} holds. As \pendingCorrection{$A_n\leq n$}{$A_{|n|}\leq n$} it follows that $n\leq p_n$ and so $n\leq \sqrt{A_{p_n}\log p_n}$. Now \eqref{eq:S} will hold if we choose $S$ as the complement of $\{p_n\}$, that is
$$
\{p\notin S\} = \{p_n:n\in R\}.
$$


We now prove \eqref{eq:choose-S}.
We have so chosen $S$ that if $n\in R$ then $d_n^{-1}\notin \Z[S^{-1}]$, and in particular $nP\notin \O$. Therefore it remains only to show that $nP\in \O$ for all $ n\in L$, which is to say that $\pm \ell^k P \in E(\Z[S^{-1}])$ where $k$ runs over the non-negative integers. By definition of $S$ this means precisely that, fixing any $n\in R$ and $k\geq 0$, we have $ p_n \nmid d_{\ell^k}$. If it were the case that $p_n\mid d_{\ell^k}$, we would have $m_{p_n} \mid \ell^k$, yet because $p_n\mid D_n$ we have $n=m_{p_n}$, and so $n\mid \ell^k$, but that implies $n\in L$ which is false by assumption. This concludes the proof.
\end{proof}

\paragraph{Acknowledgments}
A large portion of this work was composed during the  Analytic Number Theory 2025 meeting at the Mathematischen Forschungsinstitut Oberwolfach and the  Elementare und Analytische Zahlentheorie 2026 meeting at the Bundesinstitut für Erwachsenenbildung. The author is grateful for the kind hospitality, good company and elegant environment provided by these institutions, and especially for the vital library of the Oberwolfach institute.

\bDeleteForAI
\vspace{\baselineskip}
\noindent
\pendingCorrection{\begin{minipage}{\textwidth}
\paragraph{AI use statement}
Assorted AI chatbots were used to convert RIS files to bibTeX entries. 
Half-hearted attempts were made to get them to answer Question~\ref{qu:saturation}, see Remark~\ref{re:AI-suggests}. Opus 5.5 Max (Anthropic, PBC) was used to generate a \enquote{referee report} for an earlier version of this manuscript,  which is available on request.\end{minipage}}{\begin{minipage}{\textwidth}
\paragraph{AI use statement}Opus 5.5 (Anthropic, PBC) generated  \enquote{referee reports} for earlier versions of this manuscript, which are available on Figshare~\cite{reviews}. AI chatbots were used to convert RIS files to bibTeX entries. Half-hearted attempts were made to get them to answer Question~\ref{qu:saturation}, see Remark~\ref{re:AI-suggests}.\end{minipage}}
\eDeleteForAI